\documentclass[11pt,reqno]{amsart}
\usepackage[T1]{fontenc}
\usepackage{amsmath,amssymb,amsthm,enumitem}
\usepackage{microtype}
\usepackage{needspace}
\usepackage[colorlinks,linkcolor=blue,citecolor=blue,hypertexnames=false]{hyperref}
\usepackage{ulem}
\usepackage{mlmodern}

\usepackage{fix-cm}

\newtheorem{theorem}{Theorem}
\newtheorem{corollary}{Corollary}
\newtheorem{lemma}[corollary]{Lemma}
\newtheorem{proposition}[corollary]{Proposition}
\theoremstyle{remark}
\newtheorem{remark}{\bf Remark}
\newcommand{\R}{\mathbb R}
\newcommand{\E}{\mathbb E}
\newcommand{\PP}{\mathbb P}
\newcommand{\eps}{\varepsilon}
\newcommand{\Div}{\operatorname{div}}
\newcommand{\one}{\mathbf 1}
\newcommand{\av}[1]{\left\langle#1\right\rangle}
\newcommand{\Law}{\operatorname{Law}}
\newcommand{\TV}{\mathrm{TV}}
\numberwithin{equation}{section}

\title{Heat kernel bounds for singular attractive interactions under the mean-field limit}

\author{Damir Kinzebulatov}

\address{Universit\'{e} Laval, D\'{e}partement de math\'{e}matiques et de statistique, Qu\'{e}bec, QC, Canada}
\email{damir.kinzebulatov@mat.ulaval.ca}

\thanks{The research of the author is supported by NSERC grant RGPIN-2024-04236.}



\begin{document}
\fontsize{10.3pt}{4.4mm}\selectfont

\begin{abstract}
We obtain two-sided bounds on the $k$-particle marginals of the
heat kernel of a system of $N$ Brownian particles with attractive
logarithmic interaction. For fixed $k$ the constants in the bounds are independent
of $N$. We study the passage to the mean-field limit both in the
marginal heat kernels and in their two-sided bounds.

\end{abstract}
\maketitle
\setcounter{tocdepth}{1}
\tableofcontents

\section{Introduction and main result}

\label{intro}

\subsection{}We study heat kernels (or transition densities) of interacting particles
and their two-sided bounds under the mean-field limit. We seek
bounds on the $k$-particle marginals, with $k$ fixed and constants
independent of the number $N$ of particles, and study their passage
to the limit.

In the present paper we consider this problem for the
attractive logarithmic gas, i.e.\ the system
\begin{equation}\label{sde}
 dX_t^i = -\frac{\nu}{N}\sum_{j \ne i}
       \frac{X_t^i - X_t^j}{|X_t^i - X_t^j|^2}\,dt + \sqrt{2}\,dB_t^i,
 \qquad 1 \le i \le N ,
\end{equation}
where $N \ge 2$, $\{B^i\}_{i = 1}^N$ are independent $d$-dimensional
Brownian motions and
\begin{equation}\label{nu}
 d \ge 3, \qquad 0 < \nu < 2(d - 2).
\end{equation}
The parameter $\nu$ measures the strength of attraction between the particles. The
interaction kernel
is invariant under the diffusive scaling. Even for arbitrarily small
$\nu > 0$, the weights are singular on the collision sets, reflecting
the tendency of the particles to aggregate \cite{BK,BKM}. For the
relation with blow-up and SDE well-posedness, see
Remark~\ref{wellposedness}. Our marginal heat kernel bounds give estimates for probability of 
close encounters between particles which cannot be inferred from
polynomial $L^1$ rates of propagation of chaos, see
Remark~\ref{twoparticles}.

A direct predecessor of the present paper is
\cite{CdRF}, where the authors obtain marginal Gaussian upper bounds independent
of $N$ and establish quantitative convergence of densities for regular
interactions. Our focus is on critical attractive singularities,
for which the heat kernel bounds involve singular collision weights in addition to the Gaussian density. 

We denote by $p(t, x, y)$, $t > 0$, the transition density of \eqref{sde} from $x = (x^1, \ldots, x^N)$ to
$y = (y^1, \ldots, y^N)$ in $\R^{dN}$. For $1 \le k \le N$ we write
\[
 \bar x = (x^1, \ldots, x^k), \qquad \bar y = (y^1, \ldots, y^k) \in \R^{dk}.
\]
In what follows, we will be referring to $p$ as the full heat kernel.

We denote by $p^{(k)}(t, x, \bar y)$ the density of
$$\bar X_t = (X_t^1, \ldots, X_t^k)$$ under $\PP_x$, i.e.\ for $X_0 = x$.
Thus we integrate $p(t, x, y)$ in $y^{k + 1}, \ldots, y^N$, keeping
the initial positions of all $N$ particles fixed. We will be referring
to $p^{(k)}$ as the marginal heat kernel.

We pursue two objectives in this paper.

\begin{enumerate}
\item[{\rm(i)}] \textit{To obtain two-sided bounds on $p^{(k)}$ with
constants independent of $N$.}

\smallskip

The direct proofs of the upper and lower bounds on the full heat
kernel $p$ can be found in \cite[Theorem~3]{BK} and \cite[Theorem~2{\rm(ii)}]{BKM},
respectively. The weighted Poincar\'{e} inequality of Fabes, Kenig
and Serapioni \cite[Theorem~1.5]{FKS}, combined with the heat kernel
results of Sturm \cite[Section~4]{St}, already yields both bounds
for a larger range of $\nu$ via the theory of Dirichlet forms. In applying these results to \eqref{sde} one works
in dimension $dN$. Although the range of admissible strengths of
attraction is independent of $N$, the constants in the upper and lower bounds
depend on $N$. In fact, the
constant in front of the Gaussian in \eqref{up_bd} grows at least
exponentially in $N$, see Subsection~\ref{growth} below, so
integrating these bounds in the remaining variables $y^{k + 1}, \ldots, y^N$ does not give
the marginal heat kernel estimates uniform in $N$ that we are looking for in this paper.

In Theorem~\ref{main}{\rm(i)} we prove, assuming \eqref{nu}, that for
each fixed $k$ and all sufficiently large $N$, the $k$-marginal heat kernel $p^{(k)}(t, x, \bar y)$
is bounded from above and below by constant multiples of Gaussian
densities in $\bar x - \bar y$ multiplied by singular weight
\[
 \prod_{1 \le i < j \le k}
 \left(1 \vee \frac{\sqrt {t}}{|y^i - y^j|}\right)^{\frac{\nu}{N}}.
\]
Notice that the exponent $\frac{\nu}{N}$ in each singular factor
is independent of $k$.
The constants in these estimates depend on $d, \nu, k$, but not on $N$.
In particular, for a single particle we obtain two-sided Gaussian
bounds for all sufficiently large $N$, regardless of the initial
configuration of the other particles.

\smallskip
\item[{\rm(ii)}] \textit{To pass to the mean-field limit in $p^{(k)}$ and
in the bounds in {\rm(i)}.}

\smallskip

We assume that the initial positions in \eqref{sde} are deterministic and satisfy
\begin{equation}
\label{cloud}
 X_0^j = x^j, \quad 1 \le j \le N, \qquad
 \frac{1}{N - k}\sum_{j = k + 1}^N\delta_{x^j} \rightarrow
       \rho_0(y^1)\,dy^1\quad\text{weakly as }N \to \infty,
\end{equation}
where $\rho_0$ is a probability density in $L^2(\R^d)$. The first
$k$ initial positions are fixed arbitrarily. The dynamics of a typical particle in the limit $N \rightarrow \infty$
is described by the McKean--Vlasov equation
\begin{equation}\label{mv}
 dY_t = -\nu(K \star \rho_t)(Y_t)\,dt + \sqrt{2}\,dB_t, \qquad
 \rho_t\,dy^1 = \Law(Y_t),
\end{equation}
where $K(z) = \frac{z}{|z|^2}$ for $z \ne 0$, $K(0) = 0$ and
\[
 (K \star \rho_t)(y^1) = \int_{\R^d}K(y^1 - y^2)\rho_t(y^2)\,dy^2.
\]
Given a solution of the nonlinear SDE \eqref{mv} with initial density $\rho_0$, we
fix the density of the law $\{\rho_t\}_{t \ge 0}$ in the drift, and so \eqref{mv} becomes an ordinary SDE. We denote by
$p^{\rho_0}(s, x^1, t, y^1)$ the transition density of the resulting
SDE from $x^1 \in \R^d$ at time $s$ to $y^1 \in \R^d$ at time $t$.

For each fixed $k$ and every sequence of initial configurations
satisfying \eqref{cloud} we prove in Theorem~\ref{main}{\rm(ii)} that
\[
 p^{(k)}(t, x, \bar y) \rightarrow
 \prod_{i = 1}^k p^{\rho_0}(0, x^i, t, y^i)\quad\text{in }L^1(\R^{dk}, d\bar y),
\]
uniformly in $\bar x \in \R^{dk}$ and $0 < t \le T$ for every $T > 0$.
In particular, the first $k$ particles may start at the same point
and the time $t$ may tend to zero with $N$. Off the diagonals
$y^i = y^j$ the weight in {\rm(i)} tends to one. Thus the limiting
product satisfies two-sided Gaussian bounds with the same constants
as in {\rm(i)}.
\end{enumerate}

\medskip
\subsection{Notations}\label{notations}
For $\eps > 0$, $z \in \R^d$ and $x \in \R^{dN}$ we put
\[
 |z|_\eps = \sqrt{|z|^2 + \eps}, \qquad
 K_\eps(z) = \frac{z}{|z|_\eps^2},
 \qquad
 b_\eps^i(x) = \frac{\nu}{N}\sum_{j \ne i}K_\eps(x^i - x^j)
\]
and denote by $X_{t, \eps}$ the solution of
\[
 dX_{t, \eps}^i = -b_\eps^i(X_{t, \eps})\,dt + \sqrt{2}\,dB_t^i, \qquad
 X_{0, \eps} = x = (x^1, \ldots, x^N) \in \R^{dN}.
\]
We denote by $p_\eps(t, x, y)$ the heat kernel (or transition density) of this system.
For $\eps = 0$ we put $|z|_0 = |z|$, $K_0 = K$, $p_0 = p$ and define
$b_0$ by the same many-particle drift with $K$ in place of $K_\eps$.

For $1 \le k \le N$ we put
\[
 I = \{1, \ldots, k\}, \qquad J = \{k + 1, \ldots, N\}.
\]
For $S \subseteq \{1, \ldots, N\}$ we write $x_S = (x^i)_{i \in S}$ and
similarly for $y_S$. Thus $$x = (\bar x, x_J), \quad y = (\bar y, y_J),$$
where $$\bar x = x_I, \quad \bar y = y_I \quad \text{ and } \quad x_J, y_J \in \R^{d(N - k)}.$$

For a probability density $\rho$ on $\R^d$ we put
\[
 \rho^{\otimes k}(\bar y) = \prod_{i = 1}^k\rho(y^i),
 \qquad \bar y = (y^1, \ldots, y^k) \in \R^{dk}.
\]

We write $d\bar y = dy^1\cdots dy^k$ and define $k$-marginal heat kernel
\[
 p_\eps^{(k)}(t, x, \bar y) = \int_{\R^{d(N - k)}}
 p_\eps(t, x, y)\,dy_J, \qquad dy_J = dy^{k + 1}\cdots dy^N.
\]
In particular, $p_0^{(k)} = p^{(k)}$. Note that for $k = N$ there is no
integration and $p_\eps^{(N)} = p_\eps$.

We denote by
\[
 \Gamma_t(w) = \Gamma(t, w) =
 \frac{1}{(4\pi t)^{\frac {m}{2}}}e^{-\frac{|w|^2}{4t}}, \qquad w \in \R^m,
\]
the Gaussian density in $\R^m$, where the dimension will be clear
from the context.
We write $a \vee b = \max \{a, b\}$, $a \wedge b = \min \{a, b\}$.

We denote by $C_\infty(\R^m)$ the space of continuous functions
on $\R^m$ vanishing at infinity, endowed with the supremum norm.

\subsection{Main result}
To define the weight in the heat kernel bounds we use the following
cutoff of the logarithm,
\[
 a(r) =
 \begin{cases}
  - \log r, &0 < r < 1, \\
  r - 1 - 2\log r, &1 \le r \le 2, \\
  1 - 2\log 2, &r > 2.
 \end{cases}
\]
The cutoff preserves the collision singularities and also prevents the
weight from vanishing at large pairwise distances. The latter
property is necessary for the heat kernel bounds below (note that the density
of the formal invariant measure does not have this property), see
Remark~\ref{cutoff} for further discussion.

For $\bar y \in \R^{dk}$ we put
\begin{equation}\label{phi}
 \varphi_{t, \eps}^{(k)}(\bar y) =
 \prod_{1 \le i < j \le k}\exp \left\{\frac{\nu}{N}
 a\left(\frac{|y^i - y^j|_\eps}{\sqrt {t}}\right)\right\}, \qquad
 \varphi_{t, \eps} = \varphi_{t, \eps}^{(N)}.
\end{equation}
Thus $\varphi_{t, \eps}^{(1)} = 1$.

In \eqref{cloud} the initial positions $x_J$ may depend on $N$.

\Needspace{10\baselineskip}
\begin{theorem}\label{main}
Assume \eqref{nu}. Let $T > 0$ and $k \ge 1$ be fixed.
\begin{enumerate}[label={\rm(\roman*)},leftmargin=*,itemsep=4pt]
\item\label{finite}
{\rm Uniform heat kernel bounds.} For all sufficiently large $N$
(depending only on $d, \nu, k$), $\eps \ge 0$, $t > 0$, all $x \in \R^{dN}$
and a.e.\ $\bar y \in \R^{dk}$, we have
\begin{equation}\label{heat-bounds}
 c_3\Gamma(c_4t, \bar x - \bar y)\varphi_{t, \eps}^{(k)}(\bar y)
 \le p_\eps^{(k)}(t, x, \bar y)
 \le c_1\Gamma(c_2t, \bar x - \bar y)\varphi_{t, \eps}^{(k)}(\bar y),
\end{equation}
where $c_1, c_2, c_3, c_4 > 0$ depend only on $d, \nu, k$.
In particular, for $k = 1$ the weight $\varphi_{t, \eps}^{(1)}$ equals
one, and \eqref{heat-bounds} gives two-sided Gaussian bounds.

\item {\rm Mean-field limit.} For every probability density
$\rho_0 \in L^2(\R^d)$, \eqref{mv} with initial density $\rho_0$
has a weak solution, unique in law in the class
\begin{equation}\label{class}
 \int_0^T\iint_{\R^{2d}} |y^1 - y^2|^{-\gamma}\rho_t(y^1)\rho_t(y^2)\,dy^1\,dy^2\,dt
 < \infty\quad\text{for some }\gamma > 2 .
\end{equation}
For every sequence of initial positions $x_J$ satisfying \eqref{cloud},
\begin{equation}\label{kernelconv}
 \lim_{N \to \infty}
 \sup_{\substack{\bar x \in \R^{dk}\\0 < t \le T}}
 \int_{\R^{dk}}\left|p^{(k)}(t, x, \bar y)
 - \prod_{i = 1}^k p^{\rho_0}(0, x^i, t, y^i)\right|\,d\bar y = 0.
\end{equation}
For $0 \le s < t \le T$, $x^1 \in \R^d$ and a.e.\ $y^1 \in \R^d$, with $c_i$ as in {\rm(i)} for $k = 1$,
\begin{equation}\label{limkernel}
 c_3\Gamma(c_4(t - s), x^1 - y^1)
 \le p^{\rho_0}(s, x^1, t, y^1) \le c_1\Gamma(c_2(t - s), x^1 - y^1).
\end{equation}
\end{enumerate}
\end{theorem}

Let us emphasize that the two-sided bounds in \eqref{heat-bounds}
remain valid in the mean-field limit with the same constants.
Indeed, both bounds depend on $x$ only through $\bar x$, and
$$\varphi_{t, 0}^{(k)}(\bar y) \rightarrow 1 \text{ off the diagonals as $N \rightarrow \infty$}.$$
For fixed $0 < t \le T$ and $\bar x$, we use \eqref{kernelconv}
to pass to the limit in \eqref{heat-bounds} with $\eps = 0$.
This gives, for a.e.\ $\bar y$,
\[
 c_3\Gamma(c_4t, \bar x - \bar y) \le
 \prod_{i = 1}^k p^{\rho_0}(0, x^i, t, y^i)
 \le c_1\Gamma(c_2t, \bar x - \bar y).
\]

Let us also note that the proof of the mean-field convergence in \eqref{kernelconv} uses only the one- and two-particle upper bounds. In particular, the lower bound is not needed for this convergence.

\begin{remark}[The cutoff]\label{cutoff}
The cutoff in \eqref{phi} is needed even for fixed $N$.
For the full weight $\varphi_{t, 0}$, taking $a(r) = -\log r$
for all $r > 0$ (that is, if we do not cut the logarithm) would give, up to a
time-dependent factor, the density of the formal invariant measure.
This density tends to zero when all pairwise distances tend to
infinity. The resulting upper bound with this weight, combined
at time one with the lower estimate \eqref{singularcomparison}
in Appendix~\ref{growthproof}, would give, once we let $y \to x$,
\[
 1 \le Cc^{-\frac{dN}{2}}\prod_{i < j}|x^i - x^j|^{-\frac{\nu} {N}},
\]
which cannot be true when the particles move away from each other. Thus, while the formal invariant density is a natural
reference measure for the symmetric kernel, it cannot replace
the weight $\varphi$ in the upper bound (this of course also follows from the lower heat kernel bound that we prove). For fixed $N$,
the positive lower bound on the cutoff weight is also used in the
weighted Nash inequality \eqref{nash}.
\end{remark}

\begin{remark}[SDE well-posedness and aggregation]\label{wellposedness}
The question of (weak) well-posedness of SDE \eqref{sde} is closely related to aggregation and
multiple collisions and is, in this sense, non-classical. The argument of Fournier and Jourdain
\cite[proof of Theorem~7]{FJ}, developed for the planar Keller--Segel
particle system (dimension two is particularly challenging), extends to $d \ge 3$ and gives global in time weak existence
from pairwise distinct initial positions for every fixed
$0 < \nu < 2d$ and all sufficiently large $N$.
Tardy \cite[Theorem~8]{Tardy2} recently proved well-posedness in law up to
blow-up and the Feller property for the planar system; his method
also extends to $d \ge 3$. See also Cattiaux and P\'ed\`eches
\cite{CP} for a Dirichlet-form approach.
For $\nu > 2d$, aggregation destroys global weak existence,
see cited papers. Under \eqref{nu}, the general theory of SDEs with
form-bounded drifts gives weak solutions starting from every
$x \in \R^{dN}$, including configurations with coinciding particles
\cite{KS}. These solutions can be chosen to form a Feller family,
see \cite[Theorems~2.1 and~2.2]{KS2}. See also
\cite[Theorem~6.1 and Example~6.1]{KV} for applications to particle systems.
\end{remark}

\begin{remark}[Propagation of chaos]\label{pocliterature}
For the mean-field limit in dimension $d = 2$ and $0 < \nu < 1$,
Fournier and Jourdain \cite[Theorem~6]{FJ} used estimates on the
distance between two particles to prove tightness and identify
limit points of the empirical measures as a.s.\,laws of solutions of McKean-Vlasov equation. See also Tardy \cite{Tardy} for larger range of $\nu$ going up to the critical value.

For the logarithmic interaction on the torus, Bresch, Jabin and
Wang \cite[Theorem~1.1]{BJW} obtained the quantitative estimate
\begin{equation}
\label{qpoc}
 \|f_{N, t}^{(k)} - \rho_t^{\otimes k}\|_1 \le C_{T, k}N^{-\theta}
\end{equation}
for some $\theta > 0$ and a.e.\ $t \in [0, T]$. Here $f_{N, t}^{(k)}$
is the $k$-particle marginal of an entropy solution of the Liouville
equation with product initial data, and $\rho$ is uniformly positive
and belongs to $L^\infty([0, T], W^{2, \infty}(\mathbb T^d))$.
For a uniform-in-time rate of entropic propagation of chaos on the
torus at sufficiently high temperature, see also Chodron de Courcel,
Rosenzweig and Serfaty \cite{CdCRS}.

The work of Chaudru de Raynal and Frikha \cite{CdRF} addresses
marginal density bounds and their mean-field limits for uniformly
elliptic diffusions with bounded coefficients, H\"older regularity
in space and suitable differentiability in the measure variable.
For i.i.d.\ initial positions with finite second moment,
\cite[Theorem~3.5, (3.31), (3.32)]{CdRF} gives a Gaussian upper
bound for the one-particle marginal with constants independent
of $N$, and a Gaussian-weighted density error of
order $N^{-1}$ at fixed positive times. Our focus is on the critical attractive
singularity and the control of the estimates as the regularization
is removed (their results, applied to our regularized kernels, do not produce constants uniform in $\varepsilon \downarrow 0$).

Theorem~\ref{main}{\rm(i)} gives two-sided bounds with explicit
collision weights for arbitrary deterministic initial
configurations, with constants independent of $N$, $\eps$ and
time. In the singular setting, Theorem~\ref{main}{\rm(ii)} proves
qualitative convergence under the weak convergence assumption
\eqref{cloud}, with no second-moment assumption on $\rho_0$.
The convergence is uniform in the first $k$ initial positions and
$0 < t \le T$, and the limiting Gaussian bounds have constants
independent of $\rho_0$ and $T$.

In fact, \eqref{kernelconv} yields qualitative propagation of chaos.
Let $\{X_0^j\}_{j \ge 1}$ be i.i.d.\ with density $\rho_0$. For each $N$
we take the first $N$ terms of this sequence as initial positions and
denote by $f_{N, t}^{(k)}$ the density of $\bar X_t$.
Conditioning on $X_0 = (X_0^1, \ldots, X_0^N)$ in \eqref{sde} and on
$Y_0$ in \eqref{mv}, respectively, we obtain
\[
 f_{N, t}^{(k)}(\bar y) = \E p^{(k)}(t, X_0, \bar y), \qquad
 \rho_t(y^1) = \int_{\R^d}p^{\rho_0}(0, x^1, t, y^1)\rho_0(x^1)\,dx^1 .
\]
In particular, integrating \eqref{limkernel} at $s = 0$ with respect
to $\rho_0(x^1)\,dx^1$, we obtain
\[
 c_3(\Gamma_{c_4t} \star \rho_0)(y^1) \le \rho_t(y^1)
 \le c_1(\Gamma_{c_2t} \star \rho_0)(y^1), \qquad 0 < t \le T, \ \text{a.e. }y^1 .
\]
By independence of $X_0^1, \ldots, X_0^k$,
\[
 \E\prod_{i = 1}^k p^{\rho_0}(0, X_0^i, t, y^i)
 = \rho_t^{\otimes k}(\bar y).
\]
Therefore, by the triangle inequality,
\[
 \sup_{0 < t \le T}\|f_{N, t}^{(k)} - \rho_t^{\otimes k}\|_1
 \le \E\left[\sup_{0 < t \le T}\int_{\R^{dk}}\left|p^{(k)}(t, X_0, \bar y)
 - \prod_{i = 1}^k p^{\rho_0}(0, X_0^i, t, y^i)\right|\,d\bar y\right].
\]
To see that this supremum tends to zero a.s., we apply the Strong Law of Large Numbers to a countable family of bounded continuous
functions determining weak convergence of probability measures on
$\R^d$. Thus, on a set of probability one,
\[
 \frac{1}{N - k}\sum_{j = k + 1}^N\delta_{X_0^j(\omega)}
 \rightarrow \rho_0(y^1)\,dy^1\quad\text{weakly as }N \to \infty.
\]
We fix $\omega$ in this set. Then $x_J = (X_0^{k + 1}(\omega), \ldots, X_0^N(\omega))$,
$N > k$, is a deterministic sequence satisfying \eqref{cloud}.
By \eqref{kernelconv}, given $\epsilon > 0$, there exists
$N_0 = N_0(\omega, \epsilon)$ such that for every $N \ge N_0$ the integral
in \eqref{kernelconv} is less than $\epsilon$ simultaneously for all
$\bar x \in \R^{dk}$ and $0 < t \le T$. In particular, taking
$\bar x = (X_0^1(\omega), \ldots, X_0^k(\omega))$ and then the supremum
over $0 < t \le T$, we see that the supremum under the expectation is
at most $\epsilon$ for all $N \ge N_0$.

Since both densities have integral one, this supremum is bounded by
$2$. Therefore, by the Dominated Convergence Theorem,
\begin{equation}\label{chaos}
 \lim_{N \to \infty}\sup_{0 < t \le T}
 \|f_{N, t}^{(k)} - \rho_t^{\otimes k}\|_1 = 0 .
\end{equation}
In \eqref{kernelconv} we take the absolute value of the difference
of the two densities for fixed initial positions. In \eqref{chaos}
we first average this difference over the initial positions. Thus,
for fixed $t$ and $\bar y$, contributions of opposite signs from
different initial configurations may cancel. We emphasize that an estimate on the
averaged densities does not imply Theorem~\ref{main}{\rm(ii)}.
\end{remark}

\begin{remark}[Two particles]\label{twoparticles}
For $k = 2$, the weight in \eqref{heat-bounds} is
\[
 \varphi_{t, \eps}^{(2)}(\bar y)
 = \left(\frac{\sqrt {t}}{|y^1 - y^2|_\eps}\right)^{\frac{\nu}{N}}
 \quad\text{if }\ |y^1 - y^2|_\eps < \sqrt {t} .
\]
For $x^1 = x^2$, $t > 0$, $0 < r \le \sqrt {t}$
and all sufficiently large $N$, we obtain in Section~\ref{distance}
the estimate\footnote{We write $A \asymp B$ if $cB \le A \le CB$ for some constants $0 < c \le C < \infty$.}
\[
 \PP_x(|X_t^1 - X_t^2| < r) \asymp
 \left(\frac{r}{\sqrt {t}}\right)^d
 \left(\frac{\sqrt {t}}{r}\right)^{\frac{\nu}{N}}
\]
(the constants depend only on $d$ and $\nu$, so they
are independent of $N$ and the remaining initial positions).
The first factor in the right-hand side gives the order of this probability in the absence
of interaction. The second factor tends to one for fixed $t$ and $r$ as
$N \rightarrow \infty$, but is equal to $e^{\nu N}$ for
$r = \sqrt {t}\,e^{-N^2}$. At this scale we therefore have
\[
 \PP_x(|X_t^1 - X_t^2| < r) \asymp e^{-dN^2 + \nu N}.
\]
\textit{Even an $L^1$ error bound of order $N^{-\theta}$, $\theta>0$,
for the transition densities (cf.\,\eqref{qpoc}) would give, upon integration over
$|y^1-y^2|<r$, an absolute error bound much larger than this
probability.} 

The marginal heat kernel upper bound also determines occupation times. Indeed,
for $r, T > 0$,
\[
 \E_x\int_0^T\one_{\{|X_t^1 - X_t^2| < r\}}\,dt
 = \int_0^T\int_{\{\bar y \in \R^{2d}:\,|y^1 - y^2| < r\}}
 p^{(2)}(t, x, \bar y)\,d\bar y\,dt ,
\]
where $\E_x$ is the expectation with respect to $\PP_x$.
The integration in space is over a subset of $\R^{2d}$ for every
$N$, although $p^{(2)}$ depends on all $N$ initial positions.
Fix a sequence of remaining initial positions $x_J$ satisfying
\eqref{cloud} with $k = 2$. Let $r_N > 0$ be any sequence such that
$r_N \rightarrow 0$ as $N \to \infty$. For every fixed $0 < T \le \infty$,
\eqref{contact} in Corollary~\ref{shrinking} (uses marginal heat kernel upper bound) gives
\[
 \lim_{N \to \infty}\sup_{x^1 \in \R^d}
 \left|
 \frac{1}{r_N^2}\E_{(x^1, x^1, x_J)}\int_0^T
 \one_{\{|X_t^1 - X_t^2| < r_N\}}\,dt
 - \frac{1}{4(d - 2)}
 \right| = 0.
\]
Thus the normalized expected occupation time converges to the same
constant as for two independent Brownian particles started at the
same point. This follows from the mean-field convergence in
Theorem~\ref{main}{\rm(ii)}, together with the fact that the bounded
prescribed drift vanishes under the diffusive rescaling $t = r_N^2s$.
\end{remark}

\begin{remark}[Stable-driven particles]\label{stable}
Boutiah \cite{B} has obtained two-sided heat kernel bounds for
particles driven by independent isotropic stable processes and
subject to singular pairwise attraction. His work provides a
starting point for posing the corresponding question for stable-driven
particles: to obtain heat kernel bounds for the $k$-particle
marginals, with $k$ fixed and constants independent of $N$, and to
study their behaviour under the mean-field limit.
\end{remark}

\subsection{About the proofs}\label{proofs}

1.~\textit{The upper bound.} The point of departure is the semigroup property with the remaining $N - k$ final variables
integrated out, see \eqref{composition}. We factor the marginal heat kernel
through an intermediate weighted $L^q$ space (denoted by $\mathcal L_q$ below) with $q = \alpha N$, where $\alpha > 0$
is sufficiently small and depends only on $d, \nu, k$. With this choice of $q$, taking the
$q$-th root (in H\"{o}lder inequality) compensates the exponential dependence on $N$ in the
full heat kernel estimate. At the same time, choosing $\alpha$
sufficiently small allows us to absorb the contribution of the
interaction potential (see $W$ below) into the gradient term in the energy estimate,
see \eqref{parts} and \eqref{choice}.
The two operator bounds are proved in Steps~1 and~2 of
Section~\ref{upper}.

Let us describe this factorization and the two operator bounds in more
detail. For a function $f$ of the first $k$ positions we put
\[
 (E_k f)(y) = f(\bar y).
\]
Then $p_\eps^{(k)}$ is the kernel of $P_t E_k$ with respect to
$d\bar y$, where $P_t$ is the full semigroup defined in
\eqref{semigroups}. The identity $P_2E_k = P_1(P_1E_k)$ is written
in kernel form in \eqref{composition}. By scaling (Section~\ref{scaling}),
it suffices to prove the upper bound at $t = 2$ uniformly in $\eps > 0$.

The weight in the intermediate space is needed to include functions which are
constant in the last $N - k$ variables. Indeed, when the two groups
do not interact, the marginal kernel is independent of $z_J$,
so, for $k < N$, its unweighted $L^q$ norm in these variables is infinite.
For $1 \le q < \infty$ we therefore define $\mathcal L_q$ to be the space
of measurable functions on $\R^{dN}$ satisfying
\[
 \|F\|_{\mathcal L_q} = \sup_{a \in \R^{dN}}
 \left(\int_{\R^{dN}}|F(z)|^q e^{-2\Phi_a(z)}\,dz\right)^{\frac{1}{q}} < \infty.
\]
Here $\Phi_a(z) = \sum_{i = 1}^N\sqrt{1 + |z^i - a^i|^2}$. (We could also work on a flat torus, and there would be no need for the exponentially decaying
weight in these $L^q$ estimates.)

 The semigroup identity gives
\[
 \|P_2 E_k\|_{L^1_\varphi \to L^\infty}
 \le \|P_1\|_{\mathcal L_q \to L^\infty}
    \|P_1 E_k\|_{L^1_\varphi \to \mathcal L_q},
\]
where $\varphi = \varphi_{1, \eps}^{(k)}$,
$L^1_\varphi = L^1(\R^{dk}, \varphi\,d\bar y)$ and
$L^\infty = L^\infty(\R^{dN})$ (note that $P_tE_kf$ depends on all
$N$ initial positions).

To estimate the operator norm of $P_1E_k$ we use the Doob $h$-transform in Lemma~\ref{mix}{\rm(i)}.
It separates the full operator into the operators of two isolated
groups, perturbed by the potential $-W$, where $W$ is the
nonnegative function defined in \eqref{potential}. The form bound
of $W$ with respect to $-\Delta_J$ is of order $\frac{k}{N}$,
uniformly in the first $k$ positions. Here the form-bound quantifies the smallness of the potential with respect to the Laplacian at the level of quadratic forms.

For $P_1$ we use $P_1 1 = 1$ and Proposition~\ref{full}{\rm(ii)},
which bounds a weighted $L^{r'}$ norm of the full kernel by
$C_2^N$, for a suitable fixed $r' > 1$. 

Composing the two estimates already gives the upper bound in the
cone $|\bar x - \bar y| \le \sqrt {t}$, that is, without yet the exponential factor in the Gaussian.

We obtain the sought Gaussian decay by applying ``Davies' device''
\cite{Davies} in the first $k$ variables. The conjugated semigroup
$P_t^\xi = e^{\xi \cdot \bar x}P_te^{-\xi \cdot \bar x}$,
$\xi \in \R^{dk}$, is introduced at the beginning of
Section~\ref{upper}. In Step~2{\rm(c)} of that section we bound
its $L^\infty \to L^\infty$ norm by composing through
$\mathcal L_q$ once more and using diffusive scaling. This gives
\eqref{gaussian}. Step~3 then combines it with \eqref{average}
and minimizes in $\xi$ \cite{Davies} to obtain the upper bound.

A related separation of the particles by a partial Girsanov
transform was used by Jabir, Talay and Toma\v{s}evi\'c \cite{JTT}
to obtain estimates uniform in $N$ for a particle approximation
of the one-dimensional parabolic-parabolic Keller--Segel model.
See also Toma\v{s}evi\'c \cite{Tom}. Hao, R\"ockner and Zhang
\cite[Section~5]{HRZ} used this method to obtain Krylov estimates
under subcritical Ladyzhenskaya-Prodi-Serrin condition.

\smallskip

2.~\textit{The lower bound.} Lemma~\ref{moments} gives the
moment estimates.
In Lemma~\ref{fixed} we combine these estimates with Jensen's
inequality and symmetry of the isolated semigroup to recover the
full singular weight. The nonnegativity of the function $W$
in \eqref{potential} yields the kernel comparison in
Lemma~\ref{mix}{\rm(ii)}. We use this comparison to include the
interactions with the remaining particles and obtain
\eqref{mixedlower}. Averaging this estimate
yields the marginal lower bound; see the proof following
Lemma~\ref{fixed} in Section~\ref{lower}. The passage
$\eps \downarrow 0$ is carried out at the end of that section.

\smallskip

3.~\textit{The mean-field limit.} The convergence in
\eqref{kernelconv} uses only the one- and two-particle upper
bounds. In Appendix~\ref{appendix}, Lemmas~\ref{empiricalcompact}
and~\ref{forwardlimit} establish tightness of the empirical
measures and identify their limit points as solutions of the
McKean-Vlasov equation. Lemma~\ref{forwardunique} proves
uniqueness in the class \eqref{class}. These results prove
Lemma~\ref{empiricallimit}, stated in Section~\ref{prooflimit},
which gives the empirical convergence \eqref{empirical} and the
required McKean--Vlasov solution.

To handle the singular drift we use the inverse-distance estimate
\eqref{pointmoment} in Lemma~\ref{pairdist}{\rm(ii)}. The case
$\gamma = 2$ removes the regularization away from time zero, while
for $\gamma = 1$ we use the dependence on the initial distance to
control the drift near time zero. Lemma~\ref{driftapprox} combines
these estimates with \eqref{empirical} in Lemma~\ref{empiricallimit} to prove \eqref{force}.

In Lemma~\ref{kernelstability}, testing against solutions of the
backward heat equation yields \eqref{volterra}, and Gronwall's
inequality then bounds the $L^1$ difference of the marginal heat
kernels in terms of the drift error. These lemmas give
\eqref{kernelconv}. The proof of Theorem~\ref{main}{\rm(ii)} at
the end of Section~\ref{prooflimit} passes the one-particle
two-sided bounds to the limit and proves \eqref{limkernel}.

\subsection{Exponential growth of the constant in the full upper bound}\label{growth}

As was mentioned earlier in the introduction, integrating the full upper bound of \cite[Theorem~2{\rm(i)}]{BKM}
in the remaining variables does not yield the upper bound in
\eqref{heat-bounds} with constants independent of $N$.
The full upper bound has form
\begin{equation}\label{up_bd}
 p(t, x, y) \le c_1\Gamma(c_2t, x - y)\varphi_{t, 0}(y),
\end{equation}
where $c_1, c_2$ may depend on $N$.
The following lemma concerns the singular kernel $p = p_0$.
It shows that the constant multiplying the Gaussian grows at least
exponentially in $N$, even after normalizing the cutoff weight to
equal one away from collisions. The Gaussian parameter may depend
on $N$ and tend to one.

\begin{lemma}[The constant in the full upper bound]\label{exponential}
Assume \eqref{nu}. Fix $R \ge 1$ and a continuous function
$\widetilde a:(0, \infty) \to \R$, independently of $N$, such that
\[
 \widetilde a(r) \le \log \left(1 \vee \frac {R}{r}\right), \qquad
 \widetilde a(r) = 0\quad\text{for }r \ge R.
\]
For $N \ge 2$, let $\widetilde\varphi_{t, 0}$ be the full weight
defined by \eqref{phi} with $a$ replaced by $\widetilde a$.
Suppose that there are constants $C_N, c_N > 0$ such that
\[
 p(t, x, y) \le C_N\Gamma(c_Nt, x - y)\widetilde\varphi_{t, 0}(y)
\]
for every $t > 0$, $x \in \R^{dN}$ and a.e.\ $y \in \R^{dN}$.
Then
\begin{equation}\label{constantgrowth}
 \begin{gathered}
 c_N > 1, \qquad
 C_N \ge \max \left\{c_N^{\frac{dN}{2}}, e^{\kappa(N - 1)}\right\}, \\
 \kappa = \frac{d\nu}{4\bigl(d + R^2(e^{1 + 2/d} - 1)^2\bigr)} > 0.
 \end{gathered}
\end{equation}
\end{lemma}

The proof of Lemma~\ref{exponential} is given in
Appendix~\ref{growthproof}. It uses the lower comparison from
Step~1 of the proof of Lemma~\ref{fixed}, after passage to
$\eps = 0$, followed by averaging and a dilation of the initial
configuration.
The logarithmic upper bound on $\widetilde a$ is satisfied by
$\widetilde a(r) = \log(1 \vee r^{-1})$, with $R = 1$, and by
$\widetilde a = a - \log(e/4)$, with $R = 2$.
The latter corresponds to our weight divided by its infimum.
More generally, any continuous logarithmic cutoff with a bounded
additive change near zero and zero tail satisfies this upper bound
after increasing $R$ if necessary.

The fact that the cutoff is normalized to one away from collisions does not affect the conclusion of the lemma.
Namely, adding a constant $\ell$ to a cutoff satisfying the lemma
simply multiplies the full weight by $e^{\frac{\nu\ell}{2}(N - 1)}$.
In the lower bound in \eqref{constantgrowth}
one then obtains $C_Ne^{\frac{\nu\ell}{2}(N - 1)}$.
In particular, for the normalization in \eqref{phi},
\[
 c_1 \ge \left(\frac{4}{e}\right)^{\frac{\nu(N - 1)}{2}}e^{\kappa(N - 1)},
\]
where $R = 2$ in the definition of $\kappa$.
Thus a change of normalization can transfer an exponential factor
between the constant multiplying the Gaussian and the weight,
but cannot remove it from the full upper bound.

\medskip

\noindent\textbf{Acknowledgements.} The author expresses his gratitude to
S.\,E. Boutiah for useful discussions.

\medskip

\makeatletter
\let\savedtocwrite\@tocwrite
\let\@tocwrite\@gobbletwo
\section*{Motivation and AI usage}
\let\@tocwrite\savedtocwrite
\makeatother

The question addressed in this paper was the author's main motivation when he was working, alongside his coauthors, on \cite{BK,BKM}, which concern heat kernel bounds for the attractive logarithmic gas \eqref{sde} for fixed $N$. 
Regarding the details of the proofs in this work, the author used OpenAI GPT Astra 6 and 6.3 rather substantially to write down the proof of the upper bound, which can be viewed as a considerable refinement of the corresponding argument and result in \cite{BK}, and also to work out the proof of the passage to the mean-field limit for the heat kernels. The proof of the lower bound (not needed for the mean-field limit, see above) is considerably simpler than what the author had in mind (simpler compared to \cite{BKM, FKS,St}) and was proposed by GPT Astra. 

\bigskip

\section{Notations and scaling}\label{preliminary}

\subsection{Notations}

Throughout this section we assume $\eps > 0$.

We recall that $K_\eps(w) = \nabla\log |w|_\eps$, $w \in \R^d$, and put
\[
 V_\eps(w) = \Div K_\eps(w) = \Delta\log |w|_\eps
 = \frac{d - 2}{|w|_\eps^2} + \frac{2\eps}{|w|_\eps^4}.
\]
For a nonempty set $S \subseteq \{1, \ldots, N\}$ we denote by $-b_{\eps, S}$
the drift of the particles in $S$ interacting only among themselves,
i.e.
\[
 b_{\eps, S}^i(y_S) = \frac{\nu}{N}
 \sum_{\substack{j \in S\\j \ne i}}K_\eps(y^i - y^j), \qquad i \in S.
\]
Taking the divergence in $y_S$ we obtain
\[
 \Div b_{\eps, S}(y_S) = \frac{2\nu}{N}
 \sum_{\substack{i < j\\i, j \in S}}V_\eps(y^i - y^j),
\]
since each pair contributes twice. The coefficient of interaction
is still $\frac{\nu}{N}$, so the strength of attraction in this
system of $|S|$ particles is $\frac{|S|}{N}\nu \le \nu$.

Further, we put
\[
 \Phi_a(w) = \sqrt{1 + |w - a|^2}, \qquad a, w \in \R^d, \qquad
 \Phi_{x_S}(y_S) = \sum_{i \in S}\Phi_{x^i}(y^i).
\]
For $S = \{1, \ldots, N\}$ we write $b_\eps$ and $\Phi_x$. In particular,
if $k < N$, then $\Phi_x(y) = \Phi_{\bar x}(\bar y) + \Phi_{x_J}(y_J)$.

For a weight $\varphi$ on $\R^m$ we write
\[
 \av{f} = \int_{\R^m} f(y)\,dy, \qquad
 L^p_\varphi = L^p(\R^m, \varphi\,dy), \qquad
 \|f\|_{p, \varphi} = \av{|f|^p\varphi}^{\frac{1}{p}}, \quad 1 \le p < \infty .
\]
We omit the subscript $\varphi$ if $\varphi = 1$.
The letters $C, c$, with or without indices, denote positive constants.
Each symbol denotes a fixed constant within the argument in which it
is used. Different constants are distinguished by indices, whose
numbering starts anew in each proof.

\subsection{Scaling}\label{scaling}

Let us explain why
it suffices to prove the heat kernel bounds at time $2$ uniformly
in $\eps > 0$. For $\lambda, s > 0$ we have
\[
 p_\eps^{(k)}(\lambda s, x, \bar y)
 = \lambda^{-\frac{dk}{2}}p_{\eps/\lambda}^{(k)}
 \left(s, \frac{x}{\sqrt{\lambda}}, \frac{\bar y}{\sqrt{\lambda}}\right),
 \qquad
 \varphi_{\lambda s, \eps}^{(k)}(\bar y)
 = \varphi_{s, \eps/\lambda}^{(k)}\left(\frac{\bar y}{\sqrt{\lambda}}\right).
\]
For $k = N$ we rescale the heat equation and use $K_\eps(\sqrt{\lambda}\,w) = \lambda^{-1/2}K_{\eps/\lambda}(w)$.
For $k < N$ we integrate the full kernel in $y_J$ and put
$y_J = \sqrt{\lambda}\,z_J$. The Jacobian $\lambda^{\frac{d(N - k)}{2}}$
reduces the factor $\lambda^{-\frac{dN}{2}}$ to
$\lambda^{-\frac{dk}{2}}$. The second identity follows from
\eqref{phi}. Taking $s = 2$ and $\lambda = t/2$ in the first identity,
we obtain
\[
 p_\eps^{(k)}(t, x, \bar y) = \left(\frac{2}{t}\right)^{\frac{dk}{2}}
 p_{2\eps/t}^{(k)}
 \left(2, \sqrt{\frac{2}{t}}\,x, \sqrt{\frac{2}{t}}\,\bar y\right).
\]

In Sections~\ref{upper} and~\ref{lower} we bound
$p_\eps^{(k)}(2, x, \bar y)$ from above and below by constant
multiples of $e^{-c_1|\bar x - \bar y|^2}\varphi_{1, \eps}^{(k)}(\bar y)$
and $e^{-c_2|\bar x - \bar y|^2}\varphi_{1, \eps}^{(k)}(\bar y)$,
respectively, where $c_1, c_2 > 0$ are fixed. For each fixed $c > 0$
and $w \in \R^{dk}$ we have
\[
 \left(\frac{2}{t}\right)^{\frac{dk}{2}}e^{-\frac{2c|w|^2}{t}}
 = \left(\frac{\pi}{c}\right)^{\frac{dk}{2}}
 \Gamma\left(\frac{t}{8c}, w\right).
\]
In particular, the normalization of the Gaussian density introduces
a factor independent of $N$. Further, by \eqref{phi},
\[
 \varphi_{1, 2\eps/t}^{(k)}\left(\sqrt{\frac{2}{t}}\,\bar y\right)
 = \varphi_{t/2, \eps}^{(k)}(\bar y).
\]
By the definition of $a$, $0 \le -a'(r) \le 1/r$ for $r > 0$.
Integrating the bounds on $-a'$ over $[r, \sqrt{2}\,r]$, we obtain
$0 \le a(r) - a(\sqrt{2}\,r) \le \frac{1}{2}\log 2$. Applying this inequality
to each of the $\frac{k(k - 1)}{2}$ pairs, we obtain
\[
 \varphi_{t/2, \eps}^{(k)}(\bar y)
 \le \varphi_{t, \eps}^{(k)}(\bar y)
 \le 2^{\frac{\nu k(k - 1)}{4N}}\varphi_{t/2, \eps}^{(k)}(\bar y).
\]
We use the first inequality for the upper bound and the second for
the lower bound. Thus for fixed $k$ we obtain \eqref{heat-bounds}
for all $t > 0$ with constants independent of $N$ and $\eps$.

\section{A refined full upper heat kernel bound via Moser's iterations}\label{many-particle}

We begin the proof of Theorem~\ref{main}{\rm(i)} with a quantitative
refinement of the upper bound in \cite[Theorem~2{\rm(i)}]{BKM}.
Namely, in Proposition~\ref{full}{\rm(i)} the factor in front of
the Gaussian grows at most exponentially in $N$, while the constant
$c$ in $\Gamma(c, x - y)$ is independent of $N$.

Throughout this section we assume $\eps > 0$. The integrals and
norms are taken over $\R^{dN}$ unless otherwise indicated.
The constants $C, c$, with or without indices, depend only on $d, \nu$
and can be chosen uniformly if we decrease $\nu$.

\begin{proposition}\label{full}
Let $N \ge 2$ and $\eps > 0$.
\begin{enumerate}[label={\rm(\roman*)},leftmargin=*,itemsep=4pt]
\item For all $x, y \in \R^{dN}$ we have
\[
 p_\eps(1, x, y) \le C^N\Gamma(c, x - y)\varphi_{1, \eps}(y).
\]
\item If $r > 1$ and $r\nu < 2d$, then
\[
 \sup_{x \in \R^{dN}}\|e^{\Phi_x}p_\eps(1, x, \cdot)\|_r \le C_r^N,
\]
where $C_r$ depends only on $d, \nu, r$ and is independent of $N$
and $\eps$.
\end{enumerate}
\end{proposition}

\begin{proof}
We follow the proof in Appendix~B of \cite{BKM} (which, in turn, follows \cite{FS}, see also \cite{KS3}), keeping track of
the dependence on $N$ in the Nash inequality and in Moser's iterations.
We first obtain the estimate for the symmetric operator corresponding
to the cutoff weight $\varphi_{1, \eps}$. In Step~4 we pass to the
original operator. This changes the constant in the Gaussian and
introduces a factor which grows at most exponentially in $N$.

\smallskip
\emph{Step 1.}~We first prove the form bounds \eqref{forms},
which will be used to control the drift. We recall that
\[
 \Lambda_\eps = -\Delta + b_\eps \cdot \nabla
 = -\psi_\eps^{-1}\Div(\psi_\eps\nabla), \qquad
 \psi_\eps(y) = \prod_{i < j}|y^i - y^j|_\eps^{-\frac{\nu}{N}},
 \qquad b_\eps = -\nabla\log \psi_\eps.
\]
We will use the following two consequences of the many-particle
Hardy inequality. For $v \in W^{1, 2}(\R^{dN})$ we have
\begin{equation}\label{forms}
 \av{(\Div b_\eps)v^2} \le \frac{2\nu}{d - 2}\|\nabla v\|_2^2, \qquad
 \|b_\eps v\|_2^2 \le \frac{\nu^2}{(d - 2)^2}\|\nabla v\|_2^2.
\end{equation}
Indeed, we put $F = (F_1, \ldots, F_N)$, where
$F_i = \sum_{j \ne i}K_\eps(y^i - y^j)$. Since $K_\eps$ is odd,
$\sum_i F_i = 0$. We obtain the first identity below by pairing
the terms with indices $(i, j)$ and $(j, i)$, and the second by
expanding the squares and using $\sum_i F_i = 0$.
\[
 \sum_i|F_i|^2 = \sum_{i < j}(F_i - F_j) \cdot K_\eps(y^i - y^j), \qquad
 \sum_{i < j}|F_i - F_j|^2 = N\sum_i|F_i|^2.
\]
Thus, by the Cauchy--Schwarz inequality,
\begin{equation}\label{algebra}
 |F|^2 \le N\sum_{i < j}|K_\eps(y^i - y^j)|^2
 \le \frac {N}{d - 2}\sum_{i < j}V_\eps(y^i - y^j).
\end{equation}
For $v \in C_c^\infty(\R^{dN})$ we expand the square and integrate the mixed
term by parts. Since $\Div F = 2\sum_{i < j}V_\eps(y^i - y^j)$,
\begin{align*}
 0 \le \left\|\nabla v + \frac{d - 2}{N} Fv\right\|_2^2
 & = \|\nabla v\|_2^2 - \frac{d - 2}{N}\av{(\Div F)v^2}
                + \frac{(d - 2)^2}{N^2}\|Fv\|_2^2\\
 & \le \|\nabla v\|_2^2 - \frac{d - 2}{N}
                \sum_{i < j}\av{V_\eps(y^i - y^j)v^2}.
\end{align*}
The last inequality follows from \eqref{algebra}.
By approximation the estimate extends to $v \in W^{1, 2}(\R^{dN})$.
Together with \eqref{algebra} and $b_\eps = \frac{\nu}{N}F$ this
proves \eqref{forms}.
Since $\frac{|S|}{N}\nu \le \nu$, the same estimates hold for
$b_{\eps, S}$ and $v \in W^{1, 2}(\R^{d|S|})$.

\smallskip
\emph{Step 2.}~We will prove the weighted Nash inequality
\eqref{nash}, which will be used in Moser's iterations in Step~3.
We first estimate the weight and compare the weighted Dirichlet
integral with the unweighted one.

Since $a(r) = -\log r$ for $0 < r \le 1$ and
$\log(e/4) \le a(r) \le 0$ for $r \ge 1$, we have, for all $r > 0$,
\begin{equation}\label{compare}
 \left(\frac{e}{4}\right)^{\frac{\nu}{N}}(1 \vee r^{-1})^{\frac{\nu}{N}}
 \le e^{\frac{\nu}{N}a(r)} \le (1 \vee r^{-1})^{\frac{\nu}{N}}.
\end{equation}
We put $\varphi = \varphi_{1, \eps}$ and
\[
 R = \log \frac{\varphi}{\psi_\eps}
   = \frac{\nu}{N}\sum_{i < j}\left(a(|y^i - y^j|_\eps) + \log |y^i - y^j|_\eps\right).
\]
By the definition of $a$, $a(r) + \log r = 0$ for $0 < r < 1$ and
$w \mapsto a(|w|_\eps) + \log |w|_\eps$ has bounded first and second
weak derivatives, uniformly in $\eps$. Therefore
\begin{equation}\label{R}
 \varphi \ge e^{-C_1N}, \qquad |\nabla R| \le C_2\sqrt {N}, \qquad
 \|\nabla^2R\|_{\rm op} \le C_3, \qquad |\Delta R| \le dC_3N.
\end{equation}
The first estimate holds with $C_1 = \frac{\nu}{2}\log(4/e)$, by
multiplying the lower bounds in \eqref{compare} over the $\binom {N}{2}$
pairs. Further, each $\nabla_iR$ is a sum of $N - 1$ terms, each
bounded in absolute value by $C_2/N$.
For $\xi = (\xi^1, \ldots, \xi^N) \in \R^{dN}$ we have
\[
 |(\nabla^2 R\,\xi) \cdot \xi|
 \le \frac{C_3}{N}\sum_{i < j}|\xi^i - \xi^j|^2 \le C_3|\xi|^2 .
\]
Taking the trace gives the last estimate in \eqref{R}.

Let $v = u\sqrt{\varphi}$, $u \in C_c^\infty(\R^{dN})$. Since
$-\Delta\log \varphi = \Div b_\eps - \Delta R$, integration by parts
and \eqref{forms} give
\begin{align*}
 \|\nabla v\|_2^2
 & = \av{\sqrt{\varphi}\,\nabla u \cdot \nabla v}
       + \tfrac{1}{4}\av{(-\Delta\log \varphi)v^2}\\
 & \le \|\nabla u\|_{2, \varphi}\|\nabla v\|_2 +
       \frac{\nu}{2(d - 2)}\|\nabla v\|_2^2 + \frac{dC_3}{4}N\|v\|_2^2.
\end{align*}
By \eqref{nu} it follows that
$\|\nabla v\|_2^2 \le C_4\|\nabla u\|_{2, \varphi}^2 + C_5N\|u\|_{2, \varphi}^2$.
We now apply Plancherel's identity. On the ball $|\xi| \le L$
we estimate $|\widehat v(\xi)|$ by $\|v\|_1$, and on its complement
we use $1 \le |\xi|^2/L^2$. Thus
\[
 \|v\|_2^2 \le (2\pi)^{-dN}|B_1^{dN}|L^{dN}\|v\|_1^2
                      + L^{-2}\|\nabla v\|_2^2 .
\]
We choose $L$ so that the first term is $\frac{1}{2}\|v\|_2^2$.
Then
\[
 \|\nabla v\|_2^2 \ge \tfrac{1}{2} L^2\|v\|_2^2
 \ge c_1dN\|v\|_2^{2 + \frac{4}{dN}}\|v\|_1^{-\frac{4}{dN}},
\]
where $B_1^{dN}$ is the unit ball in $\R^{dN}$ and
$|B_1^{dN}|^{2/(dN)} \le C_6/(dN)$ by Stirling's Formula. Now $\|v\|_2 = \|u\|_{2, \varphi}$ and, by \eqref{R},
$\|v\|_1 \le e^{C_1N/2}\|u\|_{1, \varphi}$. Raising the latter constant
to the power $4/(dN)$ gives a constant independent of $N$. We
arrive at the weighted Nash inequality
\begin{equation}\label{nash}
 \|\nabla u\|_{2, \varphi}^2 + C_7dN\|u\|_{2, \varphi}^2
 \ge c_2dN\|u\|_{2, \varphi}^{2 + \frac{4}{dN}}
                        \|u\|_{1, \varphi}^{-\frac{4}{dN}}.
\end{equation}
Here $C_7 = C_5/(dC_4)$ and $c_2 = c_1e^{-2C_1/d}/C_4$.
The factor $dN$ on the right of \eqref{nash} will cancel the
factor $\frac{1}{dN}$ arising upon differentiation in the next step.

\smallskip
\emph{Step 3.}~We put $A = -\varphi^{-1}\Div(\varphi\nabla)$.
The operator $A$ is symmetric in $L^2_\varphi$, with quadratic form
$\|\nabla f\|_{2, \varphi}^2$. To obtain the Gaussian factor, we
estimate the semigroup after multiplication by exponential weights.

\smallskip
{\rm(a)}~We first obtain a bound from $L^{p/2}_\varphi$ to
$L^p_\varphi$, $p \ge 4$. For a bounded real-valued Lipschitz
function $\zeta$ on $\R^{dN}$ we put
\[
 u(s) = e^\zeta e^{-sA}e^{-\zeta}f, \qquad 0 \le f \in C_c^\infty(\R^{dN}).
\]
For $p \ge 2$, writing $g = u^{p/2}$ and integrating by parts, we obtain
\begin{align*}
 \frac{d}{ds}\|u\|_{p, \varphi}^p
 & = -p\av{\nabla(e^\zeta u^{p - 1}) \cdot \nabla(e^{-\zeta}u)\varphi}\\
 & = -4\left(1 - \frac{1}{p}\right)\|\nabla g\|_{2, \varphi}^2
  + 2(p - 2)\av{g\nabla g \cdot \nabla\zeta\,\varphi}
  + p\|g\nabla\zeta\|_{2, \varphi}^2 .
\end{align*}
We can first carry out the calculations on balls with zero Dirichlet
boundary condition and then let their radii tend to infinity, since
the estimates are independent of the radius. By Young's inequality,
\[
 \frac{d}{ds}\|u\|_{p, \varphi}^p
 \le -c_3\|\nabla u^{\frac{p}{2}}\|_{2, \varphi}^2 +
 C_8p^2\|\nabla\zeta\|_\infty^2\|u\|_{p, \varphi}^p.
\]
We now apply \eqref{nash} to $g$, taking into account that
$\|g\|_{1, \varphi} = \|u\|_{p/2, \varphi}^{p/2}$ and
$\|g\|_{2, \varphi}^2 = \|u\|_{p, \varphi}^p$. Multiplying the resulting
differential inequality by $-\frac{2}{dN}(\|u\|_{p, \varphi}^p)^{-1 - 2/(dN)}$,
we obtain, for $p \ge 4$,
\[
 \frac{d}{ds}\|u\|_{p, \varphi}^{-\frac{2p}{dN}}
 + C_9\left(1 + \frac{p^2}{dN}\|\nabla\zeta\|_\infty^2\right)
               \|u\|_{p, \varphi}^{-\frac{2p}{dN}}
 \ge c_4\|u\|_{\frac{p}{2}, \varphi}^{-\frac{2p}{dN}} .
\]
Here $C_9 = \max \{2c_3C_7, 2C_8\}$ and $c_4 = 2c_3c_2$.
On the other hand, replacing $p$ by $p/2$ in the energy estimate
and dropping the gradient term, we obtain
\[
 \|u(s)\|_{\frac{p}{2}, \varphi} \le
 e^{\frac{C_8p}{2}\|\nabla\zeta\|_\infty^2s}\|f\|_{\frac{p}{2}, \varphi}.
\]
This gives a lower bound on the right-hand side of the differential
inequality since the exponent $-\frac{2p}{dN}$ is negative.
We multiply the differential inequality for
$\|u\|_{p, \varphi}^{-\frac{2p}{dN}}$ by its integrating factor and
integrate in time from $0$ to $s$.
Raising the resulting inequality to the power $-dN/(2p)$ and using
positivity and density, we obtain
\[
 \|e^\zeta e^{-sA}e^{-\zeta}\|_{L_\varphi^{\frac{p}{2}} \to L_\varphi^p}
 \le \left(\frac{C_{10}}{s}\right)^{\frac{dN}{2p}}
 \exp \left\{C_{11}s\left(\frac{dN}{p} + p\|\nabla\zeta\|_\infty^2\right)\right\}.
\]

\smallskip
{\rm(b)}~We now obtain a bound from $L^2_\varphi$ to $L^\infty$
by iteration. We take $p_j = 2^{j + 2}$, $j \ge 0$, on intervals of lengths
$s_j = 12s/p_j^2$. This choice ensures that
$\sum_j s_j = s$ and $\sum_j p_js_j = 6s$. After $j + 1$ steps we use
the $L^{p_j}_\varphi \to L^{p_j}_\varphi$ estimate on the time
interval of length $s - \sum_{i = 0}^j s_i = 4s/p_j^2$.
The product of the factors $(C_{10}/s_j)^{dN/(2p_j)}$ is bounded by
$C_{12}^Ns^{-dN/4}$ since $\sum_j1/p_j = 1/2$ and
$\sum_j p_j^{-1}\log p_j < \infty$. Letting $j \to \infty$ we obtain
\[
 \|e^\zeta e^{-sA}e^{-\zeta}\|_{L_\varphi^2 \to L^\infty}
 \le C_{12}^N s^{-\frac{dN}{4}}\exp \{C_{13}s(dN + \|\nabla\zeta\|_\infty^2)\}.
\]

\smallskip
{\rm(c)}~We now use duality and the semigroup property to obtain
a Gaussian bound for the kernel. We denote by $q$ the kernel of
$e^{-sA}$ with respect to $\varphi\,dy$.
The adjoint of the operator in the last estimate is obtained by
replacing $\zeta$ by $-\zeta$. By duality we thus have the same
bound from $L^1_\varphi$ to $L^2_\varphi$. Composing the two bounds
at time $1/2$ gives a bound from $L^1_\varphi$ to $L^\infty$ at
time one, i.e.\ a bound on $e^{\zeta(x) - \zeta(y)}q(1, x, y)$. Thus
\[
 q(1, x, y) \le C_{14}^N\exp \{C_{13}\|\nabla\zeta\|_\infty^2 + \zeta(y) - \zeta(x)\}.
\]
Here $C_{14} = C_{12}^2 2^{d/2}e^{dC_{13}}$.
We take $\zeta(y) = (-L) \vee ((\beta \cdot y) \wedge L)$,
$\beta \in \R^{dN}$. Letting $L \to \infty$ and minimizing in $\beta$,
we obtain
$q(1, x, y) \le C_{14}^N e^{-c_5|x - y|^2}$, where $c_5 = (4C_{13})^{-1}$. For fixed $N$, $\eps > 0$,
$\varphi$ and $\varphi^{-1}$ are bounded and $\nabla\log \varphi$
is Lipschitz. Thus we can use continuous versions of the kernels.

\smallskip
\emph{Step 4.}~We now pass from $q$ to $p_\eps$. Since
$\log \varphi = \log \psi_\eps + R$, we have
$\Lambda_\eps = A + \nabla R \cdot \nabla$. Applying both sides to
$e^{R/2}f$ and using the product rule gives
\[
 e^{-\frac{R}{2}}\Lambda_\eps e^{\frac{R}{2}}
 = A + \tfrac{1}{2} AR + \tfrac{1}{4}|\nabla R|^2 ,
\]
where $AR$ acts by multiplication. Let us show that $|AR| \le C_{15}N$, with $C_{15} = (d + \nu)C_3$.
Indeed, interchanging $y^i$ and $y^j$ and using the symmetry of $R$
and the bound on its Hessian in \eqref{R}, we obtain
$|\nabla_iR - \nabla_jR| \le 2C_3|y^i - y^j|$.
The contribution of the pair $(i, j)$ to $\nabla_i\log \varphi$ is
bounded in absolute value by $\nu/(N|y^i - y^j|)$ since $|ra'(r)| \le 1$.
Pairing it with $\nabla_iR - \nabla_jR$ and summing in $i < j$, we obtain
$|\nabla\log \varphi \cdot \nabla R| \le \nu C_3N$. This and \eqref{R}
prove the assertion. The potential in the conjugated operator is
therefore bounded in absolute value by $C_{16}N$, where
$C_{16} = \frac{1}{2}C_{15} + \frac{1}{4}C_2^2$. By the parabolic comparison
principle, its semigroup applied to $f \ge 0$ is bounded above by
$e^{C_{16}Nt}e^{-tA}f$. Thus its kernel at time one, with respect to
$\varphi(y)\,dy$, is bounded by $e^{C_{16}N}q(1, x, y)$. Returning to $\Lambda_\eps$
and Lebesgue measure, we obtain
\[
 p_\eps(1, x, y) \le
 e^{\frac{R(x) - R(y)}{2} + C_{16}N}\,q(1, x, y)\varphi(y)
 \le e^{\frac{C_2}{2}\sqrt {N}|x - y| + C_{16}N}\,q(1, x, y)\varphi(y).
\]
We can first carry out the argument on balls with Dirichlet boundary
condition and then let their radii tend to infinity. Absorbing the
term $\frac{C_2}{2}\sqrt {N}|x - y|$ into half of the Gaussian exponent,
we obtain
\[
 p_\eps(1, x, y) \le C_{17}^N e^{-c_6|x - y|^2}\varphi(y), \qquad
 C_{17} = C_{14}e^{C_{16} + C_2^2/(8c_5)}, \quad c_6 = \frac{c_5}{2}.
\]
Thus {\rm(i)} holds with $c = (4c_6)^{-1}$ and
$C = C_{17}(\pi/c_6)^{d/2}$.

\smallskip
\emph{Step 5.}~We now prove {\rm(ii)}. Multiplying the bound in
{\rm(i)} by $e^{\Phi_x}$, we use
$\Phi_x(y) \le N + \sqrt {N}|y - x|$ to obtain
\[
 e^{\Phi_x(y)}p_\eps(1, x, y) \le C_{18}^N e^{-c_7|x - y|^2}\varphi(y),
 \qquad C_{18} = C_{17}e^{1 + 1/(2c_6)}, \quad c_7 = \frac{c_6}{2}.
\]
It remains to integrate the product
of the singular factors against a Gaussian. We put
$w_{ij} = 1 \vee |y^i - y^j|_\eps^{-1}$. By \eqref{compare} and
the arithmetic-geometric mean inequality, cf.\ \cite[(6.3)]{BKM},
\begin{equation}\label{amgm}
 \varphi(y)^r \le \prod_{i < j}w_{ij}^{\frac{r\nu}{N}}
 = \left(\prod_{i = 1}^N\prod_{j \ne i}w_{ij}^{\frac{r\nu}{2}}\right)^{\frac{1}{N}}
 \le \frac{1}{N}\sum_{i = 1}^N\prod_{j \ne i}w_{ij}^{\frac{r\nu}{2}}.
\end{equation}
The equality holds since each pair occurs twice. In the $i$th
summand we fix $y^i$ and integrate separately in each of the
remaining $N - 1$ variables. Each integral is bounded uniformly
in $x^j$ and $y^i$ since, for each $c_0 > 0$,
\begin{equation}\label{oneint}
 \sup_{a, b \in \R^d}\int_{\R^d} e^{-c_0|w - a|^2}
 (1 \vee |w - b|^{-1})^\alpha\,dw < \infty, \qquad 0 < \alpha < d .
\end{equation}
Indeed, on $|w - b| < 1$ we bound the Gaussian by one, and on the
complement we integrate the Gaussian. We now apply \eqref{oneint}
with $c_0 = rc_7$ and $\alpha = \frac{r\nu}{2} < d$, and denote its
upper bound by $C_{r, 1} \ge 1$. Integrating the remaining Gaussian
in $y^i \in \R^d$ gives $(\pi/(rc_7))^{d/2}$. With
$C_{r, 2} = \max \{C_{r, 1}, (\pi/(rc_7))^{d/2}\}$, we therefore obtain
\[
 \|e^{\Phi_x}p_\eps(1, x, \cdot)\|_r
 \le \big(C_{18}C_{r, 2}^{1/r}\big)^N.
\]
This proves {\rm(ii)} with $C_r = C_{18}C_{r, 2}^{1/r}$.
\end{proof}

\section{Integral upper heat kernel bound in the last $N - k$ variables}\label{partial}

Throughout this section we assume $\eps > 0$.
For each nonempty $S$ we consider the Feller semigroup
\begin{equation}\label{semigroups}
 P_t^S = e^{-t\Lambda_S}\quad\text{on }C_\infty(\R^{d|S|}), \qquad
 \Lambda_S = -\Delta_S + b_{\eps, S} \cdot \nabla_S .
\end{equation}
For fixed $N$ and $\eps > 0$ the drifts are smooth and bounded.
We denote by $p_{\eps, S}$ the kernel of $P_t^S$ with respect to Lebesgue
measure. For the full system we write $\Lambda = \Lambda_\eps$,
$P_t = e^{-t\Lambda}$ on $C_\infty(\R^{dN})$ and $p_\eps$.
The kernels extend these semigroups to bounded Borel functions.
By the parabolic maximum principle $P_t^S$ preserves positivity and $P_t^S1 = 1$.

In this section the constants $C, c$, with or without indices, depend only on $d, \nu, k$ unless
otherwise indicated. In particular, they are independent of $N$ and $\eps$.

Let $k < N$. The kernel $p_{\eps, I}(1, \bar z, \bar y)$ takes into account
only the interactions among the first $k$ particles. By
Proposition~\ref{full}{\rm(i)}, applied with strength $\frac{k\nu}{N} \le \nu$,
\begin{equation}\label{isolated}
 p_{\eps, I}(1, \bar z, \bar y)
 \le C_0 e^{-c_0|\bar z - \bar y|^2}\varphi_{1, \eps}^{(k)}(\bar y).
\end{equation}
The constants $C_0, c_0$ in \eqref{isolated} are independent of $N$. For $k = 1$ the kernel is Gaussian. (We emphasize that we consider here the heat kernel of the semigroup of \textit{isolated} first $k$ particles, not the $k$-marginal heat kernel.)

Our aim is to include the interactions between $I$ and $J$. In
Lemma~\ref{mix} we reduce this problem to estimating a nonnegative
function $W$ which enters the conjugated operator with a minus sign.
We will also use $W \ge 0$ for the lower bound in
Section~\ref{lower}. The main result of this section is
Proposition~\ref{partialbound}. We obtain the upper bound
\eqref{isolated} for $p_\eps^{(k)}(1, z, \bar y)$ in a weighted $L^q$
norm in $z_J$, with $q$ proportional to $N$. In Section~\ref{upper}
we will see why integration in the \textit{initial} positions $z_J$
is useful even though the desired bound is pointwise in $x$.

We put $$r_{ij}(z) = |z^i - z^j|_\eps$$ and
\[
 h(z) = \prod_{i \in I, \,j \in J}r_{ij}(z)^{-\frac{\nu}{2N}} .
\]
Thus $h^2$ is the part (factor) of $\psi_\eps$ corresponding to pairs with
one index in each group.

\begin{lemma}[Decoupling]\label{mix}
\begin{enumerate}[label={\rm(\roman*)},leftmargin=*,itemsep=4pt]
\item On $C_c^\infty(\R^{dN})$ we have
\begin{equation}\label{conjugation}
 h\Lambda h^{-1} = \Lambda_I + \Lambda_J - W, \qquad
 0 \le W(z) \le \frac{\nu}{N}\sum_{i \in I, \,j \in J}V_\eps(z^i - z^j).
\end{equation}
\item Let $T_t(z, y)$ be the kernel of
$T_t = e^{-t(\Lambda_I + \Lambda_J - W)}$ on $C_\infty(\R^{dN})$. Then
\begin{equation}\label{kernelidentity}
 p_\eps(t, z, y) = \frac{h(y)}{h(z)}T_t(z, y)
 \ge \frac{h(y)}{h(z)}p_{\eps, I}(t, \bar z, \bar y)p_{\eps, J}(t, z_J, y_J).
\end{equation}
\end{enumerate}
\end{lemma}

\begin{proof}
{\rm(i)}~Since $-2\nabla\log h = b_\eps - (b_{\eps, I}, b_{\eps, J})$,
the product rule gives the identity in \eqref{conjugation} with
\begin{equation}\label{potential}
 W = \frac{(\Lambda_I + \Lambda_J)h}{h}
 = \frac{\nu}{N}\sum_{i \in I, \,j \in J}V_\eps(z^i - z^j)
 - \frac{1}{4}\big(|b_\eps|^2 - |b_{\eps, I}|^2 - |b_{\eps, J}|^2\big).
\end{equation}
Here the three drifts are evaluated at $z, \bar z, z_J$, respectively.
In view of \eqref{potential}, to prove the two bounds on $W$ in
\eqref{conjugation} it suffices to estimate the difference of the
three squares in terms of the distances between particles in
different groups. We will prove that
\begin{equation}\label{mixed}
 0 \le |b_\eps|^2 - |b_{\eps, I}|^2 - |b_{\eps, J}|^2
 \le \frac{2\nu^2(N - 1)}{N^2}\sum_{i \in I, \,j \in J}r_{ij}(z)^{-2}.
\end{equation}
The first inequality gives the upper bound on $W$. By the second,
\[
 W(z) \ge \frac{\nu}{N}\left(d - 2 - \frac{\nu(N - 1)}{2N}\right)
       \sum_{i \in I, \,j \in J}r_{ij}(z)^{-2} \ge 0,
\]
where we used $V_\eps(w) \ge (d - 2)|w|_\eps^{-2}$ and \eqref{nu}.

It remains to prove \eqref{mixed}. We adapt the decomposition of the
square of the drift into contributions of pairs and triples used in
\cite[Section~5.1, proof of Lemma~1, Steps~1 and~2]{BK}. Here we need
a pointwise bound for the regularized drift involving only pairs
$i \in I$, $j \in J$.

For brevity we write $r_{ij} = r_{ij}(z)$. By the definition in
Section~\ref{notations},
\[
 b_\eps^i(z) = \frac{\nu}{N}\sum_{j \ne i}K_\eps(z^i - z^j),
 \qquad K_\eps(w) = \frac{w}{|w|^2 + \eps}.
\]
Taking out the common factor $\frac{\nu^2}{N^2}$ in the expansion
of $|b_\eps^i(z)|^2$, we obtain
\[
 \left|\sum_{j \ne i}K_\eps(z^i - z^j)\right|^2
 = \sum_{j \ne i}|K_\eps(z^i - z^j)|^2
 + 2\sum_{\substack{j < \ell\\j, \ell \ne i}}
 K_\eps(z^i - z^j) \cdot K_\eps(z^i - z^\ell).
\]
We sum over $i$ and subtract the corresponding expressions for $I$
and $J$. All terms with indices entirely in $I$ or entirely in $J$
cancel. In the first sum each remaining pair occurs twice, once
for each choice of the outer index. Thus the contribution of the
pairs is
\[
 2\sum_{i \in I, \,j \in J}|K_\eps(z^i - z^j)|^2
 \le 2\sum_{i \in I, \,j \in J}r_{ij}^{-2}.
\]
The second sum gives three terms for each remaining triple, one
from the square of the drift of each of the three particles.
An individual scalar product can be negative, so we first add the
three terms.

Let $i, \ell$ belong to the same group and $j$ to the other. We put
\[
 a = |z^i - z^\ell|, \qquad b = |z^i - z^j|, \qquad c = |z^\ell - z^j|,
\]
and denote by $\mathcal A$ the area of the triangle with these sides.
Since $2(z^i - z^j) \cdot (z^i - z^\ell) = a^2 + b^2 - c^2$, the contribution
of the triple, with outer index $i$, $\ell$ and $j$ in turn, is
\[
 \begin{aligned}
 &\frac{a^2 + b^2 - c^2}{(a^2 + \eps)(b^2 + \eps)}
 + \frac{a^2 + c^2 - b^2}{(a^2 + \eps)(c^2 + \eps)}
 + \frac{b^2 + c^2 - a^2}{(b^2 + \eps)(c^2 + \eps)}\\
 &\qquad =
 \frac{2(a^2b^2 + a^2c^2 + b^2c^2) - a^4 - b^4 - c^4 + \eps(a^2 + b^2 + c^2)}
 {(a^2 + \eps)(b^2 + \eps)(c^2 + \eps)}\\
 &\qquad =
 \frac{16\mathcal A^2 + \eps(a^2 + b^2 + c^2)}
 {(a^2 + \eps)(b^2 + \eps)(c^2 + \eps)} \ge 0 ,
 \end{aligned}
\]
where in the last equality we used Heron's identity. This proves
the first inequality in \eqref{mixed}.

For the second inequality we need an upper bound in terms of $b, c$,
independent of the distance $a$ between two particles in the same
group. To this end we write Heron's identity in the form
\[
 16\mathcal A^2 = 2a^2(b^2 + c^2) - a^4 - (b^2 - c^2)^2
 \le 2a^2(b^2 + c^2).
\]
Therefore
\[
 16\mathcal A^2 + \eps(a^2 + b^2 + c^2)
 \le 2(a^2 + \eps)(b^2 + c^2 + 2\eps).
\]
Dividing by the common denominator and cancelling $a^2 + \eps$,
we see that the contribution of the triple is at most
\[
 2\left(\frac{1}{b^2 + \eps} + \frac{1}{c^2 + \eps}\right)
 = 2\big(r_{ij}^{-2} + r_{\ell j}^{-2}\big).
\]
We now fix $i \in I$, $j \in J$. In summing these bounds over all triples,
the term $2r_{ij}^{-2}$ occurs $N - 2$ times, once for each choice of
the third particle. Including the contribution of the pair itself
gives the coefficient $2 + 2(N - 2) = 2(N - 1)$. Multiplying by
$\frac{\nu^2}{N^2}$ proves \eqref{mixed} and completes the proof of {\rm(i)}.

\smallskip
{\rm(ii)}~We now pass from the operator identity in {\rm(i)} to the kernels.
For $f \in C_c^\infty(\R^{dN})$, $hP_t f$ is a bounded solution of the
equation for $T_t$ with initial value $hf$. Hence
$hP_t f = T_t(hf)$, which gives the equality in \eqref{kernelidentity}.

For $0 \le f \in C_c^\infty(\R^{dN})$ we have
$T_s f = hP_s(f/h) \ge 0$, since $h > 0$. As $W$ is bounded for fixed
$N$ and $\eps > 0$, Duhamel's Formula and $W \ge 0$ give
\[
 T_t f - P_t^I P_t^J f
 = \int_0^t P_{t - s}^I P_{t - s}^J(W T_s f)\,ds \ge 0 .
\]
The kernel of $P_t^I P_t^J$ is the product of the two kernels on
the right in \eqref{kernelidentity}. Since the kernels are continuous
for $t > 0$, the comparison holds pointwise. Indeed, if it failed at
some $y$, we could take a nonzero $f \ge 0$ supported in a sufficiently
small neighbourhood of $y$ and obtain a contradiction.

\end{proof}

We recall that
\[
 \Phi_{x_J}(z_J) = \sum_{j \in J}\Phi_{x^j}(z^j)
 = \sum_{j = k + 1}^N\sqrt{1 + |z^j - x^j|^2}.
\]

\begin{proposition}\label{partialbound}
There exist $\alpha > 0$ and $N_0 > k$ depending only on $d, \nu, k$
such that, for $N \ge N_0$ and $q = \alpha N$, we have
\[
 \sup_{x_J \in \R^{d(N - k)}}
 \left(\int_{\R^{d(N - k)}}p_\eps^{(k)}(1, z, \bar y)^q
                 e^{-2\Phi_{x_J}(z_J)}\,dz_J\right)^{\frac{1}{q}}
 \le C e^{-c|\bar z - \bar y|^2}\varphi_{1, \eps}^{(k)}(\bar y)
\]
for all $\bar z, \bar y \in \R^{dk}$ and $\eps > 0$.
\end{proposition}

\begin{proof}
We recall that
\[
 P_t^I = e^{-t\Lambda_I}\quad\text{on }C_\infty(\R^{dk}), \qquad
 T_t = e^{-t(\Lambda_I + \Lambda_J - W)}\quad\text{on }C_\infty(\R^{dN}).
\]
Here $P_t^I$ is defined by \eqref{semigroups} with $S = I$ and
$W = \frac{(\Lambda_I + \Lambda_J)h}{h}$ by \eqref{potential} in the proof of Lemma~\ref{mix}{\rm(i)}.

We put $q = \alpha N$, where $\alpha > 0$ will be chosen below in
\eqref{choice}. We fix $x_J \in \R^{d(N - k)}$ and put $\Phi = \Phi_{x_J}$.
In this proof the norms in $z_J$ or $y_J$ are taken over $\R^{d(N - k)}$.
Thus for $f \in C_\infty(\R^{dN})$ the weighted norm
$\|f\|_{q, e^{-\Phi}}$ is a function of $\bar z$,
\[
 \bar z \mapsto \|f(\bar z, \cdot)\|_{q, e^{-\Phi}}
 = \left(\int_{\R^{d(N - k)}}|f(\bar z, z_J)|^q e^{-\Phi(z_J)}\,dz_J\right)^{\frac{1}{q}}.
\]
Since $e^{-\Phi}$ is integrable, this function belongs to $C_\infty(\R^{dk})$.

\smallskip
\emph{Step 1.}~We will prove that, for $t > 0$,
\begin{equation}\label{normcomparison}
 \begin{aligned}
 \|(T_t f)(\bar z, \cdot)\|_{q, e^{-\Phi}}
 & \le e^{\frac{C_1Nt}{q}}\big(P_t^I\|f\|_{q, e^{-\Phi}}\big)(\bar z)\\
 & = e^{\frac{C_1Nt}{q}}\int_{\R^{dk}}p_{\eps, I}(t, \bar z, \bar y)
                       \|f(\bar y, \cdot)\|_{q, e^{-\Phi}}\,d\bar y .
 \end{aligned}
\end{equation}
Here $C_1$ will be specified in {\rm(a)} below. Thus the semigroup
of the isolated first $k$ particles controls the
weighted $L^q$ norm of $T_t f$ in the last $N - k$ variables.

We first take $0 \le f \in C_c^\infty(\R^{dN})$, $f\not \equiv 0$,
and assume that $N$ is large enough so that $q \ge 2$. We put $u = T_t f$ and
\begin{align*}
 v(t, \bar z)
 & = \|(T_t f)(\bar z, \cdot)\|_{q, e^{-\Phi}}^q
 = \|u(t, \bar z, \cdot)\|_{q, e^{-\Phi}}^q\\
 & = \int_{\R^{d(N - k)}}u(t, \bar z, z_J)^q e^{-\Phi(z_J)}\,dz_J .
\end{align*}
By \eqref{kernelidentity} in Lemma~\ref{mix}{\rm(ii)}, $u = hP_t(f/h)$.
Since $f/h$ is nonnegative and not identically zero, the strong
parabolic maximum principle gives $P_t(f/h) > 0$ for $t > 0$.
Thus $u(t, z) > 0$ and, consequently, $v(t, \bar z) > 0$ for all
$t > 0$ and $\bar z \in \R^{dk}$.

\smallskip
{\rm(a)}~We first derive a differential inequality for $v$.
For fixed $N$ and $\eps > 0$ the coefficients are smooth and bounded
with bounded derivatives. Thus $u$ and its first two spatial
derivatives are bounded on bounded time intervals. Since $e^{-\Phi}$
is integrable, we can differentiate under the integral sign.

For fixed $t$ and $\bar z$ we multiply the equation
$(\partial_t + \Lambda_I)u = -(\Lambda_J - W)u$ by
$qu^{q - 1}e^{-\Phi}$ and integrate in $z_J$. The weight is independent
of $t, \bar z$. Applying the chain rule in these variables, in particular
\[
 \Delta_I(u^q) = qu^{q - 1}\Delta_I u + q(q - 1)u^{q - 2}|\nabla_Iu|^2,
\]
we obtain
\begin{align*}
 &(\partial_t + \Lambda_I)v
 + q(q - 1)\int_{\R^{d(N - k)}}u^{q - 2}|\nabla_Iu|^2e^{-\Phi}\,dz_J\\
 &\qquad = -q\int_{\R^{d(N - k)}}u^{q - 1}(\Lambda_J - W)u\,e^{-\Phi}\,dz_J .
\end{align*}
We will bound the right-hand side by $C_1(N - k)v$, keeping the
gradient term on the left for the passage from $v$ to $v^{1/q}$.

We put $g = e^{-\Phi/2}u^{q/2}$, so that $\|g\|_2^2 = v$.
Let us first consider the term containing $-\Delta_J$.
Integrating by parts in $z_J$ with the test function
$qu^{q - 1}e^{-\Phi}$, we obtain
\begin{align*}
 &q\int_{\R^{d(N - k)}}u^{q - 1}(-\Delta_J u)e^{-\Phi}\,dz_J\\
 &\quad = 4\left(1 - \frac{1}{q}\right)
 \int_{\R^{d(N - k)}}|\nabla_J u^{q/2}|^2 e^{-\Phi}\,dz_J
 - \int_{\R^{d(N - k)}}\nabla_J(u^q) \cdot \nabla_J\Phi\,e^{-\Phi}\,dz_J .
\end{align*}
The last integral occurs when we differentiate $e^{-\Phi}$.
Since $u^{q/2} = e^{\Phi/2}g$, we have
\begin{align*}
 e^{-\Phi}|\nabla_J u^{q/2}|^2
 & = |\nabla_J g|^2 + \frac{1}{2}\nabla_J(g^2) \cdot \nabla_J\Phi
       + \frac{1}{4} g^2|\nabla_J\Phi|^2, \\
 e^{-\Phi}\nabla_J(u^q)& = \nabla_J(g^2) + g^2\nabla_J\Phi .
\end{align*}
Thus the coefficient of $\nabla_J(g^2) \cdot \nabla_J\Phi$ is
$2(1 - \frac{1}{q}) - 1 = 1 - \frac{2}{q}$, while that of $g^2|\nabla_J\Phi|^2$
is $(1 - \frac{1}{q}) - 1 = -\frac{1}{q}$. Integrating by parts once more, we obtain
\[
 \left(1 - \frac{2}{q}\right)\int_{\R^{d(N - k)}}\nabla_J(g^2) \cdot \nabla_J\Phi\,dz_J
 = -\left(1 - \frac{2}{q}\right)\int_{\R^{d(N - k)}}g^2\Delta_J\Phi\,dz_J .
\]
In the drift term we use $qu^{q - 1}\nabla_Ju = \nabla_J(u^q)$. Thus
\[
 \int_{\R^{d(N - k)}} b_{\eps, J} \cdot \nabla_J(u^q)e^{-\Phi}\,dz_J
 = -\int_{\R^{d(N - k)}}\big(\Div_J b_{\eps, J}
                 - b_{\eps, J} \cdot \nabla_J\Phi\big)g^2\,dz_J .
\]
Combining these identities, we obtain
\begin{equation}\label{parts}
\begin{aligned}
 &q\int_{\R^{d(N - k)}} u^{q - 1}(\Lambda_J - W)u\,e^{-\Phi}\,dz_J\\
 &\quad = 4\left(1 - \frac{1}{q}\right)\|\nabla_Jg\|_2^2
 - \int_{\R^{d(N - k)}}\big(\Div_J b_{\eps, J} + qW\big)g^2\,dz_J\\
 &\qquad - \int_{\R^{d(N - k)}}\left[\left(1 - \frac{2}{q}\right)\Delta_J\Phi
       + \frac{|\nabla_J\Phi|^2}{q} - b_{\eps, J} \cdot \nabla_J\Phi\right]g^2\,dz_J .
\end{aligned}
\end{equation}
We justify the integration by parts by inserting a smooth cutoff
in $z_J$ and letting its radius tend to infinity, using the
boundedness of $u, \nabla_Ju$ and the integrability of $e^{-\Phi}$.

We want to absorb the integral containing $\Div_J b_{\eps, J} + qW$
in \eqref{parts} into $4(1 - \frac{1}{q})\|\nabla_Jg\|_2^2$. By
\eqref{forms} the contribution of $\Div_J b_{\eps, J}$ is at most
$\frac{2\nu}{d - 2}\|\nabla_Jg\|_2^2$. Since $W$ occurs with the
factor $q = \alpha N$, we need a form bound on $W$ of order
$\frac{1}{N}$, uniformly in $\bar z$.

By \eqref{potential} and the first inequality in \eqref{mixed}, established in the proof of Lemma~\ref{mix}{\rm(i)},
we can omit the difference of squares when estimating $W$ from
above. We fix $\bar z$ and apply the Hardy inequality in
$z^j \in \R^d$ with centre $z^i$. Since $V_\eps(w) \le d|w|^{-2}$,
we obtain
\[
 \int_{\R^{d(N - k)}} W(\bar z, z_J)g^2\,dz_J
 \le \frac{4\nu d}{N(d - 2)^2}
        \sum_{i \in I, \,j \in J}\|\nabla_jg\|_2^2
 = \frac{4\nu dk}{N(d - 2)^2}\|\nabla_Jg\|_2^2 .
\]
Here the sum over $i \in I$ gives the factor $k$, while
$\sum_{j \in J}\|\nabla_j g\|_2^2 = \|\nabla_Jg\|_2^2$.
Thus
\begin{align*}
 &4\left(1 - \frac{1}{q}\right)\|\nabla_Jg\|_2^2
 - \int_{\R^{d(N - k)}}\big(\Div_J b_{\eps, J} + qW\big)g^2\,dz_J\\
 &\qquad \ge
 \left(4 - \frac{4}{q} - \frac{2\nu}{d - 2}
              - \frac{4q\nu dk}{N(d - 2)^2}\right)\|\nabla_Jg\|_2^2 .
\end{align*}
We will use part of this lower bound to estimate the term containing
$b_{\eps, J} \cdot \nabla_J\Phi$ in \eqref{parts}. We therefore want
the coefficient of $\|\nabla_Jg\|_2^2$ to be bounded from below by
a positive constant independent of $N$. Since $\frac {q}{N} = \alpha$,
we choose $\alpha > 0$ so small that
\begin{equation}\label{choice}
 \kappa: = 4 - \frac{2\nu}{d - 2} - \frac{4\alpha\nu dk}{(d - 2)^2} > 0 .
\end{equation}
This is possible by \eqref{nu}. We now take $N_0$ so large that
$q \ge \frac{8}{\kappa}$ for $N \ge N_0$. Then
$\kappa - \frac{4}{q} \ge \frac{\kappa}{2}$ and $q \ge 2$.

Since the summands of $\Phi$ depend on separate variables $z^j$,
we have $|\nabla_J\Phi|^2 \le N - k$ and $0 \le \Delta_J\Phi \le d(N - k)$.
Thus $(1 - \frac{2}{q})\Delta_J\Phi + \frac{1}{q}|\nabla_J\Phi|^2 \le d(N - k)$.
Further, by the Cauchy--Schwarz inequality, \eqref{forms} and
Young's inequality,
\begin{align*}
 \int_{\R^{d(N - k)}} |b_{\eps, J} \cdot \nabla_J\Phi|g^2\,dz_J
 & \le \frac{\nu}{d - 2}\|\nabla_Jg\|_2\sqrt{N - k}\,\|g\|_2\\
 & \le \frac{\kappa}{4}\|\nabla_Jg\|_2^2
       + \frac{\nu^2}{\kappa(d - 2)^2}(N - k)\|g\|_2^2 .
\end{align*}
Thus
\[
 q\int_{\R^{d(N - k)}}u^{q - 1}(\Lambda_J - W)u\,e^{-\Phi}\,dz_J
 \ge -C_1(N - k)v, \qquad C_1 = d + \frac{\nu^2}{\kappa(d - 2)^2}.
\]
Returning to the equation for $v$, we obtain
\[
 (\partial_t + \Lambda_I)v
 + q(q - 1)\int_{\R^{d(N - k)}}u^{q - 2}|\nabla_Iu|^2e^{-\Phi}\,dz_J
 \le C_1(N - k)v .
\]

\smallskip
{\rm(b)}~We now pass to the $q$th root. Since $v > 0$ for $t > 0$,
we have, by the chain rule,
\[
 qv^{1 - \frac{1}{q}}(\partial_t + \Lambda_I)v^{\frac{1}{q}}
 = (\partial_t + \Lambda_I)v + \frac{q - 1}{qv}|\nabla_Iv|^2 .
\]
To estimate the last term, we write
\[
 \frac{1}{q}\nabla_Iv
 = \int_{\R^{d(N - k)}}u^{q/2}\big(u^{q/2 - 1}\nabla_Iu\big)e^{-\Phi}\,dz_J .
\]
By the Cauchy--Schwarz inequality and the definition of $v$,
\[
 \frac{q - 1}{qv}|\nabla_Iv|^2
 \le q(q - 1)\int_{\R^{d(N - k)}}u^{q - 2}|\nabla_Iu|^2 e^{-\Phi}\,dz_J .
\]
Thus, by {\rm(a)}, $qv^{1 - 1/q}(\partial_t + \Lambda_I)v^{1/q}
\le C_1(N - k)v$, i.e.
\[
 (\partial_t + \Lambda_I)v^{\frac{1}{q}} \le \frac{C_1(N - k)}{q} v^{\frac{1}{q}}.
\]

\smallskip
{\rm(c)}~We now apply the parabolic comparison principle.
For $\Lambda_I = -\Delta_I + b_{\eps, I} \cdot \nabla_I$ the principle
states that if $w \in C([0, T], C_\infty(\R^{dk}))$ is a classical
subsolution for $t > 0$, i.e.
\[
 (\partial_t + \Lambda_I)w \le 0, \qquad w(0, \cdot) \le 0,
\]
then $w \le 0$ on $[0, T] \times \R^{dk}$. Indeed, $w(t, \bar z)$
tends to zero as $|\bar z| \to \infty$ uniformly in $0 \le t \le T$.
We apply the maximum principle on balls and let their radii tend
to infinity.

At $t = 0$, where $v$ may vanish, we only need continuity of $v^{1/q}$.
By the triangle inequality and the strong continuity of $T_t$,
\[
 \left|v(t, \bar z)^{\frac{1}{q}} - \|f(\bar z, \cdot)\|_{q, e^{-\Phi}}\right|
 \le \left(\int_{\R^{d(N - k)}}e^{-\Phi(z_J)}\,dz_J\right)^{\frac{1}{q}}
       \|T_t f - f\|_\infty \rightarrow 0
 \quad\text{as }t \downarrow 0 .
\]
Since $\Lambda_I$ acts only on the spatial variables, by {\rm(b)}
we have, for $t > 0$,
\begin{align*}
 &(\partial_t + \Lambda_I)
       \left(e^{-\frac{C_1(N - k)t}{q}}v^{\frac{1}{q}}\right)\\
 &\quad = e^{-\frac{C_1(N - k)t}{q}}
       \left((\partial_t + \Lambda_I)v^{\frac{1}{q}}
             - \frac{C_1(N - k)}{q} v^{\frac{1}{q}}\right) \le 0 .
\end{align*}
On the other hand, since $P_t^I = e^{-t\Lambda_I}$,
\[
 (\partial_t + \Lambda_I)
       \left(P_t^I\|f\|_{q, e^{-\Phi}}\right) = 0, \qquad t > 0.
\]
We subtract the equation for $P_t^I\|f\|_{q, e^{-\Phi}}$
from the differential inequality for
$e^{-\frac{C_1(N - k)t}{q}}v^{1/q}$. Thus the function
\[
 e^{-\frac{C_1(N - k)t}{q}}v(t, \bar z)^{\frac{1}{q}}
 - \big(P_t^I\|f\|_{q, e^{-\Phi}}\big)(\bar z)
\]
is a subsolution of $(\partial_t + \Lambda_I)w = 0$.
The two terms belong to $C([0, T], C_\infty(\R^{dk}))$ for every
$T > 0$ and converge to $\|f(\bar z, \cdot)\|_{q, e^{-\Phi}}$ as
$t \downarrow 0$. Their difference thus has zero initial value.
The comparison principle therefore gives
\[
 \|T_t f\|_{q, e^{-\Phi}}
 \le e^{\frac{C_1(N - k)t}{q}}P_t^I\big(\|f\|_{q, e^{-\Phi}}\big)
 \le e^{\frac{C_1t}{\alpha}}P_t^I\big(\|f\|_{q, e^{-\Phi}}\big).
\]
Here we used $q = \alpha N$ and $N - k \le N$. This proves
\eqref{normcomparison}. Since $e^{-\Phi}$ is integrable, uniform approximation extends the
estimate to $0 \le f \in C_\infty(\R^{dN})$. For general
$f \in C_\infty(\R^{dN})$ we use $|T_t f| \le T_t|f|$.

\smallskip
\emph{Step 2.}~We now deduce the assertion of the proposition from
\eqref{normcomparison}. For $z = (\bar z, z_J)$, $y = (\bar y, y_J)$,
by \eqref{kernelidentity} in Lemma~\ref{mix}{\rm(ii)},
\[
 p_\eps^{(k)}(1, z, \bar y)
 = \int_{\R^{d(N - k)}}T_1(z, y)\frac{h(y)}{h(z)}\,dy_J .
\]

{\rm(a)}~We first estimate this integral with $\frac{h(y)}{h(z)}$
replaced by $F(y_J)$. For
$0 \le F \in L^q(\R^{d(N - k)}, e^{-\Phi}\,dy_J)$ we have
\begin{equation}\label{sectionkernel}
 \left(\int_{\R^{d(N - k)}}\left(\int_{\R^{d(N - k)}}T_1(z, y)F(y_J)\,dy_J\right)^q
 e^{-\Phi(z_J)}\,dz_J\right)^{\frac{1}{q}}
 \le C_2 p_{\eps, I}(1, \bar z, \bar y)\|F\|_{q, e^{-\Phi}} .
\end{equation}
Here $C_2 = e^{C_1/\alpha}$. For $0 \le F \in C_c^\infty(\R^{d(N - k)})$, we apply the Lebesgue
Differentiation Theorem in the first $k$ final variables to
\eqref{normcomparison} at $t = 1$, and then Fatou's Lemma in $z_J$,
to obtain \eqref{sectionkernel}. Continuity of the kernels gives
this inequality for every $\bar y$. Approximation in the weighted
$L^q$ norm and Fatou's Lemma in $y_J$ and $z_J$ extend it to
general $F \ge 0$.

\smallskip
{\rm(b)}~We now estimate the quotient $\frac{h(y)}{h(z)}$.
We recall that $r_{ij}(z) = |z^i - z^j|_\eps = \sqrt{|z^i - z^j|^2 + \eps}$.
For $i \in I$, $j \in J$, we apply the triangle inequality in
$\R^{d + 1}$ to obtain
\begin{align*}
 r_{ij}(z)
 & = |(y^i - y^j, \sqrt{\eps}) + (z^i - y^i - z^j + y^j, 0)|\\
 & \le r_{ij}(y) + |z^i - y^i| + |z^j - y^j|\\
 & \le r_{ij}(y) + |\bar z - \bar y| + |z^j - y^j|.
\end{align*}
Here $|z^i - y^i| \le |\bar z - \bar y|$ since $i \in I$. Dividing by
$r_{ij}(y) > 0$, we obtain
\begin{align*}
 \frac{r_{ij}(z)}{r_{ij}(y)}
 & \le 1 + \frac{|\bar z - \bar y| + |z^j - y^j|}{r_{ij}(y)}\\
 & \le (1 + |\bar z - \bar y|)(1 + |z^j - y^j|)(1 + r_{ij}(y)^{-1}).
\end{align*}
Expanding the product verifies the bound.
In the bound on $\frac{h(y)}{h(z)}$ the middle factor occurs
$k$ times for each $j$, with exponent $\frac{\nu}{2N}$. Since $q = \alpha N$,
we choose $C_3 \ge 1$ such that
$(1 + s)^{\alpha k\nu/2} \le C_3 e^{s/2}$ for $s \ge 0$. Using
$|z^j - y^j| \le \Phi_{x^j}(z^j) + \Phi_{x^j}(y^j)$, we obtain
\[
 \frac{h(y)}{h(z)}
 \le C_4(1 + |\bar z - \bar y|)^{\frac{k\nu}{2}}
       e^{\frac{\Phi(z_J)}{2q}}F_{\bar y}(y_J), \qquad
 F_{\bar y}(y_J) = e^{\frac{\Phi(y_J)}{2q}}
       \prod_{i \in I, \,j \in J}(1 + r_{ij}(y)^{-1})^{\frac{\nu}{2N}} .
\]
Here we take $C_4 = C_3^{1/\alpha}$, since
$C_3^{(N - k)/q} \le C_3^{1/\alpha}$.

We claim that $\|F_{\bar y}\|_{q, e^{-\Phi}} \le C_5$. Indeed,
\[
 \|F_{\bar y}\|_{q, e^{-\Phi}}^q
 = \prod_{j \in J}\int_{\R^d}e^{-\frac{1}{2}\Phi_{x^j}(y^j)}
       \prod_{i \in I}(1 + |y^j - y^i|_\eps^{-1})^{\frac{\alpha\nu}{2}}\,dy^j .
\]
By the arithmetic-geometric mean inequality, the product over
$i \in I$ is at most
$\frac{1}{k}\sum_{i \in I}(1 + |y^j - y^i|_\eps^{-1})^{\alpha k\nu/2}$.
By \eqref{choice}, $\frac{\alpha k\nu}{2} < \frac{(d - 2)^2}{2d} < d$.
Thus integration on $|y^j - y^i| < 1$ and on its complement gives a
bound $C_6 \ge 1$ independent of $x^j, y^i$, even if the $y^i$, $i \in I$, coincide.
We obtain $\|F_{\bar y}\|_{q, e^{-\Phi}} \le C_6^{(N - k)/q} \le C_6^{1/\alpha}$,
so we take $C_5 = C_6^{1/\alpha}$.

\smallskip
{\rm(c)}~We first combine \eqref{kernelidentity} in
Lemma~\ref{mix}{\rm(ii)} with the bound on $\frac{h(y)}{h(z)}$
in {\rm(b)}. By positivity of $T_1(z, y)$,
\begin{align*}
 p_\eps^{(k)}(1, z, \bar y)
 & = \int_{\R^{d(N - k)}}T_1(z, y)\frac{h(y)}{h(z)}\,dy_J\\
 & \le C_4(1 + |\bar z - \bar y|)^{\frac{k\nu}{2}}
 e^{\frac{\Phi(z_J)}{2q}}
 \int_{\R^{d(N - k)}}T_1(z, y)F_{\bar y}(y_J)\,dy_J .
\end{align*}
The integral involving $T_1$ is estimated in \eqref{sectionkernel}
with $F = F_{\bar y}$. Since $\Phi = \Phi_{x_J}$ and
$(e^{\Phi/(2q)})^q e^{-2\Phi} = e^{-3\Phi/2} \le e^{-\Phi}$,
taking the weighted $L^q_{e^{-2\Phi}}$ norm of
$p_\eps^{(k)}(1, (\bar z, \cdot), \bar y)$ and applying
\eqref{sectionkernel} gives
\begin{align*}
 &\left(\int_{\R^{d(N - k)}}p_\eps^{(k)}(1, z, \bar y)^q
               e^{-2\Phi_{x_J}(z_J)}\,dz_J\right)^{\frac{1}{q}}\\
 &\quad \le C_2C_4(1 + |\bar z - \bar y|)^{\frac{k\nu}{2}}
       p_{\eps, I}(1, \bar z, \bar y)\|F_{\bar y}\|_{q, e^{-\Phi}}\\
 &\quad \le C_0C_2C_4C_5C_7
 e^{-\frac{c_0}{2}|\bar z - \bar y|^2}\varphi_{1, \eps}^{(k)}(\bar y).
\end{align*}
Here we used \eqref{isolated} and chose $C_7$ such that
$(1 + s)^{k\nu/2}e^{-c_0s^2} \le C_7e^{-c_0s^2/2}$ for $s \ge 0$.
Taking the supremum in $x_J$ proves the proposition with
$C = C_0C_2C_4C_5C_7$ and $c = c_0/2$.
\end{proof}

\bigskip

\section{Proof of the upper bound in Theorem~\ref{main}{\rm(i)}}\label{upper}

Let $\eps > 0$. In this section the constants $C, c$ and their indexed
variants depend only on $d, \nu, k$ unless otherwise indicated. In particular, they are
independent of $N$ and $\eps$. We write $\|\, \cdot \,\|_{p \to q}$
for the operator norm from $L^p$ to $L^q$.

We recall that $P_t = e^{-t\Lambda_\eps}$ acts on functions of all
$N$ positions. For a bounded Borel function $f$ on $\R^{dk}$ we put
$(E_k f)(y) = f(\bar y)$. Thus
\[
 (P_t E_k f)(x) = \int_{\R^{dk}}p_\eps^{(k)}(t, x, \bar y)f(\bar y)\,d\bar y .
\]
In general, $P_t E_k f$ depends on all $N$ positions. We will use
the identity $P_2 E_k = P_1(P_1 E_k)$, i.e.
\begin{equation}\label{composition}
 p_\eps^{(k)}(2, x, \bar y) =
 \int_{\R^{dk}}\int_{\R^{d(N - k)}}
 p_\eps(1, x, z)p_\eps^{(k)}(1, z, \bar y)\,dz_J\,d\bar z .
\end{equation}

To obtain the Gaussian factor we use Davies' device, see
\cite{Davies}. Since we seek Gaussian decay in $\bar x - \bar y$,
we conjugate $P_t$ by an exponential weight depending only on the
first $k$ positions. For $\xi \in \R^{dk}$ we put
$P_t^\xi = e^{\xi \cdot \bar x}P_t e^{-\xi \cdot \bar x}$, i.e.
\[
 (P_t^\xi F)(x) = \int_{\R^{dN}}e^{\xi \cdot (\bar x - \bar y)}
                  p_\eps(t, x, y)F(y)\,dy .
\]
Since $\bar x - \bar y = (\bar x - \bar z) + (\bar z - \bar y)$, we have
$P_{t + s}^\xi = P_t^\xi P_s^\xi$. We first apply the operators
to bounded functions with compact support. For nonnegative
functions we then use the Monotone Convergence Theorem. Writing
$\varphi = \varphi_{1, \eps}^{(k)}$, we will prove that, for all
sufficiently large $N$,
\[
 \|P_2^\xi E_k\|_{L^1_\varphi \to L^\infty} \le C e^{C_1|\xi|^2}.
\]
Indeed, the kernel of this operator with respect to
$\varphi(\bar y)\,d\bar y$ is
$e^{\xi \cdot (\bar x - \bar y)}p_\eps^{(k)}(2, x, \bar y)/\varphi(\bar y)$.
Minimizing $C_1|\xi|^2 - \xi \cdot (\bar x - \bar y)$ in $\xi$ will give
the desired Gaussian bound.

We fix $k$ and take $N \ge N_0$ and $q = \alpha N$ as in
Proposition~\ref{partialbound}. We recall from
Section~\ref{proofs} that $\mathcal L_q$ is the space of
measurable functions on $\R^{dN}$ with finite norm
\[
 \|F\|_{\mathcal L_q} = \sup_{a \in \R^{dN}}
 \left(\int_{\R^{dN}}|F(z)|^q e^{-2\Phi_a(z)}\,dz\right)^{\frac{1}{q}}.
\]
Here $\Phi_a(z) = \sum_{i = 1}^N\sqrt{1 + |z^i - a^i|^2}$. In particular,
\[
 \|1\|_{\mathcal L_q} =
 \left(\int_{\R^d}e^{-2\sqrt{1 + |w|^2}}\,dw\right)^{\frac{N}{q}}
\]
is independent of $N$ since $\frac{N}{q} = \frac{1}{\alpha}$.
In Steps~1 and~2 we will estimate in turn the two operators in
the composition
\[
 L^1_\varphi(\R^{dk})\ \xrightarrow{\ P_1^\xi E_k\ }\
 \mathcal L_q\ \xrightarrow{\ P_1^\xi\ }\ L^\infty(\R^{dN}).
\]
In Step~3 we will combine the two estimates and minimize in $\xi$.

\smallskip
\emph{Step 1.}~We use Proposition~\ref{partialbound} to prove that
\begin{equation}\label{average}
 \|P_1^\xi E_k\|_{L^1_\varphi \to \mathcal L_q} \le C_2 e^{\frac{|\xi|^2}{2c}}.
\end{equation}
{\rm(a)}~Let $f$ be a bounded Borel function with compact support in
$\R^{dk}$. We first write $y = (\bar y, y_J)$ in the integral
defining $P_1^\xi E_k f$. Since $(E_k f)(y) = f(\bar y)$ and the
exponential factor is independent of $y_J$, we can integrate
first in $y_J$. Thus, for $z = (\bar z, z_J)$,
\begin{align*}
 (P_1^\xi E_k f)(z)
 & = \int_{\R^{dk}} e^{\xi \cdot (\bar z - \bar y)} f(\bar y)
   \left(\int_{\R^{d(N - k)}}p_\eps(1, z, (\bar y, y_J))\,dy_J\right)d\bar y\\
 & = \int_{\R^{dk}} e^{\xi \cdot (\bar z - \bar y)}
   p_\eps^{(k)}(1, z, \bar y)f(\bar y)\,d\bar y .
\end{align*}
We now fix $\bar z$ and $a_J$. By Minkowski's integral inequality,
the weighted $L^q$ norm in $z_J$ of the last integral is bounded
by the integral in $\bar y$ of the corresponding norms. Since
only $p_\eps^{(k)}(1, z, \bar y)$ depends on $z_J$, we obtain
\[
\begin{aligned}
 &\left(\int_{\R^{d(N - k)}} |(P_1^\xi E_k f)(\bar z, z_J)|^q
              e^{-2\Phi_{a_J}(z_J)}\,dz_J\right)^{\frac{1}{q}}\\
 &\quad \le \int_{\R^{dk}} e^{\xi \cdot (\bar z - \bar y)}|f(\bar y)|
 \left(\int_{\R^{d(N - k)}}p_\eps^{(k)}(1, z, \bar y)^q
              e^{-2\Phi_{a_J}(z_J)}\,dz_J\right)^{\frac{1}{q}}d\bar y .
\end{aligned}
\]
For each $\bar y$ we apply Proposition~\ref{partialbound} with
$x_J = a_J$ to the weighted $L^q$ norm of the kernel on the right.
We denote the constant multiplying the Gaussian and the constant in
its exponent in that proposition by $C_3$ and $c$, respectively. This gives
\[
\begin{aligned}
 &\|(P_1^\xi E_k f)(\bar z, \cdot)\|_{q, e^{-2\Phi_{a_J}}}\\
 &\quad \le C_3\int_{\R^{dk}}
 e^{\xi \cdot (\bar z - \bar y) - c|\bar z - \bar y|^2}
 \varphi(\bar y)|f(\bar y)|\,d\bar y\\
 &\quad \le C_3 e^{\frac{|\xi|^2}{2c}}\int_{\R^{dk}}
 e^{-\frac {c}{2}|\bar z - \bar y|^2}\varphi(\bar y)|f(\bar y)|\,d\bar y .
\end{aligned}
\]
In the last step we used Young's inequality
\[
 \xi \cdot (\bar z - \bar y) \le \frac{|\xi|^2}{2c}
                       + \frac {c}{2}|\bar z - \bar y|^2,
\]
where $c > 0$ is the constant in the exponent in
Proposition~\ref{partialbound}. We keep half of the Gaussian
decay for use at the end of this step.

We now pass to the norm in $\mathcal L_q$. We first fix
$a = (\bar a, a_J)$. Since
$\Phi_a(z) = \Phi_{\bar a}(\bar z) + \Phi_{a_J}(z_J)$, we have
\begin{align*}
 \|P_1^\xi E_k f\|_{q, e^{-2\Phi_a}}
 & = \left(\int_{\R^{dk}}
 \|(P_1^\xi E_k f)(\bar z, \cdot)\|_{q, e^{-2\Phi_{a_J}}}^q
 e^{-2\Phi_{\bar a}(\bar z)}\,d\bar z\right)^{\frac{1}{q}}\\
 & \le \left(\int_{\R^{dk}}e^{-2\Phi_{\bar a}(\bar z)}\,d\bar z\right)^{\frac{1}{q}}
 \sup_{\bar z \in \R^{dk}}\|(P_1^\xi E_k f)(\bar z, \cdot)\|_{q, e^{-2\Phi_{a_J}}}.
\end{align*}
Here we bounded the inner norm in $z_J$ by its supremum in
$\bar z$ before integrating in $\bar z$. By translation in each
of the first $k$ variables,
\[
 \left(\int_{\R^{dk}}e^{-2\Phi_{\bar a}(\bar z)}\,d\bar z\right)^{\frac{1}{q}}
 = \left(\int_{\R^d}e^{-2\sqrt{1 + |w|^2}}\,dw\right)^{\frac{k}{q}}
 \le C_4
\]
since $q = \alpha N$. Our estimate of the inner norm is independent
of $a_J$. Substituting it and taking the supremum in $a$ as in
the definition of $\mathcal L_q$, we obtain
\[
 \|P_1^\xi E_k f\|_{\mathcal L_q}
 \le C_3C_4 e^{\frac{|\xi|^2}{2c}}\sup_{\bar z \in \R^{dk}}
 \int_{\R^{dk}}e^{-\frac {c}{2}|\bar z - \bar y|^2}
             \varphi(\bar y)|f(\bar y)|\,d\bar y .
\]
Bounding the Gaussian by one, we obtain \eqref{average} with
$C_2 = C_3C_4$.

\smallskip
{\rm(b)}~For Step~2 we will also need the auxiliary estimate
\[
 \|P_1^\xi\|_{L^\infty \to \mathcal L_q} \le C_5 e^{\frac{|\xi|^2}{2c}}.
\]
It suffices to take $F = 1 = E_k1$ since, by positivity,
\[
 |P_1^\xi F| \le \|F\|_\infty P_1^\xi E_k1 .
\]
Since $1 \notin L^1_\varphi$, we return to the integral estimate
for $P_1^\xi E_k f$, including its Gaussian factor, and apply it to
$f_m(\bar y) = \one_{\{|\bar y| \le m\}}$. Then
$P_1^\xi E_k f_m \uparrow P_1^\xi 1$ as $m \to \infty$.
For each $a$ we apply the Monotone Convergence Theorem to the
weighted integral in $z$ and then take the supremum in $a$.
It remains to verify that
\[
 \sup_{\bar z \in \R^{dk}}\int_{\R^{dk}}e^{-\frac {c}{2}|\bar z - \bar y|^2}
                    \varphi(\bar y)\,d\bar y \le C_6 .
\]
For $k = 1$ this is immediate. For $k \ge 2$ we apply \eqref{amgm}
to $k$ particles with strength $\frac{k\nu}{N}$ and use
\eqref{oneint} with exponent $\frac{k\nu}{2N} \le \frac{\nu}{2} < d$.
The auxiliary estimate follows with $C_5 = C_2C_6$.

\smallskip
\emph{Step 2.}~We will prove that
\[
 \|P_1^\xi\|_{\mathcal L_q \to L^\infty} \le C_7 e^{C_8|\xi|^2}.
\]
We first estimate this norm in terms of the $L^\infty \to L^\infty$
norm of the conjugated semigroup. We then use the auxiliary
estimate at the end of Step~1 and scaling to bound the latter
norm independently of $N$.

We put
\[
 M_N(\xi) = \sup_{\eps > 0}\|P_1^\xi\|_{\infty \to \infty},
 \qquad \theta = \frac{1}{\sqrt{2}}.
\]
We claim that
\begin{equation}\label{holder}
 \|P_1^{\theta\xi}\|_{\mathcal L_q \to L^\infty}
      \le C_9 M_N(\xi)^\theta .
\end{equation}
Let us explain the choice of $\theta$. Composing $P_1^{\theta\xi}$
with itself through $\mathcal L_q$, we will obtain a bound on
$\|P_2^{\theta\xi}\|_{\infty \to \infty}$ in terms of $M_N(\xi)^\theta$.
Scaling from time $2$ to time $1$ replaces
$\theta\xi$ by $\sqrt{2}\,\theta\xi = \xi$ and $\eps$ by $\eps/2$.
Thus taking the supremum in $\eps > 0$ gives $M_N(\xi)$ on the
left. Dividing by $M_N(\xi)^\theta$ will then give a bound on
$M_N(\xi)^{1 - \theta}$ with $1 - \theta > 0$.

\smallskip
{\rm(a)}~We first show that $M_N(\xi) < \infty$ for each fixed
$N$. By positivity, $|P_1^\xi F| \le P_1^\xi 1$ for $\|F\|_\infty \le 1$,
with equality for $F = 1$. Thus
$\|P_1^\xi\|_{\infty \to \infty} = \|P_1^\xi 1\|_\infty$.
We put $\widetilde\xi = (\xi, 0) \in \R^{dN}$. Completing the square
in the Gaussian in Proposition~\ref{full}{\rm(i)}, whose constants
we denote here by $C_{10}$ and $c_1$, we obtain
\[
 e^{\xi \cdot (\bar x - \bar z)}\Gamma(c_1, x - z)
 = e^{c_1|\xi|^2}\Gamma(c_1, x - 2c_1\widetilde\xi - z).
\]
Therefore
\[
 (P_1^\xi 1)(x) \le C_{10}^N e^{c_1|\xi|^2}
 \int_{\R^{dN}}\Gamma(c_1, x - 2c_1\widetilde\xi - z)\varphi_{1, \eps}(z)\,dz .
\]
Applying \eqref{amgm} with exponent one and then \eqref{oneint}
with exponent $\frac{\nu}{2} < d$, we bound the integral by $C_{11}^N$
independently of the centre $x - 2c_1\widetilde\xi$ and of $\eps$.
Thus $M_N(\xi) \le (C_{10}C_{11})^N e^{c_1|\xi|^2} < \infty$.
We use this estimate only to justify division by $M_N(\xi)^\theta$.

\smallskip
{\rm(b)}~We now prove \eqref{holder} by applying H\"older's inequality twice.
We first separate the exponential factor from $F$. We then use
Proposition~\ref{full}{\rm(ii)} to estimate the factor containing $F$.
To this end we fix $r \ge 2$ such that $r'\nu < 2d$, where
$r' = \frac{r}{r - 1}$. For instance, we can take $r = d$ by \eqref{nu}.
Since $q = \alpha N$, we can increase $N_0$ so that
$\theta + \frac {r}{q} < 1$ for all $N \ge N_0$.

Let $F \in \mathcal L_q$. For fixed $x$, $p_\eps(1, x, z)\,dz$ is
a probability measure since $P_1 1 = 1$. We apply H\"older's
inequality with respect to this measure to
$e^{\theta\xi \cdot (\bar x - \bar z)}$, $|F(z)|$ and $1$, with
reciprocal exponents $\theta$, $\frac {r}{q}$ and $1 - \theta - \frac {r}{q}$,
respectively. Raising the exponential to the power $\frac{1}{\theta}$
replaces $\theta\xi$ by $\xi$. The norm of the last factor is one.
Thus
\begin{align*}
 |(P_1^{\theta\xi}F)(x)|
 & \le \left(\int_{\R^{dN}}e^{\xi \cdot (\bar x - \bar z)}
              p_\eps(1, x, z)\,dz\right)^\theta
 \left(\int_{\R^{dN}}|F(z)|^{\frac {q}{r}}p_\eps(1, x, z)\,dz\right)^{\frac {r}{q}}\\
 & = \big((P_1^\xi 1)(x)\big)^\theta
       \big((P_1|F|^{\frac {q}{r}})(x)\big)^{\frac {r}{q}}.
\end{align*}
We chose the exponent $\frac {q}{r}$ so that raising $|F|^{\frac {q}{r}}$
to the power $r$ in the next application of H\"older's inequality
gives $|F|^q$. We insert the weight from Proposition~\ref{full}{\rm(ii)}
and apply H\"older's inequality in $dz$ with exponents $r'$ and $r$,
\begin{align*}
 (P_1|F|^{\frac {q}{r}})(x)
 & = \int_{\R^{dN}}\big(e^{\Phi_x(z)}p_\eps(1, x, z)\big)
                    \big(e^{-\Phi_x(z)}|F(z)|^{\frac {q}{r}}\big)\,dz\\
 & \le \|e^{\Phi_x}p_\eps(1, x, \cdot)\|_{r'}
 \left(\int_{\R^{dN}} |F(z)|^q e^{-r\Phi_x(z)}\,dz\right)^{\frac{1}{r}}.
\end{align*}
Proposition~\ref{full}{\rm(ii)} bounds the first factor by $C_{r'}^N$.
Since $r \ge 2$, we have $e^{-r\Phi_x} \le e^{-2\Phi_x}$. Thus,
raising the last inequality to the power $\frac {r}{q}$ and taking
$a = x$ in the definition of $\mathcal L_q$, we obtain
\begin{align*}
 \big((P_1|F|^{\frac {q}{r}})(x)\big)^{\frac {r}{q}}
 & \le (C_{r'}^N)^{\frac {r}{q}}
 \left(\int_{\R^{dN}}|F(z)|^q e^{-2\Phi_x(z)}\,dz\right)^{\frac{1}{q}}\\
 & \le C_{r'}^{\frac {r}{\alpha}}\|F\|_{\mathcal L_q}.
\end{align*}
Here $\frac{Nr}{q} = \frac {r}{\alpha}$ is independent of $N$.
We put $C_9 = C_{r'}^{\frac {r}{\alpha}}$. Combining the two estimates
and taking the $L^\infty$ norm in $x$, we obtain
\[
 \|P_1^{\theta\xi}F\|_\infty
 \le C_{r'}^{\frac {r}{\alpha}}\|P_1^\xi 1\|_\infty^\theta
      \|F\|_{\mathcal L_q}
 \le C_9 M_N(\xi)^\theta\|F\|_{\mathcal L_q},
\]
which proves \eqref{holder}.

\begin{remark}
For $\xi = 0$ we already obtain the upper bound in \eqref{heat-bounds}
in the region $|\bar x - \bar y| \le \sqrt {t}$. Indeed, since $P_1 1 = 1$,
we have $M_N(0) = 1$. Thus, by \eqref{holder} and \eqref{average},
\[
 \|P_2 E_k\|_{L^1_\varphi \to L^\infty}
 \le \|P_1\|_{\mathcal L_q \to L^\infty}
    \|P_1 E_k\|_{L^1_\varphi \to \mathcal L_q} \le C_9C_2 .
\]
In terms of the kernel, by scaling and
$\varphi_{\frac {t}{2}, \eps}^{(k)} \le \varphi_{t, \eps}^{(k)}$, this gives
\begin{equation}\label{without}
 p_\eps^{(k)}(t, x, \bar y) \le 2^{\frac{dk}{2}}C_9C_2 t^{-\frac{dk}{2}}
               \varphi_{t, \eps}^{(k)}(\bar y), \qquad t > 0 .
\end{equation}
Both the power of $t$ and the weight in \eqref{without} are as in
\eqref{heat-bounds}, and the constant in front is independent of $N$. For
$|\bar x - \bar y| \le \sqrt {t}$ the exponential in the Gaussian is
bounded below by a positive constant. It remains to obtain
Gaussian decay for larger displacements.
\end{remark}

\smallskip
{\rm(c)}~We now prove that $M_N(\xi) \le C_{12} e^{C_{13}|\xi|^2}$
with $C_{12}, C_{13}$ independent of $N$.
By the semigroup property, \eqref{holder} and the auxiliary
estimate at the end of Step~1 applied with $\theta\xi$ in place
of $\xi$, we have
\begin{align*}
 \|P_2^{\theta\xi}\|_{\infty \to \infty}
 & \le \|P_1^{\theta\xi}\|_{\mathcal L_q \to L^\infty}
       \|P_1^{\theta\xi}\|_{L^\infty \to \mathcal L_q}\\
 & \le C_9C_5 e^{\frac{\theta^2|\xi|^2}{2c}} M_N(\xi)^\theta .
\end{align*}
Let us make explicit the dependence on $\eps$, writing
$P_{t, \eps}^\xi$ for $P_t^\xi$. By positivity the norm on the
left equals $\|P_{2, \eps}^{\theta\xi}1\|_\infty$. We use the
scaling identity in Section~\ref{scaling}
for the full heat kernel and put $y = \sqrt{2}\,z$. The Jacobian
$2^{\frac{dN}{2}}$ cancels the factor $2^{-\frac{dN}{2}}$ in
the scaling identity. Since $\sqrt{2}\,\theta = 1$, we obtain
\begin{align*}
 (P_{2, \eps}^{\theta\xi}1)(x)
 & = \int_{\R^{dN}}e^{\theta\xi \cdot (\bar x - \bar y)}
                 p_\eps(2, x, y)\,dy\\
 & = \int_{\R^{dN}}e^{\xi \cdot (\frac{\bar x}{\sqrt{2}} - \bar z)}
       p_{\eps/2}\left(1, \frac{x}{\sqrt{2}}, z\right)\,dz\\
 & = (P_{1, \eps/2}^{\xi}1)\left(\frac{x}{\sqrt{2}}\right).
\end{align*}
The dilation $x \mapsto x/\sqrt{2}$ preserves the $L^\infty$ norm.
Thus, using positivity once more and taking into account that
$\eps/2$ ranges over $(0, \infty)$ as $\eps$ does, we obtain
\[
 \sup_{\eps > 0}\|P_{2, \eps}^{\theta\xi}\|_{\infty \to \infty}
 = \sup_{\eps > 0}\|P_{1, \eps/2}^{\xi}\|_{\infty \to \infty} = M_N(\xi).
\]
We have used scaling only after composing the two operators, so
we do not need to rescale the norm in $\mathcal L_q$. Therefore
\[
 M_N(\xi) \le C_9C_5 e^{\frac{\theta^2|\xi|^2}{2c}}M_N(\xi)^\theta .
\]
Since $0 < M_N(\xi) < \infty$ and $\theta = 1/\sqrt{2}$, we conclude that
\[
 M_N(\xi) \le
 \left(C_9C_5 e^{\frac{\theta^2|\xi|^2}{2c}}\right)^{\frac{1}{1 - \theta}}
 = C_{12}e^{C_{13}|\xi|^2},
\]
where $C_{12} = (C_9C_5)^{\frac{1}{1 - \theta}}$ and
$C_{13} = \frac{\theta^2}{2c(1 - \theta)}$ are independent of $N$.
Finally, replacing $\xi$ by
$\sqrt{2}\,\xi$ in \eqref{holder} and
using the last estimate, we obtain
\begin{equation}\label{gaussian}
 \|P_1^\xi\|_{\mathcal L_q \to L^\infty}
 \le C_9 M_N(\sqrt{2}\,\xi)^\theta \le C_7 e^{C_8|\xi|^2}.
\end{equation}
Here $C_7 = C_9C_{12}^{\theta}$ and $C_8 = 2\theta C_{13}$.

\smallskip
\emph{Step 3.}~We now combine \eqref{average} and \eqref{gaussian}
to obtain the upper bound in \eqref{heat-bounds}. Since
$P_2^\xi E_k = P_1^\xi(P_1^\xi E_k)$, we have
\begin{align*}
 \|P_2^\xi E_k\|_{L^1_\varphi \to L^\infty}
 & \le \|P_1^\xi\|_{\mathcal L_q \to L^\infty}
      \|P_1^\xi E_k\|_{L^1_\varphi \to \mathcal L_q}\\
 & \le C e^{C_1|\xi|^2},
\end{align*}
where $C = C_7C_2$ and $C_1 = C_8 + \frac{1}{2c}$.
Let us pass from this estimate to the kernel. For $0 \le f \in C_c(\R^{dk})$,
$(P_2^\xi E_k f)(x)$ is lower semicontinuous in $x$, as is seen by
inserting continuous cutoffs increasing to one in the full space
and using the Feller property. Thus the bound
$(P_2^\xi E_k f)(x) \le C e^{C_1|\xi|^2}\|f\|_{1, \varphi}$ holds
at every $x$. Testing against all such $f$, we obtain, for every
$x$ and a.e.\ $\bar y$,
\[
 p_\eps^{(k)}(2, x, \bar y)
 \le C\varphi(\bar y)e^{C_1|\xi|^2 - \xi \cdot (\bar x - \bar y)} .
\]
We first take $\xi$ in a countable dense subset of $\R^{dk}$ so
that the exceptional set in $\bar y$ is independent of $\xi$.
By continuity in $\xi$ we can then take
$\xi = \frac{\bar x - \bar y}{2C_1}$, with $C_1$ the constant in the
exponent. Thus
\[
 p_\eps^{(k)}(2, x, \bar y) \le C e^{-\frac{|\bar x - \bar y|^2}{4C_1}}
                        \varphi_{1, \eps}^{(k)}(\bar y).
\]
By the scaling argument in Section~\ref{scaling}
we obtain the upper bound in \eqref{heat-bounds} for $\eps > 0$ and
$N \ge N_0$.

\bigskip

\section{Proof of the lower bound in Theorem~\ref{main}{\rm(i)}}\label{lower}

In this section the constants $C, c$, with or without indices, depend only on $d, \nu, k$ unless
otherwise indicated. In particular, they are independent of $N$ and $\eps$.

Let $\eps > 0$. We will prove that for all sufficiently large $N$
\[
 p_\eps^{(k)}(2, x, \bar y) \ge c e^{-C|\bar x - \bar y|^2}
                      \varphi_{1, \eps}^{(k)}(\bar y).
\]
By the scaling argument in Section~\ref{scaling}
this gives the lower bound in \eqref{heat-bounds} for all $t > 0$.

We first establish moment estimates for the particle displacements
and the logarithmic singularities at collisions.
In Lemma~\ref{fixed} we will then obtain a lower bound for the
isolated first $k$ particles. Finally, we will use
Lemma~\ref{mix}{\rm(ii)} to include the interactions with the
remaining $N - k$ particles.

\begin{lemma}\label{moments}
Let $I = \{1, \ldots, k\}$ and $J = \{k + 1, \ldots, N\}$. There exists
$N_0 > k$, depending only on $d, \nu, k$, such that, for $N \ge N_0$,
$x \in \R^{dN}$ and $\eps > 0$,
\begin{align}
 \int_{\R^{d|S|}}p_{\eps, S}(1, x_S, z_S)|z^i - x^i|^2\,dz_S& \le C, \notag\\
 \int_{\R^{d|S|}}p_{\eps, S}(1, x_S, z_S)\log(1 + r_{ij}(z)^{-1})\,dz_S& \le C .
 \label{logbound}
\end{align}
The first estimate holds for $S = I, J, \{1, \ldots, N\}$ and $i \in S$.
The second holds for $S = I, \{1, \ldots, N\}$ and distinct $i, j \in S$.
The constant $C$ depends only on $d, \nu, k$. For $S = I$, both
estimates hold for every $N \ge \max \{2, k\}$.
\end{lemma}

\begin{proof}
{\rm(a)}~For $S = I$ and $k = 1$, the first estimate follows from
$p_{\eps, I} = \Gamma$. Let $k \ge 2$. We take $r = d$ and
$r' = \frac{r}{r - 1}$, so $r'\nu < 2d$ by \eqref{nu}. Let $f$ denote
either function integrated against the kernel in \eqref{logbound}.
By H\"older's inequality and Proposition~\ref{full}{\rm(ii)} applied
to $k$ particles with strength $\frac{k\nu}{N} \le \nu$,
\[
 \int_{\R^{dk}}p_{\eps, I}(1, \bar x, \bar z)f(\bar z)\,d\bar z
 \le C_{r'}^k\|e^{-\Phi_{\bar x}}f\|_{L^r(\R^{dk})} \le C_1 .
\]
Here $C_{r'}$ can be chosen to depend only on $d, \nu, r'$, and
$k$ is fixed. Exponential decay bounds the displacement norm
independently of $\bar x$. For the logarithm we use
$r_{ij}(z) \ge |z^i - z^j|$. On $|z^i - z^j| \ge 1$ the logarithm is
bounded. On $|z^i - z^j| < 1$ we omit the exponential factor in $z^i$
and integrate first in that variable, using
\[
 \int_0^1 s^{d - 1}\log^r(1 + s^{-1})\,ds < \infty .
\]
The resulting bound is independent of $\bar x$ and $\eps$.

\smallskip
{\rm(b)}~For $S = J$ and for the full system, we use the upper
bound in \eqref{heat-bounds} with $k = 1$, proved in
Section~\ref{upper}. We multiply this one-particle upper bound by
$|z^i - x^i|^2$ and integrate over $z^i \in \R^d$. This gives
the first estimate in \eqref{logbound} with a constant $C_2$.
For the system in $J$ we apply this bound with $N - k$ particles
and strength $\nu_J = \frac{N - k}{N}\nu \le \nu$.
Here Proposition~\ref{partialbound} is applied with one observed
particle and $q = \alpha(N - k)$. We can use the same $\alpha, r$,
since replacing $\nu$ by $\nu_J$ increases $\kappa$ in
\eqref{choice} and $r'\nu_J \le r'\nu < 2d$. Thus the constants
and $N_0$ depend only on $d, \nu, k$.

\smallskip
{\rm(c)}~For the logarithmic moment of the full system, we apply
the upper bound in \eqref{heat-bounds} with $k = 2$, proved in
Section~\ref{upper}, to the pair $i, j$. We put $w = z^i - z^j$ and integrate the Gaussian in $z^j$
with $w$ fixed, obtaining $\Gamma(2c_2, x^i - x^j - w)$. Here $c_2$ is the Gaussian parameter in \eqref{heat-bounds}
for $k = 2$. Its supremum and integral in $w$ are independent of $x$. By \eqref{compare}
the weight is at most $(1 \vee |w|^{-1})^{\frac{\nu}{N}}$.
On $|w| \ge 1$ the logarithm is bounded. On $|w| < 1$ we bound the
Gaussian by a constant and use $\frac{\nu}{N} \le \frac{\nu}{2} < d$
together with
\[
 \int_0^1 s^{d - 1 - \frac{\nu}{2}}\log(1 + s^{-1})\,ds < \infty .
\]
This gives a logarithmic moment bound $C_3$. We can therefore take
$C = \max \{2d, C_1, C_2, C_3\}$ in \eqref{logbound}.
\end{proof}

We now consider the first $k$ particles \textit{in isolation}. They
interact only among themselves, with the same coefficient $\frac{\nu}{N}$
for each pair as in \eqref{sde}.

Thus $p_{\eps, I}$ is the full heat kernel in dimension $dk$ with
strength of attraction $\frac{k\nu}{N}$. For fixed $k$ the following
lower bound is standard, cf.\ \cite{BKM}. We include the proof to
show that the constants can be chosen independently of $N$ and
$\eps$ and to explain the averaging argument that we will use
again for the marginal heat kernel $p_\eps^{(k)}$.

\begin{lemma}\label{fixed}
For every $1 \le k \le N$ we have
\begin{equation}\label{fixed-lower}
 p_{\eps, I}(1, \bar x, \bar y) \ge
 c e^{-C|\bar x - \bar y|^2}\varphi_{1, \eps}^{(k)}(\bar y),
\end{equation}
with $c, C > 0$ depending only on $d, \nu, k$.
\end{lemma}

\begin{proof}
For $k = 1$ we have $p_{\eps, I} = \Gamma$ and
$\varphi_{1, \eps}^{(1)} = 1$. Let $k \ge 2$. We denote by $C_0$ the constant in
Lemma~\ref{moments}.
In Step~1 we remove the drift by conjugation. The resulting lower
bound contains a quotient which can be arbitrarily small. In
Step~2 we average at the intermediate time to obtain a Gaussian
lower bound without the weight. In Step~3 we apply this bound
with the arguments interchanged and use symmetry to recover the
full weight in \eqref{fixed-lower}.

\smallskip
\emph{Step 1.}~We will show that
\begin{equation}\label{half}
 p_{\eps, I}(1, \bar z, \bar y) \ge \Gamma(1, \bar z - \bar y)
 \prod_{i < j \le k}\left(\frac{r_{ij}(z)}{r_{ij}(y)}\right)^{\frac{\nu}{2N}} .
\end{equation}
Estimate \eqref{half} is not sufficient to prove \eqref{fixed-lower}:
the quotient may be arbitrarily small, and the singular exponent
is only $\frac{\nu}{2N}$. It will play a crucial role in Step~2,
where we average its logarithm and apply the moment estimates of
Lemma~\ref{moments} to obtain a Gaussian lower bound.

We recall that $r_{ij}(z) = |z^i - z^j|_\eps$ and put
\[
 h_I(\bar z) = \prod_{i < j \le k}r_{ij}(z)^{-\frac{\nu}{2N}}.
\]
Since $b_{\eps, I} = -2\nabla_I\log h_I$, we obtain, as in
Lemma~\ref{mix}{\rm(i)},
\[
 h_I\Lambda_I h_I^{-1} = -\Delta_I -
 \left(\frac{1}{2}\Div_I b_{\eps, I} - \frac{1}{4}|b_{\eps, I}|^2\right).
\]
Each pair contributes $\frac{2\nu}{N}V_\eps(z^i - z^j)$ to the
divergence. By \eqref{algebra} applied to $k$ particles,
$|b_{\eps, I}|^2 \le \frac{k\nu^2}{N^2}\sum_{i < j \le k}r_{ij}(z)^{-2}$.
Therefore, by \eqref{nu} and $k \le N$,
\[
 \frac{1}{2}\Div_I b_{\eps, I} - \frac{1}{4}|b_{\eps, I}|^2
 \ge \frac{\nu}{N}\left(d - 2 - \frac{k\nu}{4N}\right)
           \sum_{i < j \le k}r_{ij}(z)^{-2} \ge 0.
\]
By comparison with the heat semigroup, for $0 \le f \in C_c^\infty(\R^{dk})$,
\[
 h_I P_1^I f \ge e^{\Delta_I}(h_I f).
\]
Writing both sides in terms of their kernels and dividing by
$h_I(\bar z)$ gives \eqref{half}, since the product there is
$h_I(\bar y)/h_I(\bar z)$.

If we take $\bar z = \bar x$ in \eqref{half} and $x^i = x^j$ for
some $i < j \le k$, then $r_{ij}(x) = \sqrt{\eps}$. For pairwise distinct
final positions the right-hand side tends to zero as $\eps \downarrow 0$.
This is why we will apply \eqref{half} only in the second of two
successive time intervals.

\smallskip
\emph{Step 2.}~We will prove that
\[
 p_{\eps, I}(1, \bar x, \bar y) \ge c_1 e^{-C_1|\bar x - \bar y|^2}.
\]
We first obtain this estimate at time $2$ by averaging
\eqref{half} and then return to time $1$ by scaling.

\smallskip
{\rm(a)}~We first reduce the lower bound to estimates on the
mean square displacement and on the logarithmic quotients in
\eqref{half}. We put
$d\mu(\bar z) = p_{\eps, I}(1, \bar x, \bar z)\,d\bar z$.
By the semigroup identity and Jensen's inequality for the
probability measure $\mu$,
\[
 \log p_{\eps, I}(2, \bar x, \bar y)
 = \log \int_{\R^{dk}}p_{\eps, I}(1, \bar z, \bar y)\,d\mu(\bar z)
 \ge \int_{\R^{dk}}\log p_{\eps, I}(1, \bar z, \bar y)\,d\mu(\bar z).
\]
Applying \eqref{half}, we obtain
\begin{align*}
 \log p_{\eps, I}(2, \bar x, \bar y)
 & \ge -\frac{dk}{2}\log(4\pi)
 - \frac{1}{4}\int_{\R^{dk}}|\bar z - \bar y|^2\,d\mu(\bar z)\\
 &\quad + \frac{\nu}{2N}\sum_{i < j \le k}
 \int_{\R^{dk}}\log \frac{r_{ij}(z)}{r_{ij}(y)}\,d\mu(\bar z).
\end{align*}

By the first estimate in Lemma~\ref{moments} with $S = I$,
\[
 \int_{\R^{dk}}|\bar z - \bar y|^2\,d\mu(\bar z)
 \le 2\int_{\R^{dk}}|\bar z - \bar x|^2\,d\mu(\bar z)
       + 2|\bar x - \bar y|^2
 \le C_2(1 + |\bar x - \bar y|^2).
\]
Here we take $C_2 = 2kC_0 + 2$. It remains to bound the logarithmic
integrals from below.

\smallskip
{\rm(b)}~For each $i < j \le k$ we will prove that
\begin{equation}\label{averagedlower}
 \int_{\R^{dk}}\log \frac{r_{ij}(z)}{r_{ij}(y)}\,d\mu(\bar z)
 \ge \log(1 \vee r_{ij}(y)^{-1}) - C_3(1 + |\bar x - \bar y|^2).
\end{equation}
We keep the nonnegative logarithm on the right because it will
provide the singular weight in Step~3.

By the triangle inequality,
\[
 r_{ij}(y) \le r_{ij}(z) + |z^i - y^i| + |z^j - y^j|,
\]
and hence
\[
 1 \vee r_{ij}(y) \le
 (1 + r_{ij}(z))(1 + |z^i - y^i| + |z^j - y^j|).
\]
Using $r^{-1} = (1 \vee r^{-1})/(1 \vee r)$ for $r > 0$, we deduce
\begin{equation}\label{rat}
 \frac{r_{ij}(z)}{r_{ij}(y)}
 \ge \frac{1 \vee r_{ij}(y)^{-1}}
 {(1 + r_{ij}(z)^{-1})(1 + |z^i - y^i| + |z^j - y^j|)} .
\end{equation}
Taking logarithms and integrating with respect to $\mu$, we obtain
\begin{align*}
 \int_{\R^{dk}}\log \frac{r_{ij}(z)}{r_{ij}(y)}\,d\mu(\bar z)
 & \ge \log(1 \vee r_{ij}(y)^{-1})\\
 &\quad - \int_{\R^{dk}}\log(1 + r_{ij}(z)^{-1})\,d\mu(\bar z)\\
 &\quad - \int_{\R^{dk}}
 \log(1 + |z^i - y^i| + |z^j - y^j|)\,d\mu(\bar z).
\end{align*}
By the definition of $\mu$, the term containing $r_{ij}(z)^{-1}$
is exactly the logarithmic moment in the second estimate of
Lemma~\ref{moments} with $S = I$. Thus
\[
 \int_{\R^{dk}}\log(1 + r_{ij}(z)^{-1})\,d\mu(\bar z) \le C_0,
\]
independently of $\bar x$, $N$ and $\eps$.
For the remaining term we use $\log(1 + s) \le 1 + s^2$, $s \ge 0$,
and the displacement estimate in {\rm(a)}:
\begin{align*}
 &\int_{\R^{dk}}\log(1 + |z^i - y^i| + |z^j - y^j|)\,d\mu(\bar z)\\
 &\qquad \le 1 + 2\int_{\R^{dk}}
       (|z^i - y^i|^2 + |z^j - y^j|^2)\,d\mu(\bar z)\\
 &\qquad \le 1 + 2\int_{\R^{dk}}|\bar z - \bar y|^2\,d\mu(\bar z)
 \le C_4(1 + |\bar x - \bar y|^2).
\end{align*}
Here $C_4 = 1 + 2C_2$. Substituting these two bounds proves
\eqref{averagedlower} with $C_3 = C_0 + C_4$.

\smallskip
{\rm(c)}~We now insert \eqref{averagedlower} and the displacement
estimate into the lower bound on $\log p_{\eps, I}(2, \bar x, \bar y)$
in {\rm(a)}. For the Gaussian bound we drop the nonnegative terms
$\log(1 \vee r_{ij}(y)^{-1})$. Since the sum of their coefficients is
\[
 \frac{\nu}{2N}\sum_{i < j \le k}1
 = \frac{\nu k(k - 1)}{4N} \le \frac{\nu(k - 1)}{4},
\]
we obtain
\[
 \log p_{\eps, I}(2, \bar x, \bar y)
 \ge -C_5(1 + |\bar x - \bar y|^2),
\]
where we can take
\[
 C_5 = \frac{dk}{2}\log(4\pi) + \frac{C_2}{4}
       + \frac{\nu(k - 1)C_3}{4}.
\]
We exponentiate and use the scaling identity of
Section~\ref{scaling} for the isolated system:
\[
 p_{\eps, I}(1, \bar x, \bar y)
 = 2^{\frac{dk}{2}}p_{2\eps, I}(2, \sqrt{2}\,\bar x, \sqrt{2}\,\bar y)
 \ge c_1 e^{-C_1|\bar x - \bar y|^2}.
\]
Here $c_1 = 2^{\frac{dk}{2}}e^{-C_5}$ and $C_1 = 2C_5$. The estimate
at time $2$ holds for every $\eps > 0$ with the same $C_5$.

\smallskip
\emph{Step 3.}~We now prove \eqref{fixed-lower}. We first use
symmetry and the Gaussian lower bound of Step~2 to obtain the
full exponent $\frac{\nu}{N}$ in the quotient of weights. We then
average once more to remove its dependence on the intermediate
position and recover the weight $\varphi_{1, \eps}^{(k)}$.

\smallskip
{\rm(a)}~We will prove that
\[
 p_{\eps, I}(1, \bar z, \bar y) \ge
 c_1 e^{-C_1|\bar z - \bar y|^2}
 \prod_{i < j \le k}\left(\frac{r_{ij}(z)}{r_{ij}(y)}\right)^{\frac{\nu}{N}} .
\]
We recall that
\[
 \Lambda_I = -h_I^{-2}\Div_I(h_I^2\nabla_I), \qquad
 h_I(\bar z)^2 = \prod_{i < j \le k}r_{ij}(z)^{-\frac{\nu}{N}}.
\]
Thus $P_t^I$ is symmetric in $L^2(\R^{dk}, h_I^2\,d\bar z)$.
Since $p_{\eps, I}$ is the kernel with respect to Lebesgue measure,
the kernel with respect to $h_I(\bar y)^2\,d\bar y$ is
$p_{\eps, I}(1, \bar z, \bar y)/h_I(\bar y)^2$. Its symmetry gives
\[
 \frac{p_{\eps, I}(1, \bar z, \bar y)}{h_I(\bar y)^2}
 = \frac{p_{\eps, I}(1, \bar y, \bar z)}{h_I(\bar z)^2},
 \qquad
 p_{\eps, I}(1, \bar z, \bar y)
 = \frac{h_I(\bar y)^2}{h_I(\bar z)^2}
 p_{\eps, I}(1, \bar y, \bar z).
\]
We apply the Gaussian lower bound of Step~2 to the kernel on the
right. Since
\[
 \frac{h_I(\bar y)^2}{h_I(\bar z)^2}
 = \prod_{i < j \le k}
 \left(\frac{r_{ij}(z)}{r_{ij}(y)}\right)^{\frac{\nu}{N}},
\]
we obtain the desired estimate in {\rm(a)}.
The full exponent comes from the density $h_I^2$ of the measure
with respect to which the semigroup is symmetric. The Gaussian
factor is supplied by Step~2 with the initial and final positions
interchanged.

\smallskip
{\rm(b)}~We will now show that
\[
 p_{\eps, I}(2, \bar x, \bar y) \ge
 c_2 e^{-C_6|\bar x - \bar y|^2}\varphi_{1, \eps}^{(k)}(\bar y).
\]
The quotient in {\rm(a)} still depends on $\bar z$ and may be
arbitrarily small. To remove this dependence we use the probability
measure $d\mu(\bar z) = p_{\eps, I}(1, \bar x, \bar z)\,d\bar z$
from Step~2. By the semigroup identity, Jensen's inequality and
{\rm(a)},
\begin{align*}
 \log p_{\eps, I}(2, \bar x, \bar y)
 & \ge \int_{\R^{dk}}\log p_{\eps, I}(1, \bar z, \bar y)\,d\mu(\bar z)\\
 & \ge \log c_1 - C_1\int_{\R^{dk}}|\bar z - \bar y|^2\,d\mu(\bar z)\\
 &\quad + \frac{\nu}{N}\sum_{i < j \le k}
 \int_{\R^{dk}}\log \frac{r_{ij}(z)}{r_{ij}(y)}\,d\mu(\bar z).
\end{align*}
We use the displacement estimate in Step~2{\rm(a)} and
\eqref{averagedlower}, keeping the nonnegative logarithms on
its right-hand side. Since
$\frac{\nu}{N}\sum_{i < j \le k}1
= \frac{\nu k(k - 1)}{2N} \le \frac{\nu(k - 1)}{2}$,
we obtain
\[
 \log p_{\eps, I}(2, \bar x, \bar y)
 \ge -C_6(1 + |\bar x - \bar y|^2)
 + \frac{\nu}{N}\sum_{i < j \le k}\log(1 \vee r_{ij}(y)^{-1}),
\]
where
\[
 C_6 = |\log c_1| + C_1C_2 + \frac{\nu(k - 1)C_3}{2},
 \qquad c_2 = e^{-C_6}.
\]
These constants are independent of $N$ and $\eps$. Exponentiating turns the
sum of logarithms into the product with the full exponent:
\[
 p_{\eps, I}(2, \bar x, \bar y)
 \ge c_2 e^{-C_6|\bar x - \bar y|^2}
 \prod_{i < j \le k}(1 \vee r_{ij}(y)^{-1})^{\frac{\nu}{N}}
 \ge c_2 e^{-C_6|\bar x - \bar y|^2}\varphi_{1, \eps}^{(k)}(\bar y),
\]
where the last inequality follows from \eqref{compare}.

\smallskip
{\rm(c)}~It remains to return to time $1$ and keep the weight
$\varphi_{1, \eps}^{(k)}$. Applying the scaling identity of
Section~\ref{scaling} and the estimate in {\rm(b)} with $2\eps$
in place of $\eps$, we obtain
\begin{align*}
 p_{\eps, I}(1, \bar x, \bar y)
 & = 2^{\frac{dk}{2}}p_{2\eps, I}(2, \sqrt{2}\,\bar x, \sqrt{2}\,\bar y)\\
 & \ge 2^{\frac{dk}{2}}c_2 e^{-2C_6|\bar x - \bar y|^2}
 \varphi_{1, 2\eps}^{(k)}(\sqrt{2}\,\bar y).
\end{align*}
By the weight comparison in Section~\ref{scaling},
\[
 \varphi_{1, 2\eps}^{(k)}(\sqrt{2}\,\bar y)
 = \varphi_{1/2, \eps}^{(k)}(\bar y)
 \ge 2^{-\frac{\nu k(k - 1)}{4N}}\varphi_{1, \eps}^{(k)}(\bar y)
 \ge 2^{-\frac{\nu(k - 1)}{4}}\varphi_{1, \eps}^{(k)}(\bar y),
\]
since $k \le N$. We obtain \eqref{fixed-lower} with
\[
 c = 2^{\frac{dk}{2} - \frac{\nu(k - 1)}{4}}c_2,
 \qquad C = 2C_6,
\]
which depend only on $d, \nu, k$.
\end{proof}

\medskip
\noindent We are now in a position to complete the proof of
Theorem~\ref{main}{\rm(i)} by establishing the uniform lower bound.
We return to the full system. We take $N$ large enough for
Lemma~\ref{moments} to apply to the full system and to the particles in $J$.
We denote by $C_0$ the constant in Lemma~\ref{moments}, and by
$c_1, C_1$ the constants in Lemma~\ref{fixed}. We will prove that
\[
 p_\eps^{(k)}(2, x, \bar y) \ge
 c e^{-C|\bar x - \bar y|^2}\varphi_{1, \eps}^{(k)}(\bar y).
\]
By the semigroup property of the full system, see \eqref{composition},
\[
 p_\eps^{(k)}(2, x, \bar y)
 = \int_{\R^{dN}}p_\eps(1, x, z)p_\eps^{(k)}(1, z, \bar y)\,dz .
\]
In Steps~1 and~2 we estimate the second kernel from below using
Lemmas~\ref{mix}{\rm(ii)} and~\ref{fixed}. The resulting bound still depends
on the distances between the two groups of particles at time $1$.
In Step~3 we use the first kernel to average in $z$ and thus remove
this dependence.

\smallskip
\emph{Step 1.}~We first separate the kernel $p_{\eps, I}$ of the
isolated first $k$ particles from the factors corresponding to
pairs $i \in I$, $j \in J$. We fix $z = (\bar z, z_J)$ and $\bar y$
and write $y = (\bar y, y_J)$. By \eqref{kernelidentity} in
Lemma~\ref{mix}{\rm(ii)},
\[
 p_\eps(1, z, y) \ge
 \frac{h(y)}{h(z)}p_{\eps, I}(1, \bar z, \bar y)p_{\eps, J}(1, z_J, y_J),
 \qquad
 \frac{h(y)}{h(z)} =
 \prod_{i \in I, \,j \in J}
 \left(\frac{r_{ij}(z)}{r_{ij}(y)}\right)^{\frac{\nu}{2N}} .
\]
We integrate this kernel inequality over $y_J \in \R^{d(N - k)}$.
Since $p_{\eps, I}(1, \bar z, \bar y)$ is
independent of $y_J$, we obtain
\begin{align*}
 p_\eps^{(k)}(1, z, \bar y)
 & = \int_{\R^{d(N - k)}}p_\eps(1, z, y)\,dy_J\\
 & \ge p_{\eps, I}(1, \bar z, \bar y)
 \int_{\R^{d(N - k)}}p_{\eps, J}(1, z_J, y_J)\frac{h(y)}{h(z)}\,dy_J .
\end{align*}
By Lemma~\ref{fixed}, the factor outside the integral is bounded
from below by $c_1 e^{-C_1|\bar z - \bar y|^2}\varphi_{1, \eps}^{(k)}(\bar y)$.
The integral is the mean of $h(y)/h(z)$ with respect to the
probability measure $p_{\eps, J}(1, z_J, y_J)\,dy_J$.

\smallskip
\emph{Step 2.}~We will estimate this mean from below to obtain
\begin{equation}\label{mixedlower}
 p_\eps^{(k)}(1, z, \bar y) \ge
 c_2 e^{-C_2|\bar z - \bar y|^2}\varphi_{1, \eps}^{(k)}(\bar y)
 \prod_{i \in I, \,j \in J}(1 + r_{ij}(z)^{-1})^{-\frac{\nu}{2N}} .
\end{equation}
We first estimate the contribution of a single pair $i \in I$,
$j \in J$. By \eqref{rat} in the proof of Lemma~\ref{fixed}, with the numerator on the right
replaced by one, and $\log(1 + s) \le 1 + s^2$,
\[
 \log \frac{r_{ij}(z)}{r_{ij}(y)}
 \ge -\log(1 + r_{ij}(z)^{-1})
     - 2(1 + |z^i - y^i|^2 + |z^j - y^j|^2).
\]
Only the last term on the right depends on $y_J$. By the first
estimate in Lemma~\ref{moments} with $S = J$,
\[
 \int_{\R^{d(N - k)}}p_{\eps, J}(1, z_J, y_J)|z^j - y^j|^2\,dy_J \le C_0 .
\]
Therefore, by Jensen's inequality,
\begin{align*}
 &\log \int_{\R^{d(N - k)}}p_{\eps, J}(1, z_J, y_J)\frac{h(y)}{h(z)}\,dy_J\\
 &\quad \ge \frac{\nu}{2N}\sum_{i \in I, \,j \in J}
 \int_{\R^{d(N - k)}}p_{\eps, J}(1, z_J, y_J)
             \log \frac{r_{ij}(z)}{r_{ij}(y)}\,dy_J\\
 &\quad \ge -\frac{\nu}{2N}\sum_{i \in I, \,j \in J}
             \log(1 + r_{ij}(z)^{-1}) - C_3(1 + |\bar z - \bar y|^2).
\end{align*}
In the last inequality we used $|z^i - y^i| \le |\bar z - \bar y|$
and the fact that the sum of the coefficients of the $k(N - k)$
pairs is
\[
 \frac{\nu k(N - k)}{2N} \le \frac{\nu k}{2}.
\]
We can take $C_3 = \nu k(1 + C_0)$. Exponentiating and using Step~1
and \eqref{fixed-lower} in Lemma~\ref{fixed}, we obtain
\eqref{mixedlower} with $c_2 = c_1e^{-C_3}$ and $C_2 = C_1 + C_3$.

\smallskip
\emph{Step 3.}~We will now average \eqref{mixedlower} in $z$ to obtain
the required lower bound at time $2$. If $z^i = z^j$ for some
$i \in I$, $j \in J$, the product in \eqref{mixedlower} tends to zero as $\eps \downarrow 0$. We will estimate the mean of its
logarithm with respect to $p_\eps(1, x, z)\,dz$.

For every $i \in I$, $j \in J$, the second estimate in
Lemma~\ref{moments} for the full system gives
\[
 \int_{\R^{dN}}p_\eps(1, x, z)\log(1 + r_{ij}(z)^{-1})\,dz \le C_0 .
\]
Also, as in Step~2 of the proof of Lemma~\ref{fixed},
\begin{align*}
 \int_{\R^{dN}}p_\eps(1, x, z)|\bar z - \bar y|^2\,dz
 & \le 2\sum_{i \in I}\int_{\R^{dN}}p_\eps(1, x, z)|z^i - x^i|^2\,dz
      + 2|\bar x - \bar y|^2\\
 & \le C_4(1 + |\bar x - \bar y|^2).
\end{align*}
Here $C_4 = 2kC_0 + 2$. We now substitute \eqref{mixedlower} in
\eqref{composition}.
The weight is independent of $z$. Taking it outside the integral
and applying Jensen's inequality to the exponential, we obtain
\begin{align*}
 p_\eps^{(k)}(2, x, \bar y)
 & \ge c_2\varphi_{1, \eps}^{(k)}(\bar y)
 \exp \bigg\{-C_2\int_{\R^{dN}}p_\eps(1, x, z)|\bar z - \bar y|^2\,dz\\
 &\hspace{34mm}
 - \frac{\nu}{2N}\sum_{i \in I, \,j \in J}
 \int_{\R^{dN}}p_\eps(1, x, z)\log(1 + r_{ij}(z)^{-1})\,dz\bigg\}\\
 & \ge c e^{-C|\bar x - \bar y|^2}\varphi_{1, \eps}^{(k)}(\bar y).
\end{align*}
Here we again used $\frac{\nu k(N - k)}{2N} \le \frac{\nu k}{2}$ and set
\[
 c = c_2\exp \left\{-C_2C_4 - \frac{\nu kC_0}{2}\right\},
 \qquad C = C_2C_4.
\]
The scaling argument in Section~\ref{scaling} now gives the
lower bound in \eqref{heat-bounds} for all $t > 0$ and $\eps > 0$.

\medskip
\noindent\emph{Passage to the limit as $\eps \downarrow 0$.}
We fix $N$, $t > 0$ and $x \in \R^{dN}$. To pass to the limit in
the upper and lower bounds we will show that the limiting transition
probability has a density $p_0(t, x, \cdot)$ and that, for every
$f \in C_c(\R^{dk})$,
\[
 \lim_{\eps \downarrow 0}\int_{\R^{dk}} f(\bar y)p_\eps^{(k)}(t, x, \bar y)\,d\bar y
 = \int_{\R^{dk}} f(\bar y)p_0^{(k)}(t, x, \bar y)\,d\bar y .
\]

\smallskip
{\rm(a)}~We first prove convergence for test functions in $C_c(\R^{dN})$.
By \eqref{forms}, for $g \in W^{1, 2}(\R^{dN})$,
\[
 \|b_\eps g\|_2^2 \le \frac{\nu^2}{(d - 2)^2}\|\nabla g\|_2^2, \qquad
 \frac{\nu^2}{(d - 2)^2} < 4 .
\]
Also $b_\eps \to b_0$ in $[L^2_{\rm loc}(\R^{dN})]^{dN}$ by the
Dominated Convergence Theorem, since
$|b_\eps|^2 \le C_N\sum_{i < j}|y^i - y^j|^{-2}$ and $d \ge 3$.
The same form bound holds for $b_0$. Thus
\cite[Theorem~2.1{\rm(i),(ii)}]{KS2} gives strong
convergence on $C_\infty(\R^{dN})$ to the Feller semigroup with drift
$-b_0$, locally uniformly in time. Its associated process is a weak
solution of \eqref{sde}, see \cite{KS} and
\cite[Theorem~2.2]{KS2}. In particular, the convergence
holds at every $x$, including configurations with coinciding particles.

\smallskip
{\rm(b)}~We now obtain a density for the limiting kernel and
prove convergence of the marginals. For $k < N$ the function
$y \mapsto f(\bar y)$ need not vanish at
infinity in $y_J$. To justify the passage to the limit for such
functions we use the common majorant
\[
 p_\eps(t, x, y) \le C_5^N\Gamma(c_3t, x - y)\varphi_{t, 0}(y).
\]
This bound follows from Proposition~\ref{full}{\rm(i)} and scaling.
The right-hand side is integrable in $y$ by \eqref{amgm},
\eqref{oneint} and $\frac{\nu}{2} < d$. Testing against nonnegative
functions in $C_c(\R^{dN})$ and letting $\eps \downarrow 0$, we see
that the limiting kernel has a density $p_0(t, x, y)$ with the same
majorant. We now multiply $f(\bar y)$ by a compactly supported
continuous cutoff in $y_J$, pass to the limit and remove the cutoff.
The majorant bounds the error uniformly in $\eps$. This proves the
asserted convergence. For $k = N$ no cutoff is needed.

\smallskip
{\rm(c)}~We now pass to the limit in the bounds. Since $\varphi_{t, \eps}^{(k)}
\le \varphi_{t, 0}^{(k)}$ and the latter is locally integrable by
\eqref{amgm} applied to $k$ particles of strength $\frac{k\nu}{N}$,
we can pass to the limit in the integrated bounds for $f \ge 0$ by
the Dominated Convergence Theorem. This proves \eqref{heat-bounds}
for all sufficiently large $N$, every $x$ and a.e.\ $\bar y$ and completes
the proof of Theorem~\ref{main}{\rm(i)}. \hfill$\square$

\begin{remark}
Our proof of the lower bound does not use a spectral gap inequality.
In particular, taking $k = N$ in Lemma~\ref{fixed} and rescaling,
we obtain the lower bound of \cite{BKM} on the full heat kernel
for all $0 < \nu < 2(d - 2)$, with constants depending on $d, \nu, N$.

In \cite{BKM} the spectral gap inequality is used to estimate
Nash's weighted $G$-function from below. There we average the
logarithm of an auxiliary heat kernel against a Gaussian multiplied
by the cutoff weight. The simplification here comes from the
nonpositive zeroth order term after conjugation. Comparison with
the heat semigroup gives the preliminary pointwise lower bound
\eqref{half} in Step~1 of the proof of Lemma~\ref{fixed}. This estimate is insufficient for \eqref{heat-bounds}:
it contains the exponent $\frac{\nu}{2N}$ instead of $\frac{\nu}{N}$,
and its quotient of weights degenerates at initial collisions.
If two initial positions coincide and the final positions
are pairwise distinct, its right-hand side tends to zero as
$\eps \downarrow 0$. Thus it gives no positive lower bound independent
of $\eps$ for these initial configurations. We remove this
degeneracy by averaging its logarithm against the transition
probability, and then use symmetry to recover the full exponent.
Indeed, for $k = N$ and $\eps > 0$, the measure
$p_\eps(1, x, z)\,dz$ has mass one, so the semigroup identity and
Jensen's inequality give
\[
 \log p_\eps(2, x, y) \ge
 \int_{\R^{dN}}p_\eps(1, x, z)\log p_\eps(1, z, y)\,dz .
\]
Using \eqref{half} and \eqref{rat} from the proof of Lemma~\ref{fixed}, we bound the right-hand side
from below by estimating the mean square displacement of a particle
and the logarithmic moment of the inverse distance between two
particles, see Lemma~\ref{moments}. This gives a Gaussian lower
bound. Applying it to $p_\eps(1, y, z)$ and using symmetry with
respect to the invariant measure, we can repeat the argument with
the full exponent $\frac{\nu}{N}$.

Thus the lower bound follows from the preliminary comparison,
the moment estimates and symmetry. The moment estimates use the
upper bounds in Proposition~\ref{full}{\rm(ii)} and
Section~\ref{upper}, whose proofs involve the weighted Nash
inequality and Moser's iterations. No separate estimate on Nash's
weighted $G$-function is needed for the lower bound.
\end{remark}

\bigskip

\section{Proof of Theorem~\ref{main}{\rm(ii)}}\label{mean-field}

We work with the singular kernel $K$ and the weak solution $X$ of
\eqref{sde} associated with the Feller semigroup constructed at the
end of Section~\ref{lower}. The weak solution theory for SDEs with
form-bounded drifts applies from every initial configuration,
including collisions, see \cite{KS} and
\cite[Theorems~2.1 and~2.2]{KS2}; see also \cite{KV} for particle systems.
The transition density of $X$ is $p = p_0$, and its marginals satisfy
Theorem~\ref{main}{\rm(i)} with $\eps = 0$. As a weak solution of
\eqref{sde}, $X$ is a continuous semimartingale, so It\^o's Formula
applies to the smooth test functions used below.

We prove the convergence of the marginal heat kernels in
\eqref{kernelconv} and then pass to the limit in the one-particle
bounds to obtain \eqref{limkernel}. We use the convergence of the
empirical measures and weak well-posedness of \eqref{mv} established
in Lemma~\ref{empiricallimit} below, whose proof is given in
Appendix~\ref{appendix}.
Lemma~\ref{pairdist} gives the inverse-distance estimates needed
to compare the particle drifts with the limiting drift in
Lemma~\ref{driftapprox}. Lemma~\ref{kernelstability} then converts
this comparison into an $L^1$ estimate for the marginal heat kernels.

The main difficulty in deducing \eqref{kernelconv} from the
convergence of the empirical measures is the singularity of $K$.
Weak convergence allows us to pass to the limit with $K_\eps$
in place of $K$ in the drift comparison, while $X$ solves the
singular system \eqref{sde}. To remove this regularization we will use the
two-particle upper bound of Theorem~\ref{main}{\rm(i)}.

\subsection{An estimate on the distance between two particles}\label{distance}
Let $X_0 = x \in \R^{dN}$ and put $Z_t = X_t^1 - X_t^2$. We will estimate
$\E_x|Z_t|^{-\gamma}$ in terms of $\sqrt {t} + |x^1 - x^2|$, uniformly
in $N$. In Lemma~\ref{driftapprox} we will use
\eqref{pointmoment} in Lemma~\ref{pairdist}{\rm(ii)} with $\gamma = 2$ to remove the regularization
on $[\tau, T]$, $\tau > 0$, and with $\gamma = 1$ to estimate the drift
as $t \downarrow 0$. In the latter case it is essential to keep the
dependence on the initial distance $|x^1 - x^2|$.

\begin{lemma}[Distance between two particles]\label{pairdist}
Assume \eqref{nu}, let $X_0 = x \in \R^{dN}$ and put
$Z_t = X_t^1 - X_t^2$.

\smallskip
{\rm(i)}~For all sufficiently large $N$ and all $t > 0$,
\begin{equation}\label{relative}
 \frac{\PP_x(Z_t \in dz)}{dz}
 \le C\Gamma(ct, x^1 - x^2 - z)
             \left(1 \vee \frac{\sqrt {t}}{|z|}\right)^{\frac{\nu}{N}}.
\end{equation}
The constants $C, c$ depend only on $d, \nu$. The corresponding
lower bound holds with constants depending only on $d, \nu$.

\smallskip
{\rm(ii)}~For every $0 < \gamma < d$, all sufficiently large $N$
depending only on $d, \nu, \gamma$ and all $t > 0$,
\begin{equation}\label{pointmoment}
 \E_x |Z_t|^{-\gamma} \le
 \frac{C_\gamma}{(\sqrt {t} + |x^1 - x^2|)^\gamma},
\end{equation}
where $C_\gamma$ depends only on $d, \nu, \gamma$. The same estimate
holds for every pair of distinct indices.
\end{lemma}

\begin{proof}
{\rm(i)}~To prove \eqref{relative} we use $(y^1, y^2) = (y^2 + z, y^2)$.
The Jacobian is one, so
\[
 \frac{\PP_x(Z_t \in dz)}{dz}
 = \int_{\R^d}p^{(2)}(t, x, (y^2 + z, y^2))\,dy^2 .
\]
The weight $\varphi_{t, 0}^{(2)}(y^2 + z, y^2)$ is independent of $y^2$ and
\[
 \int_{\R^d}\Gamma(s, x^1 - y^2 - z)\Gamma(s, x^2 - y^2)\,dy^2
 = \Gamma(2s, x^1 - x^2 - z).
\]
We now obtain \eqref{relative} and the lower bound from
\eqref{heat-bounds} and \eqref{compare}. In particular,
if $x^1 = x^2$, integration of the two-sided bounds over $|z| < r$
gives, for all sufficiently large $N$,
\[
 \PP_x(|Z_t| < r) \asymp
 \left(\frac{r}{\sqrt {t}}\right)^{d - \frac{\nu}{N}}, \qquad 0 < r \le \sqrt {t} .
\]

\smallskip
{\rm(ii)}~To prove \eqref{pointmoment} it suffices by scaling to show that
$\E_x|Z_1|^{-\gamma} \le
C_\gamma(1 + |w|)^{-\gamma}$, where $w = x^1 - x^2$.
We take $N$ so large that \eqref{relative} holds and
$\frac{\nu}{N} \le \frac{d - \gamma}{2}$. Thus
\[
 \E_x|Z_1|^{-\gamma} \le C\int_{\R^d}\Gamma(c, w - z)
 |z|^{-\gamma}(1 \vee |z|^{-1})^{\frac{\nu}{N}}\,dz .
\]
The integral is bounded uniformly in $w$ and $N$. Indeed, on
$|z| < 1$ we bound the integrand by $C_1|z|^{-\frac{d + \gamma}{2}}$,
which is integrable there since $\gamma < d$. On $|z| \ge 1$ we simply
integrate the Gaussian. We denote the resulting bound on the integral
by $C_{\gamma, 1}$. For $|w| \le 2$ we therefore have
$\E_x|Z_1|^{-\gamma} \le 3^\gamma C C_{\gamma, 1}(1 + |w|)^{-\gamma}$.

For $|w| > 2$ the contribution of $|Z_1| \ge |w|/2$ to the expectation
is at most $(2/|w|)^\gamma$. On $|z| < |w|/2$ we use
\[
 \Gamma(c, w - z) \le 2^{\frac {d}{2}}e^{-\frac{|w|^2}{32c}}\Gamma(2c, w - z).
\]
We denote the preceding integral bound with $2c$ in place of $c$
by $C_{\gamma, 2}$. It follows that
\[
 \E_x|Z_1|^{-\gamma} \le \left(\frac{2}{|w|}\right)^\gamma
 + 2^{\frac {d}{2}}C C_{\gamma, 2}e^{-\frac{|w|^2}{32c}}
 \le C_{\gamma, 3}(1 + |w|)^{-\gamma}.
\]
We may thus take
$C_\gamma = \max \{3^\gamma C C_{\gamma, 1}, C_{\gamma, 3}\}$
in \eqref{pointmoment}.
By invariance of the regularized equations, hence also of the
limiting Feller family, under permutations of the particles,
\eqref{pointmoment} holds for every pair of distinct indices.
\end{proof}

\subsection{Passage to the mean-field limit}\label{prooflimit}
We fix a sequence of initial positions $x_J$ satisfying \eqref{cloud}.
For each $N$, all suprema over $\bar x \in \R^{dk}$ below are taken
with these remaining initial positions $x_J$ fixed.

The empirical measures
\[
 \mu_N(r) = \frac{1}{N}\sum_{j = 1}^N\delta_{X_r^j}, \qquad 0 \le r \le T,
\]
are random probability measures. We equip the space of probability
measures on $\R^d$ with the bounded Lipschitz distance
\[
 \mathsf d(\mu, \widetilde\mu)
 = \sup_{\|f\|_\infty \le 1, \ {\rm Lip}(f) \le 1}
 \left|\int_{\R^d} f\,d\mu - \int_{\R^d} f\,d\widetilde\mu\right|.
\]
This distance determines weak convergence of probability measures.
We will use the following lemma, whose proof is given in
Appendix~\ref{appendix}.

\begin{lemma}[Empirical convergence and the McKean--Vlasov equation]\label{empiricallimit}
Assume \eqref{nu}, let $T > 0$ and let $\rho_0 \in L^2(\R^d)$ be a
probability density. The equation \eqref{mv} with initial density
$\rho_0$ has a weak solution, unique in law in the class
\eqref{class}. Its densities satisfy
\[
 \sup_{0 \le r \le T}\|\rho_r\|_2 \le C_1\|\rho_0\|_2,
\]
where $C_1 \ge 1$ depends only on $d, \nu$. For every sequence of
deterministic initial configurations satisfying
$\mu_N(0) \rightarrow \rho_0\,dy^1$ weakly, we have
\begin{equation}\label{empirical}
 \sup_{0 \le r \le T}\mathsf d(\mu_N(r), \rho_r\,dy^1)
       \longrightarrow 0\quad\text{in probability}.
\end{equation}
\end{lemma}

We write $b^{\rm MV}(r, y^1) = \nu(K \star \rho_r)(y^1)$. In
Lemmas~\ref{driftapprox} and~\ref{kernelstability} we will use the bound
\[
 \|b^{\rm MV}(r, \cdot)\|_\infty \le \nu(1 + \|K\|_{L^2(B_1)}\|\rho_r\|_2)
 \le C_2(1 + \|\rho_0\|_2), \qquad 0 \le r \le T .
\]
Indeed, we apply Young's inequality for convolutions to
$K\one_{B_1}$ and $K\one_{B_1^c}$, using
$K \in L^2(B_1)$ for $d \ge 3$, $|K| \le 1$ on $B_1^c$ and
$\|\rho_r\|_1 = 1$.

We first estimate the error in replacing the drift of the $i$th
particle by $-b^{\rm MV}(r, X_r^i)$.

\begin{lemma}[Approximation of the drift]\label{driftapprox}
Assume \eqref{nu} and \eqref{cloud}, with $k$ fixed and a probability
density $\rho_0 \in L^2(\R^d)$. Let $\rho$ be the solution density
from Lemma~\ref{empiricallimit} and put $b^{\rm MV} = \nu K \star \rho$.
For every $T > 0$,
\begin{equation}\label{force}
 \delta_N: = \sup_{\bar x \in \R^{dk}}\sup_{0 < r \le T}\sqrt {r}
 \max_{1 \le i \le N}\E_x\left|
 \frac{\nu}{N}\sum_{j \ne i}K(X_r^i - X_r^j) - b^{\rm MV}(r, X_r^i)\right|
 \longrightarrow 0.
\end{equation}
\end{lemma}

In Lemma~\ref{kernelstability} we will use the bound
$\delta_N/\sqrt {r}$ on the mean absolute error to prove
\eqref{kernelconv}. The factor $\sqrt {r}$ in
\eqref{force} allows for the possibility that some particles start
at the same point, see \eqref{pointmoment} in Lemma~\ref{pairdist}{\rm(ii)} with $\gamma = 1$.

\begin{proof}
{\rm(a)}~We first prove \eqref{force} on $[\tau, T]$, where $0 < \tau < T$.
Let us verify that \eqref{empirical} in Lemma~\ref{empiricallimit} applies to our choice of
initial positions. For every $f \in C(\R^d)$, $|f| \le 1$, we have
\[
 \left|\int_{\R^d} f\,d\mu_N(0)
 - \frac{1}{N - k}\sum_{j = k + 1}^N f(x^j)\right| \le \frac{2k}{N}.
\]
Taking the supremum over the test functions defining $\mathsf d$
and using the triangle inequality, we obtain
\begin{equation}\label{initialdistance}
 \sup_{\bar x \in \R^{dk}}
 \mathsf d(\mu_N(0), \rho_0\,dy^1)
 \le \mathsf d\left(\frac{1}{N - k}\sum_{j = k + 1}^N\delta_{x^j},
                    \rho_0\,dy^1\right) + \frac{2k}{N}
 \longrightarrow 0.
\end{equation}
Here we used \eqref{cloud} and the fact that $\mathsf d$ determines
weak convergence. Thus Lemma~\ref{empiricallimit} applies to every
sequence of first $k$ initial positions $\bar x_N$, including
coinciding or unbounded positions. We will deduce that
\begin{equation}\label{empiricalmean}
 \sup_{\bar x \in \R^{dk}}\E_x
 \sup_{0 \le s \le T}\mathsf d(\mu_N(s), \rho_s\,dy^1)
 \longrightarrow 0.
\end{equation}

We first fix an arbitrary sequence $\bar x_N$ and prove convergence
of the expectations along this sequence. The supremum under the
expectation is measurable. Indeed, both curves of probability measures are
weakly continuous in time, so their distance is continuous and
the supremum can be taken over rational times in $[0, T]$.
Since $0 \le \mathsf d \le 2$, for every $a > 0$ we have
\[
 \E_x\sup_{0 \le s \le T}\mathsf d(\mu_N(s), \rho_s\,dy^1)
 \le a + 2\PP_x\left(
 \sup_{0 \le s \le T}\mathsf d(\mu_N(s), \rho_s\,dy^1) > a\right).
\]
To obtain this inequality, we split the expectation according as
the supremum is at most $a$ or greater than $a$. By
\eqref{empirical} in Lemma~\ref{empiricallimit}, the probability on the right tends to zero
for each fixed $a > 0$. Taking the upper limit as $N \to \infty$
and then letting $a \downarrow 0$ proves convergence of the
expectations for every sequence $\bar x_N$.

We now obtain the supremum over $\bar x$ in \eqref{empiricalmean}.
If this convergence failed, there would exist $\eta > 0$, a
subsequence $N_\ell$ and choices $\bar x_{N_\ell}$ for which the
expectation is at least $\eta$. We complete these choices to a
sequence $\bar x_N$ by choosing arbitrary positions for the other
values of $N$. The convergence just proved for this sequence
contradicts the lower bound $\eta$ along $N_\ell$. This proves
\eqref{empiricalmean}.

Replacing $K$ by $K_\eps$ in both terms
and using $K_\eps(0) = 0$, we obtain for the mean error
\[
 \nu\E_x\left|\int_{\R^d} K_\eps(X_r^i - y^1)
        \big(\mu_N(r, dy^1) - \rho_r(y^1)\,dy^1\big)\right|
 \le C_\eps\E_x\sup_{0 \le s \le T}\mathsf d(\mu_N(s), \rho_s\,dy^1),
\]
since the supremum norm and the Lipschitz constant of $K_\eps$
are invariant under translations. Thus we can use the definition
of $\mathsf d$ for each realization of $X_r^i$. By
\eqref{empiricalmean}, the right-hand side tends to zero uniformly
in $\bar x$, $i$ and $r \in [\tau, T]$.
To remove the regularization, we use
$|K(z) - K_\eps(z)| \le \sqrt{\eps}\,|z|^{-2}$ for $z \ne 0$. By
\eqref{pointmoment} in Lemma~\ref{pairdist}{\rm(ii)} with $\gamma = 2$, the error in the sum is
bounded in expectation by
\[
 \frac{\nu\sqrt{\eps}}{N}\sum_{j \ne i}\E_x|X_r^i - X_r^j|^{-2}
 \le \frac{C_3\sqrt{\eps}}{\tau} .
\]
For the convolution, the error on the unit ball is bounded by
$C_4\|\rho_0\|_2\|K - K_\eps\|_{L^2(B_1)}$ and outside the ball by
$C_5\eps$. Letting first $N \to \infty$ and then $\eps \downarrow 0$
proves the claim on $[\tau, T]$.

\smallskip
{\rm(b)}~We now control the error near $r = 0$. Since $b^{\rm MV}$ is bounded,
to complete the proof of \eqref{force} it
suffices to show that
\[
 \lim_{\tau \downarrow 0}\limsup_{N \to \infty}
 \sup_{\bar x \in \R^{dk}}\sup_{0 < r < \tau}\max_{1 \le i \le N}
 \frac{\sqrt {r}}{N}\sum_{j \ne i}\E_x|K(X_r^i - X_r^j)| = 0 .
\]
Here the estimate $\E_x|K(X_r^i - X_r^j)| \le C_6/\sqrt {r}$ gives a
constant bound. We therefore keep the dependence on the initial
positions in the estimate \eqref{pointmoment} of Lemma~\ref{pairdist}{\rm(ii)} with
$\gamma = 1$ and split the sum according as $|x^i - x^j| < R$ or
$|x^i - x^j| \ge R$. For every $R > 0$ we obtain
\begin{align*}
 \frac{\sqrt {r}}{N}\sum_{j \ne i}\E_x|K(X_r^i - X_r^j)|
 & \le \frac{C_6}{N}\sum_{j \ne i}\frac{\sqrt {r}}{\sqrt {r} + |x^i - x^j|}\\
 & \le C_6\sup_{z \in \R^d}\mu_N(0)(B_R(z))
                  + C_6\frac{\sqrt {r}}{R} .
\end{align*}
It remains to estimate the mass of a ball uniformly in its centre.
We claim that
\[
 \sup_{z \in \R^d}\mu_N(0)(B_R(z)) \le
 C_d R^{\frac{d}{2}}\|\rho_0\|_2 +
 (1 + R^{-1})\mathsf d(\mu_N(0), \rho_0\,dy^1).
\]
Indeed, we majorize $\one_{B_R(z)}$ by a function equal to one on
$B_R(z)$, zero outside $B_{2R}(z)$ and linear in the radial variable
on the annulus. Its Lipschitz constant is $\frac{1}{R}$ and its integral
against $\rho_0\,dy^1$ is at most $C_d R^{d/2}\|\rho_0\|_2$ by
the Cauchy--Schwarz inequality. This proves the claim by the
definition of $\mathsf d$.

For fixed $R$, \eqref{initialdistance} shows that the term containing
$\mathsf d$ tends to zero uniformly in $\bar x$ as $N \to \infty$,
while $\sqrt {r}/R \le \sqrt{\tau}/R$ for $0 < r < \tau$.
Letting first $N \to \infty$, then $\tau \downarrow 0$ and finally
$R \downarrow 0$, we obtain \eqref{force}.
\end{proof}

The next lemma estimates the difference of the marginal heat kernels
in terms of the drift error.

\begin{lemma}[Comparison of the marginal heat kernels]\label{kernelstability}
Under the assumptions of Lemma~\ref{driftapprox}, put
\[
 g_r(\bar y) = p^{(k)}(r, x, \bar y) - \prod_{i = 1}^k p^{\rho_0}(0, x^i, r, y^i),
 \qquad \bar y \in \R^{dk}.
\]
For all sufficiently large $N$,
\[
 \sup_{\bar x \in \R^{dk}}\sup_{0 < t \le T}\|g_t\|_1
 \le C_{k, T, b^{\rm MV}}\delta_N,
\]
where $\delta_N$ is defined in Lemma~\ref{driftapprox} by \eqref{force} and $C_{k, T, b^{\rm MV}}$ depends
only on $d, k, T$ and $\|b^{\rm MV}\|_\infty$. In particular, it is independent
of $N$ and all the initial positions.
\end{lemma}

\begin{proof}
{\rm(a)}~We first establish the integral inequality
\begin{equation}\label{volterra}
 \|g_t\|_1 \le C_k\int_0^t
 \frac{\delta_N r^{-\frac{1}{2}} + \|b^{\rm MV}\|_\infty \|g_r\|_1}{\sqrt{t - r}}\,dr .
\end{equation}
The factor $(t - r)^{-1/2}$ comes from differentiating the heat
kernel. Its product with $r^{-1/2}$ in the first term has integral
$\pi$ over $0 < r < t$, independently of $t$. This is why the weighted
estimate \eqref{force} in Lemma~\ref{driftapprox} suffices.

\smallskip
{\rm 1.}~\textit{It\^o's Formula.}
We fix $0 < t \le T$, take $f \in C_c^\infty(\R^{dk})$,
$|f| \le 1$, and put
\[
 h_r = \Gamma_{t - r} \star f, \qquad 0 \le r < t, \qquad h_t = f.
\]
Here the convolution is in $\R^{dk}$. We write $\nabla_i$ and
$\Delta_i$ for the gradient and Laplacian in the $i$th
$d$-dimensional variable, and put $\Delta = \sum_{i = 1}^k\Delta_i$.
Since $f$ is smooth, $h$ has $C^{1, 2}$ regularity up to $r = t$.

We recall that the subscript $0$ in $b_0$ corresponds to
$\eps = 0$ in the definition of $b_\eps$. Thus the drift in
\eqref{sde} is $-b_0$, where
\[
 b_0^i(x) = \frac{\nu}{N}\sum_{j \ne i}K(x^i - x^j),
 \qquad 1 \le i \le N,
\]
with $K(w) = \frac{w}{|w|^2}$ for $w \ne 0$ and $K(0) = 0$.

The weak solution specified at the beginning of
Section~\ref{mean-field} is a continuous semimartingale satisfying
\eqref{sde} from every initial configuration. We can therefore apply
It\^o's Formula to $h$, including when some
initial positions coincide. We obtain
\begin{align*}
 d h_r(\bar X_r)
 & = \big(\partial_r h_r + \Delta h_r\big)(\bar X_r)\,dr
 - \sum_{i = 1}^k b_0^i(X_r) \cdot \nabla_i h_r(\bar X_r)\,dr\\
 &\quad + \sqrt{2}\sum_{i = 1}^k\nabla_i h_r(\bar X_r) \cdot dB_r^i.
\end{align*}
\smallskip
{\rm 2.}~\textit{Taking expectations.}
We now consider the terms in It\^o's Formula and verify the
integrability needed to take expectations. The Laplacian has
coefficient one because the diffusion coefficient in \eqref{sde}
is $\sqrt{2}$, and the mixed quadratic variations vanish by
independence of the Brownian motions. Since $h$ solves the
backward heat equation
\[
 \partial_r h_r + \Delta h_r = 0, \qquad h_t = f,
\]
the first term vanishes.

Since $f$ is smooth,
\[
 \nabla h_r = \Gamma_{t - r} \star \nabla f, \qquad
 \nabla^2 h_r = \Gamma_{t - r} \star \nabla^2 f, \qquad
 \partial_r h_r = -\Gamma_{t - r} \star \Delta f.
\]
These derivatives are bounded and extend continuously to $r = t$.
In particular,
\[
 \sup_{0 \le r \le t}\|\nabla h_r\|_\infty
 \le \|\nabla f\|_\infty.
\]

We next consider the drift term.
For every $0 < r \le T$, every initial configuration under consideration
and every $i$, the definition of $\delta_N$ in
\eqref{force} of Lemma~\ref{driftapprox} gives
\[
 \E_x|b_0^i(X_r) - b^{\rm MV}(r, X_r^i)| \le \frac{\delta_N}{\sqrt {r}}.
\]
We add and subtract $b^{\rm MV}(r, X_r^i)$ and use the triangle
inequality and boundedness of $b^{\rm MV}$ to obtain
\begin{align*}
 \E_x|b_0^i(X_r)|
 & \le \E_x|b_0^i(X_r) - b^{\rm MV}(r, X_r^i)|
       + \E_x|b^{\rm MV}(r, X_r^i)|\\
 & \le \frac{\delta_N}{\sqrt {r}} + \|b^{\rm MV}\|_\infty.
\end{align*}
Tonelli's Theorem now allows us to interchange expectation and
integration in time, and yields
\begin{align*}
 \E_x\int_0^t |b_0^i(X_r)|\,dr
 & = \int_0^t\E_x|b_0^i(X_r)|\,dr\\
 & \le \int_0^t\left(\frac{\delta_N}{\sqrt {r}}
                      + \|b^{\rm MV}\|_\infty\right)\,dr
 = 2\delta_N\sqrt {t} + t\|b^{\rm MV}\|_\infty < \infty.
\end{align*}
This estimate is uniform in the first $k$ initial positions,
including coinciding positions. The possible singularity
$r^{-1/2}$ is integrable at $r = 0$. Multiplying the last bound
by $\|\nabla f\|_\infty$ shows that
\[
 \E_x\int_0^t
 |b_0^i(X_r) \cdot \nabla_i h_r(\bar X_r)|\,dr < \infty.
\]

The stochastic integral is square integrable: by the It\^o isometry
and orthogonality of the Brownian motions,
\[
 \E_x\left|\sqrt{2}\sum_{i = 1}^k\int_0^t
        \nabla_i h_r(\bar X_r) \cdot dB_r^i\right|^2
 = 2\E_x\int_0^t\sum_{i = 1}^k|\nabla_i h_r(\bar X_r)|^2\,dr
 \le 2t\|\nabla f\|_\infty^2.
\]
It is therefore a martingale with expectation zero.

We integrate It\^o's Formula for $h_r(\bar X_r)$ over
$0 \le r \le t - \eta$ and then let $\eta \downarrow 0$.
Since $X$ has continuous paths and $|h_r| \le 1$, the terminal term
converges to $f(\bar X_t)$ almost surely and in $L^1$.
The integrability of the drift terms gives convergence in $L^1$,
and the It\^o isometry gives convergence of the stochastic integrals
in $L^2$.
Taking expectations in the resulting identity on $[0, t]$, we obtain
\begin{equation}\label{particleidentity}
 \E_x f(\bar X_t) - h_0(\bar x)
 = -\sum_{i = 1}^k\int_0^t
 \E_x\big[b_0^i(X_r) \cdot \nabla_i h_r(\bar X_r)\big]\,dr.
\end{equation}

We next derive the corresponding identity for the product density
appearing in $g_t$. Let $Y^1, \ldots, Y^k$ be independent solutions of
\[
 dY_r^i = -b^{\rm MV}(r, Y_r^i)\,dr + \sqrt{2}\,d\widetilde B_r^i,
 \qquad Y_0^i = x^i, \qquad 1 \le i \le k,
\]
where $b^{\rm MV} = \nu K \star \rho$ is the fixed drift from
Lemma~\ref{driftapprox}, and the $\widetilde B^i$ are independent
Brownian motions. We put $\bar Y_r = (Y_r^1, \ldots, Y_r^k)$.
By independence, the density of $\bar Y_r$ is
$\prod_{i = 1}^k p^{\rho_0}(0, x^i, r, y^i)$.
Since $b^{\rm MV}$ is bounded, the same integrability arguments
apply to $h_r(\bar Y_r)$. We apply It\^o's Formula to
$h_r(\bar Y_r)$, integrate over $0 \le r \le t$ and take
expectations to obtain
\begin{equation}\label{independentidentity}
 \E f(\bar Y_t) - h_0(\bar x)
 = -\sum_{i = 1}^k\int_0^t
 \E\big[b^{\rm MV}(r, Y_r^i) \cdot \nabla_i h_r(\bar Y_r)\big]\,dr.
\end{equation}

\smallskip
{\rm 3.}~\textit{Comparison of the two identities.}
We will express their difference in terms of the drift error
estimated in Lemma~\ref{driftapprox} and the density difference $g_r$.
We subtract \eqref{independentidentity} from \eqref{particleidentity}.
The identical initial terms $h_0(\bar x)$ cancel. By the definition
of $g_t$, the left-hand side becomes
\[
 \E_x f(\bar X_t) - \E f(\bar Y_t)
 = \int_{\R^{dk}}f(\bar y)g_t(\bar y)\,d\bar y.
\]
In the drift term of \eqref{particleidentity}, we add and subtract
$b^{\rm MV}(r, X_r^i)$. The term containing
$b_0^i(X_r) - b^{\rm MV}(r, X_r^i)$ is the error controlled by
\eqref{force} in Lemma~\ref{driftapprox}. The remaining terms
involve functions of the first $k$ coordinates only. Since the
laws of $\bar X_r$ and $\bar Y_r$ have density difference $g_r$,
for each $i$ we have
\begin{align*}
 &\E_x\big[b^{\rm MV}(r, X_r^i) \cdot \nabla_i h_r(\bar X_r)\big]
 - \E\big[b^{\rm MV}(r, Y_r^i) \cdot \nabla_i h_r(\bar Y_r)\big]\\
 &\qquad = \int_{\R^{dk}}
 b^{\rm MV}(r, y^i) \cdot \nabla_i h_r(\bar y)\,g_r(\bar y)\,d\bar y.
\end{align*}
Substituting this identity into the difference of
\eqref{particleidentity} and \eqref{independentidentity}, we obtain
\begin{align*}
 \int_{\R^{dk}} f g_t\,d\bar y
 & = -\sum_{i = 1}^k\int_0^t \E_x\big[
 (b_0^i(X_r) - b^{\rm MV}(r, X_r^i)) \cdot \nabla_i h_r(\bar X_r)\big]\,dr\\
 &-\sum_{i = 1}^k\int_0^t\int_{\R^{dk}}
 b^{\rm MV}(r, y^i) \cdot \nabla_i h_r(\bar y)\,g_r(\bar y)\,d\bar y\,dr .
\end{align*}
To obtain a bound uniform over all test functions $|f| \le 1$, we now use
\[
 \|\nabla h_r\|_\infty
 \le \|\nabla\Gamma_{t - r}\|_1\|f\|_\infty
 \le C_{k, 1}(t - r)^{-1/2}.
\]
In the first term we use \eqref{force} in Lemma~\ref{driftapprox}.
In the second term we bound the spatial integral by
$\|b^{\rm MV}\|_\infty\|\nabla h_r\|_\infty\|g_r\|_1$.
Summing over $i$, we obtain
\[
 \left|\int_{\R^{dk}}f g_t\,d\bar y\right|
 \le kC_{k, 1}\int_0^t
 \frac{\delta_N r^{-\frac{1}{2}} + \|b^{\rm MV}\|_\infty\|g_r\|_1}
      {\sqrt{t - r}}\,dr.
\]
Taking the supremum over $f \in C_c^\infty(\R^{dk})$, $|f| \le 1$,
gives $\|g_t\|_1$ on the left and proves \eqref{volterra} with
$C_k = kC_{k, 1}$.

\smallskip
{\rm(b)}~We now deduce the bound on $\|g_t\|_1$ from
\eqref{volterra}. To apply Gronwall's inequality we first remove the singularity
at $r = t$ in the term containing $\|g_r\|_1$. We claim that
\[
 \|g_t\|_1 \le \pi C_k\delta_N(1 + 2C_k\|b^{\rm MV}\|_\infty\sqrt {T})
 + \pi C_k^2\|b^{\rm MV}\|_\infty^2\int_0^t \|g_s\|_1\,ds .
\]
Indeed, we apply \eqref{volterra} to $\|g_r\|_1$ on the right-hand
side of the same inequality, interchange the order of integration
by Fubini's Theorem and use
\[
 \int_s^t\frac{dr}{\sqrt{t - r}\sqrt{r - s}} = \pi, \qquad 0 \le s < t .
\]
Gronwall's inequality gives the required bound for every $\bar x$
with the same constant. Taking the supremum over $\bar x$ proves
the assertion.
\end{proof}

\begin{proof}[Proof of Theorem~\ref{main}{\rm(ii)}]
Weak existence and uniqueness in law for \eqref{mv} in the class
\eqref{class} follow from Lemma~\ref{empiricallimit}.
Lemma~\ref{driftapprox} gives $\delta_N \to 0$, and
Lemma~\ref{kernelstability} therefore yields \eqref{kernelconv}
with both suprema over $\bar x \in \R^{dk}$ and $0 < t \le T$.

It remains to prove the two-sided Gaussian bounds
\eqref{limkernel} for $p^{\rho_0}$ with the same constants as in
Theorem~\ref{main}{\rm(i)} for $k = 1$. We first use \eqref{kernelconv}
to prove these bounds for $s = 0$ and then start the McKean--Vlasov
equation at time $s$ with density $\rho_s$.

Let $k = 1$ and fix $x^1$. Since $\varphi_{t, 0}^{(1)} = 1$, both
bounds in \eqref{heat-bounds} with $\eps = 0$ are independent of
$N$ and $x_J$. We integrate them against an arbitrary nonnegative
$f \in C_c(\R^d)$ and let $N \to \infty$ along a sequence satisfying
\eqref{cloud}. By \eqref{kernelconv} we obtain \eqref{limkernel}
for $s = 0$.

For $0 < s < t \le T$ it suffices to show that, for every $x^1$ and
a.e.\ $y^1$,
\[
 p^{\rho_s}(0, x^1, t - s, y^1) = p^{\rho_0}(s, x^1, t, y^1).
\]
Indeed, $\rho_s \in L^2(\R^d)$, so the bounds just proved apply
to the left-hand side. To verify the identity, we note that the
shifted solution of \eqref{mv} still satisfies \eqref{class} on
$[0, T - s]$. By uniqueness in law, the solution with initial density
$\rho_s$ has density $\rho_{s + r}$ at time $r$. Thus the prescribed
drifts agree after the time shift. Uniqueness in law for the SDE
with this bounded drift gives the identity for every initial
point $x^1$. This proves \eqref{limkernel} and completes the proof of
Theorem~\ref{main}{\rm(ii)}.
\end{proof}

\begin{corollary}[Occupation times near the diagonal]\label{shrinking}
Assume \eqref{nu} and \eqref{cloud} with $k = 2$ and a probability
density $\rho_0 \in L^2(\R^d)$. If $x^1 = x^2$, then for every
$0 < T \le \infty$ and every sequence $r_N > 0$ tending to zero,
\begin{equation}\label{contact}
 \lim_{N \to \infty}\frac{1}{r_N^2}\E_x\int_0^T
 \one_{\{|X_t^1 - X_t^2| < r_N\}}\,dt
 = \frac{1}{4(d - 2)}
\end{equation}
uniformly in $x^1 \in \R^d$.
\end{corollary}

\begin{proof}
We put $Z_t = X_t^1 - X_t^2$ and change variables $t = r_N^2s$. Then
\[
 \frac{1}{r_N^2}\E_x\int_0^T\one_{\{|Z_t| < r_N\}}\,dt
 = \int_0^\infty\one_{\{r_N^2s < T\}}\PP_x(|Z_{r_N^2s}| < r_N)\,ds .
\]
For fixed $s > 0$ and large $N$, $r_N^2s < 1 \wedge T$. We replace
$X^1, X^2$ in this probability by two independent solutions with
prescribed drift $-b^{\rm MV} = -\nu K \star \rho_t$, both starting at $x^1$.
The error is bounded by the supremum in \eqref{kernelconv} with $T = 1$,
which tends to zero uniformly in $x^1$. After the change of variables,
this error is not multiplied by $r_N^{-2}$.
For these solutions the Brownian part of the difference at time
$r_N^2s$ divided by $r_N$ has the law of $2B_s$, where $B$ is a
standard $d$-dimensional Brownian motion. The drift part divided
by $r_N$ is bounded by $2r_Ns\|b^{\rm MV}\|_\infty$, with the norm taken on
$[0, 1] \times \R^d$. This bound is independent of $x^1$.
Since $\PP(|2B_s| = 1) = 0$, the integrand tends to $\PP(|2B_s| < 1)$
uniformly in $x^1$.

For $s \ge 1$, we integrate \eqref{relative} in Lemma~\ref{pairdist}{\rm(i)} over $|z| < r_N$ and obtain
\[
 \PP_x(|Z_{r_N^2s}| < r_N)
 \le C_1(r_N^2s)^{-\frac {d}{2} + \frac{\nu}{2N}}r_N^{d - \frac{\nu}{N}}
 = C_1s^{-\frac{d - \nu/N}{2}}
 \le C_1s^{-\frac{d - \nu/2}{2}}.
\]
The constant is independent of $N$, $r_N$ and $x^1$. For $0 < s < 1$
we use the bound $1$. Since $d - \frac{\nu}{2} > 2$ by \eqref{nu},
the Dominated Convergence Theorem applies for every choice of $x^1$
depending on $N$, which proves uniformity in the common initial
position. No restriction on the rate $r_N \to 0$ is needed.
By Brownian scaling and Tonelli's Theorem the limit is
\[
 \int_0^\infty\PP(|2B_s| < 1)\,ds
 = \E\int_0^\infty\one_{\{4s|B_1|^2 < 1\}}\,ds
 = \frac{1}{4}\E|B_1|^{-2} = \frac{1}{4(d - 2)},
\]
where we used integration by parts in the radial variable.
\end{proof}

\appendix
\section{Proof of Lemma~\ref{empiricallimit}}\label{appendix}

We prove Lemma~\ref{empiricallimit}, stated in
Section~\ref{prooflimit}. Throughout this appendix we assume
\eqref{nu}, fix $T > 0$ and a probability density
$\rho_0 \in L^2(\R^d)$, and take deterministic initial configurations
such that $\mu_N(0) \rightarrow \rho_0\,dy^1$ weakly. The empirical
measures $\mu_N$ and the distance $\mathsf d$ are defined in
Section~\ref{prooflimit}. By the Strong Law of Large Numbers,
almost every realization of a sequence of independent random
variables with common density $\rho_0$ satisfies this condition
on the initial configurations.

The compactness and identification argument follows the approach
used by Fournier and Jourdain \cite[proof of Theorem~6]{FJ} and
Tardy \cite[Section~4]{Tardy} for the planar Keller--Segel system.
Here the required estimates follow from the one- and two-particle
upper bounds of Theorem~\ref{main}{\rm(i)}.

Since we are concerned with the limit as $N \to \infty$, we can
assume that $N$ is large enough for \eqref{heat-bounds} to hold
with $k = 1, 2$. We use the one-particle upper bound to prove tightness of the
laws of the empirical measures. A priori, a limit of the empirical
measures can be random. The two-particle upper bound will allow us
to verify \eqref{class} for almost every limiting curve of probability measures. Uniqueness
for the forward equation in this class will then imply that the
limit is deterministic. We separate these arguments into
Lemmas~\ref{empiricalcompact}--\ref{forwardunique} and combine them
in the final proof of Lemma~\ref{empiricallimit}.

\begin{lemma}[Tightness and estimates on the limits]\label{empiricalcompact}
The laws of $\mu_N$ are tight on
$C([0, T], \mathcal P(\R^d))$. Every limit $\mu$ in distribution
along a subsequence satisfies, for each $0 < t \le T$,
\begin{equation}\label{second}
 \E[\mu_t \otimes \mu_t] \le C_2
 \big((\Gamma_{ct} \star \rho_0)\,dy^1\big)^{\otimes 2}.
\end{equation}
Here $C_2, c$ depend only on $d, \nu$. Moreover, for every
$2 < \gamma < d$,
\begin{equation}\label{riesz}
 \E\int_0^T\iint_{\R^{2d}} |y^1 - y^2|^{-\gamma}\,\mu_t(dy^1)\mu_t(dy^2)\,dt
 \le C_\gamma T(1 + \|\rho_0\|_2^2).
\end{equation}
The constant $C_\gamma$ depends only on $d, \nu, \gamma$.
\end{lemma}

\begin{proof}
{\rm(a)}~We first prove tightness. Let $0 \le s < t \le T$.
We condition on the full configuration $X_s$ and use the Markov
property. Since $\varphi_{t - s, 0}^{(1)} = 1$, the upper bound in
\eqref{heat-bounds} with $k = 1$ gives, for every $i$,
\begin{align*}
 \E_x\big[|X_t^i - X_s^i|^4 \mid \mathcal F_s\big]
 & = \int_{\R^{dN}}|y^i - X_s^i|^4p(t - s, X_s, y)\,dy\\
 & \le c_1\int_{\R^d}|w|^4\Gamma(c_2(t - s), w)\,dw
 = C_1(t - s)^2.
\end{align*}
Here $\mathcal F_s$ is the natural filtration of the particle system,
and $C_1 = c_1\int_{\R^d}|w|^4\Gamma(c_2, w)\,dw$ depends only on
$d, \nu$. The same bound applies to each index $i$ by relabelling
the particles; exchangeability of the initial positions is not needed.
By the definition of $\mathsf d$,
$\mathsf d(\mu_N(s), \mu_N(t)) \le \frac{1}{N}\sum_{i = 1}^N|X_t^i - X_s^i|$.
Taking expectations and applying Jensen's inequality, we obtain
\[
 \E_x \mathsf d(\mu_N(s), \mu_N(t))^4
 \le \frac{1}{N}\sum_{i = 1}^N \E_x|X_t^i - X_s^i|^4 \le C_1|t - s|^2.
\]

We next prove tightness at each fixed time. Averaging the
one-particle upper bound over $i$ gives, for $t > 0$,
\[
 \E_x\mu_N(t)(dy^1)
 \le \frac{c_1}{N}\sum_{i = 1}^N\Gamma(c_2t, x^i - y^1)\,dy^1
 = c_1(\Gamma_{c_2t} \star \mu_N(0))(y^1)\,dy^1.
\]
If $|y^1| > R$, then either $|x^i| > \frac {R}{2}$ or
$|y^1 - x^i| > \frac {R}{2}$. Integrating the preceding bound over
$B_R^c$, we therefore obtain
\[
 \E_x\mu_N(t)(B_R^c)
 \le c_1\mu_N(0)(B_{R/2}^c)
 + c_1\int_{|w| > R/2}\Gamma(c_2t, w)\,dw.
\]
The measures $\mu_N(0)$ are tight because they converge weakly.
Thus the right-hand side tends to zero as $R \to \infty$, uniformly
in $N$, and the measures $\E_x\mu_N(t)$ are tight on $\R^d$.
To deduce tightness of the laws of the random probability measures
$\mu_N(t)$, we argue as follows.
Given $\delta > 0$, we choose $R_j \uparrow \infty$ such that
$\sup_N\E_x\mu_N(t)(B_{R_j}^c) \le \delta 2^{-2j}$, $j \ge 1$.
By Markov's inequality, with probability at least $1 - \delta$,
$\mu_N(t)(B_{R_j}^c) \le 2^{-j}$ for all $j \ge 1$.
By Prokhorov's Theorem the measures satisfying these inequalities
form a relatively compact subset of $\mathcal P(\R^d)$. Thus the
laws of $\mu_N(t)$ are tight for every $t \in [0, T]$. In view of the
fourth moment estimate, it remains to apply Kolmogorov's tightness
criterion.

\smallskip
{\rm(b)}~Let $\mu$ be a limit in distribution along a subsequence.
We first establish \eqref{second} using the two-particle upper
bound. Fix $t > 0$ and $0 \le F \in C_c(\R^{2d})$, and write
$\bar y = (y^1, y^2)$. By the definition of the empirical measure,
\begin{align*}
 \E_x\iint_{\R^{2d}}F\,d\mu_N(t)^{\otimes 2}
 & = \frac{1}{N^2}\sum_{i = 1}^N\E_x F(X_t^i, X_t^i)\\
 &\quad + \frac{1}{N^2}\sum_{i \ne j}\E_x F(X_t^i, X_t^j).
\end{align*}
The first sum is at most $\frac{\|F\|_\infty}{N}$.
For $i \ne j$, the upper bound in \eqref{heat-bounds} with $k = 2$,
after relabelling the particles, gives
\[
 \E_x F(X_t^i, X_t^j)
 \le C_2\iint_{\R^{2d}}F(\bar y)\varphi_{t, 0}^{(2)}(\bar y)
 \Gamma(ct, x^i - y^1)\Gamma(ct, x^j - y^2)\,d\bar y.
\]
Here we used the factorization of the Gaussian density in
$\R^{2d}$ into the product of two Gaussian densities in $\R^d$.
The constants $C_2, c$ depend only on $d, \nu$. Since the integrand
is nonnegative, we can extend the sum over $i \ne j$ to all $i, j$.
The resulting sum factors as
\[
 \frac{1}{N^2}\sum_{i, j = 1}^N
 \Gamma(ct, x^i - y^1)\Gamma(ct, x^j - y^2)
 = \prod_{\ell = 1}^2(\Gamma_{ct} \star \mu_N(0))(y^\ell).
\]
Consequently,
\begin{align*}
 \E_x\iint_{\R^{2d}}F\,d\mu_N(t)^{\otimes 2}
 & \le \frac{\|F\|_\infty}{N}
 + C_2\iint_{\R^{2d}}F(\bar y)\varphi_{t, 0}^{(2)}(\bar y)\\
 &\hspace{30mm} \times
 \prod_{\ell = 1}^2(\Gamma_{ct} \star \mu_N(0))(y^\ell)\,d\bar y.
\end{align*}
On the left, convergence in distribution of $\mu_N(t)$ implies
convergence of the expectations, because
$\eta \mapsto \iint_{\R^{2d}}F\,d\eta^{\otimes 2}$ is bounded and
continuous for weak convergence of probability measures.
On the right, weak convergence of $\mu_N(0)$ gives pointwise
convergence of the convolutions to $\Gamma_{ct} \star \rho_0$,
and each convolution is bounded by $(4\pi ct)^{-d/2}$.
By \eqref{compare}, the weight tends to one off the diagonal.
For all sufficiently large $N$, $\frac{\nu} {N} \le \frac {d}{2}$, and
\[
 \varphi_{t, 0}^{(2)}(\bar y)
 \le \left(1 \vee \frac{\sqrt {t}}{|y^1 - y^2|}\right)^{\frac {d}{2}}.
\]
This majorant is locally integrable on $\R^{2d}$. Since $F$ has
compact support, the Dominated Convergence Theorem applies to the
integral. Letting $N \to \infty$ gives \eqref{second}, tested against
every such $F$, and hence the asserted inequality between measures.

To deduce \eqref{riesz}, we put $f = \Gamma_{ct} \star \rho_0$.
Young's inequality for convolutions gives $\|f\|_2 \le \|\rho_0\|_2$.
The integral of
$|y^1 - y^2|^{-\gamma}$ over $|y^1 - y^2| \ge 1$ against
$f(y^1)f(y^2)\,dy^1\,dy^2$ is at most one. On $|y^1 - y^2| < 1$
we put $z = y^1 - y^2$ and obtain
\[
 \int_{|z| < 1}|z|^{-\gamma}\int_{\R^d}f(y^1)f(y^1 - z)\,dy^1\,dz
 \le \|\rho_0\|_2^2\int_{|z| < 1}|z|^{-\gamma}\,dz
\]
by the Cauchy--Schwarz inequality.
We apply the measure inequality \eqref{second} to
$|y^1 - y^2|^{-\gamma}$, use the bounds on the regions
$|y^1 - y^2| \ge 1$ and $|y^1 - y^2| < 1$, and integrate in $t$
over $[0, T]$. This gives \eqref{riesz}.

\end{proof}

The estimate \eqref{riesz} in Lemma~\ref{empiricalcompact} implies that almost every limiting curve of probability measures
satisfies \eqref{class}, with $\mu_t$ in place of $\rho_t\,dy^1$.
It also permits passage to the limit in the interaction term.

\begin{lemma}[Identification of the forward equation]\label{forwardlimit}
Every subsequential limit $\mu$ in Lemma~\ref{empiricalcompact}
satisfies, almost surely,
\begin{equation}\label{forward}
 \partial_t\mu_t = \Delta\mu_t + \nu\Div((K \star \mu_t)\mu_t),
 \qquad \mu_0 = \rho_0\,dy^1,
\end{equation}
in the sense of distributions.
\end{lemma}

\begin{proof}
To pass to the limit in the interaction term we
use the symmetrization argument of Tardy
\cite[proof of Theorem~4{\rm(ii)}, Step~2]{Tardy} for the planar
Keller--Segel system. For an argument on path space using
regularization of the kernel see the proof of Theorem~6 in \cite{FJ}.
For $\phi \in C_c^\infty(\R^d)$, we apply It\^o's Formula to
$\phi(X_r^i)$, integrate over $0 \le r \le t$ and take the average
over $i$. In the interaction term we interchange
$y^1$ and $y^2$ and take the arithmetic mean of the two expressions.
Since $K$ is odd, we obtain
\begin{align*}
 &\int_{\R^d}\phi\,d\mu_N(t) - \int_{\R^d}\phi\,d\mu_N(0)
 = \int_0^t\int_{\R^d}\Delta\phi\,d\mu_N(r)\,dr + M_t^N\\
 &\quad - \frac{\nu}{2}\int_0^t\iint_{\R^{2d}}
 K(y^1 - y^2) \cdot (\nabla\phi(y^1) - \nabla\phi(y^2))\,
 \mu_N(r, dy^1)\mu_N(r, dy^2)\,dr ,
\end{align*}
where
\[
 M_t^N = \frac{\sqrt{2}}{N}\sum_{i = 1}^N
       \int_0^t\nabla\phi(X_r^i) \cdot dB_r^i, \qquad
 \E_x\sup_{0 \le t \le T}|M_t^N|^2 \le \frac{8T}{N}\|\nabla\phi\|_\infty^2.
\]
Here we used the orthogonality of the stochastic integrals and
Doob's $L^2$ maximal inequality. The advantage of symmetrizing the
interaction term is that its integrand is now bounded. Indeed,
\[
 |K(y^1 - y^2) \cdot (\nabla\phi(y^1) - \nabla\phi(y^2))|
 \le \|\nabla^2\phi\|_\infty .
\]
The integrand is continuous off the diagonal. By \eqref{riesz} in Lemma~\ref{empiricalcompact},
a.s.\ the diagonal has zero $(\mu_r \otimes \mu_r)$-measure for a.e.\
$r \in [0, T]$. For these $r$, weak convergence to $\mu_r$ implies
weak convergence of the product measures to $\mu_r \otimes \mu_r$.
The double integral therefore converges by the Portmanteau Theorem.
By the Dominated Convergence Theorem we can also pass to the limit
in the integral in time. This proves that the interaction term,
viewed as a function of the curve of probability measures, is continuous at
$\mu$ a.s.

We now apply the Continuous Mapping Theorem along the chosen
subsequence. Since $M_t^N$ tends to zero in probability uniformly
in $t \in [0, T]$, the limiting identity holds a.s.\ for every fixed
test function and time. Taking first a countable dense family of
test functions and rational times and then using continuity,
we obtain \eqref{forward} almost surely. Here \eqref{riesz} in Lemma~\ref{empiricalcompact} allows
us to integrate the two terms in the symmetrized expression
separately.
\end{proof}

We next show that all the limiting curves of probability measures obtained above coincide.

\begin{lemma}[Uniqueness for the forward equation]\label{forwardunique}
There is at most one weakly continuous curve of probability
measures solving \eqref{forward} and satisfying \eqref{class}
with $\mu_t$ in place of $\rho_t\,dy^1$.
\end{lemma}

\begin{proof}
{\rm(a)}~We first estimate $K \star \mu_t$ in $L^\infty$.
By the assumed class condition, for
some $\gamma > 2$, the function
\[
 A(t) = \iint_{\R^{2d}} |y^1 - y^2|^{-\gamma}\,\mu_t(dy^1)\mu_t(dy^2)
\]
is integrable on $[0, T]$. We fix $t$ such that $A(t) < \infty$.
Restricting both integrations
to $B_R(w)$, $w \in \R^d$, we obtain
$\mu_t(B_R(w))^2 \le (2R)^\gamma A(t)$. Splitting $B_R(w)$ into
dyadic annuli, we have
\begin{align*}
 \int_{\R^d}|w - y^2|^{-1}\,\mu_t(dy^2)
 & \le R^{-1} + \sum_{j \ge 0}\frac{2^{j + 1}}{R}\,
                 \mu_t(B_{2^{-j}R}(w))\\
 & \le R^{-1} + C_{\gamma, 1}R^{\frac{\gamma}{2} - 1}A(t)^{\frac{1}{2}}
              \sum_{j \ge 0}2^{-j(\frac{\gamma}{2} - 1)} .
\end{align*}
The condition $\gamma > 2$ gives $\frac{\gamma}{2} - 1 > 0$, so the
contributions of the dyadic annuli form a convergent geometric
series. Taking $R = A(t)^{-1/\gamma}$,
we obtain
\[
 B(t): = \sup_{w \in \R^d}\int_{\R^d}|w - y^2|^{-1}\,\mu_t(dy^2)
 \le C_{\gamma, 2}A(t)^{\frac{1}{\gamma}}.
\]
In particular, $B \in L^\gamma([0, T])$.

\smallskip
{\rm(b)}~We now compare two solutions. Let $\widetilde\mu$ be another
solution of \eqref{forward} in this class. We define $\widetilde B$ accordingly. If the two
exponents in \eqref{class} differ, we take the smaller one.
We denote by $\| \cdot \|_{\TV}$ the total variation norm, which for
a measure with density equals the $L^1$ norm of its density.
In the difference below we add and subtract
$\widetilde\mu_t(K \star \mu_t)$. For the first term we use
$\|K \star \mu_t\|_\infty \le B(t)$ and for the second, Fubini's
Theorem and the inequality
$\sup_{y^2 \in \R^d}\int_{\R^d}|K(y^1 - y^2)|\,\widetilde\mu_t(dy^1)
\le \widetilde B(t)$. Thus
\[
 \|\mu_t(K \star \mu_t) - \widetilde\mu_t(K \star \widetilde\mu_t)\|_{\TV}
 \le (B(t) + \widetilde B(t))\|\mu_t - \widetilde\mu_t\|_{\TV}.
\]
Suppose that $\mu_s = \widetilde\mu_s$, $0 \le s < t \le T$.
We test \eqref{forward} for $\mu$ and $\widetilde\mu$ against
$\Gamma_{t - r} \star f$, $s \le r < t$, where $f \in C_c^\infty(\R^d)$,
$|f| \le 1$. We first multiply the test function by spatial cutoffs,
integrate the tested equations in $r$ over $[s, t]$, and then
remove the cutoffs using the integrability of $B + \widetilde B$.
Subtracting the identity for $\widetilde\mu$ from that for $\mu$, using
$\|\nabla\Gamma_{t - r}\|_1 \le C_4(t - r)^{-1/2}$ and taking the
supremum over $f$, we obtain
\[
 \|\mu_t - \widetilde\mu_t\|_{\TV}
 \le C_4\nu\int_s^t(t - r)^{-\frac{1}{2}}(B(r) + \widetilde B(r))
               \|\mu_r - \widetilde\mu_r\|_{\TV}\,dr .
\]
We apply H\"older's inequality with exponents $\gamma$ and
$\frac{\gamma}{\gamma - 1}$. Here $\gamma > 2$ ensures that
$\frac{\gamma}{\gamma - 1} < 2$, so the time kernel $(t - r)^{-1/2}$
is integrable to this power. On an interval of length $\ell$, the supremum of
$\|\mu_t - \widetilde\mu_t\|_{\TV}$ is bounded by itself times
$C_{\gamma, 3}\nu\ell^{1/2 - 1/\gamma}\|B + \widetilde B\|_{L^\gamma([0, T])}$.
Since $\frac{1}{2} - \frac{1}{\gamma} > 0$, again by $\gamma > 2$, we can choose
$\ell$ so small that this factor is less than one.
Starting at $s = 0$ and proceeding over successive intervals we obtain
$\mu_t = \widetilde\mu_t$ on $[0, T]$.
\end{proof}

The preceding lemmas give both the convergence needed in
Section~\ref{prooflimit} and the well-posedness assertion for
\eqref{mv}.

\begin{proof}[Proof of Lemma~\ref{empiricallimit}]
By Lemma~\ref{empiricalcompact}, the laws of $\mu_N$ are tight,
and every subsequential limit satisfies \eqref{class} almost
surely. By Lemmas~\ref{forwardlimit} and~\ref{forwardunique},
every such limit solves \eqref{forward} and equals the same
deterministic curve of probability measures. Thus the whole sequence converges in
distribution to this deterministic limit, hence also in probability. Passing to the limit in the one-particle
upper bound averaged over the indices, we obtain
$\mu_t(dy^1) = \rho_t(y^1)\,dy^1$ with
$\rho_t \le C_1\Gamma_{c_0t} \star \rho_0$ for $t > 0$, with $C_1 \ge 1$.
In particular,
$\sup_{0 \le t \le T}\|\rho_t\|_2 \le C_1\|\rho_0\|_2$.
This proves \eqref{empirical}.

Since $K \in L^2(B_1)$ and $|K| \le 1$ outside $B_1$, the drift
$-b^{\rm MV} = -\nu K \star \rho_t$ is bounded. By Girsanov's
Theorem the SDE with this prescribed drift is weakly well posed
from every initial time and point and has a transition density.
Its time marginals for initial law $\rho_0\,dy^1$ coincide with
$\mu_t$ by uniqueness for the linear forward equation. This
uniqueness follows from the integral inequality in part~(b) of
the proof of Lemma~\ref{forwardunique}, with $\nu(B + \widetilde B)$
replaced by $\|b^{\rm MV}\|_\infty$. We therefore obtain a weak solution
of \eqref{mv}, which satisfies \eqref{class} by \eqref{riesz} in Lemma~\ref{empiricalcompact}.
Uniqueness in law follows from Lemma~\ref{forwardunique} and
uniqueness for the SDE with prescribed drift.
\end{proof}

\bigskip

\section{Proof of Lemma~\ref{exponential}}\label{growthproof}

We fix $N \ge 2$. Only the assumed upper bound at $t = 1$ will be
used. We first compare it with a lower bound for the singular
kernel. We then use two choices of the initial configuration to
estimate the constants in the upper bound.

\smallskip
{\rm(a)}~For configurations without coinciding particles we put
\[
 h(y) = \prod_{i < j}|y^i - y^j|^{-\frac{\nu}{2N}}.
\]
We claim that, for every such initial configuration $x$,
\begin{equation}\label{singularcomparison}
 p(1, x, y) \ge \Gamma(1, x - y)\frac{h(y)}{h(x)}
 \quad\text{for a.e. }y \in \R^{dN}.
\end{equation}
Indeed, \eqref{half} in Step~1 of the proof of Lemma~\ref{fixed},
with $k = N$, gives the corresponding inequality for $p_\eps$ and
$h_\eps(y) = \prod_{i < j}|y^i - y^j|_\eps^{-\nu/(2N)}$.
Only that preliminary comparison is used here. It holds for every
$N \ge 2$, with coefficient exactly one, since
\[
 \frac{1}{2}\Div b_\eps - \frac{1}{4}|b_\eps|^2
 \ge \frac{\nu} {N}\left(d - 2 - \frac{\nu}{4}\right)
       \sum_{i < j}|y^i - y^j|_\eps^{-2} \ge 0.
\]
Thus the constants in the later steps of that proof do not enter
our argument.

We now keep $N$ and an initial configuration $x$ without coinciding
particles fixed. By \eqref{forms}, the drifts $b_\eps$ have the
common form bound $\frac{\nu^2}{(d - 2)^2} < 4$, with zero additive
constant, and converge to $b_0$ locally in $L^2$.
As in part~{\rm(a)} of the passage $\eps \downarrow 0$ in
Section~\ref{lower}, \cite[Theorem~2.1{\rm(i),(ii)}]{KS2}
therefore gives strong convergence of the semigroups on
$C_\infty(\R^{dN})$.
For a nonnegative continuous function $f$ with compact support
disjoint from the collision sets, the quotient
$h_\eps(y)/h_\eps(x)$ converges uniformly on this support.
Integrating the regularized lower comparison against $f$ and
passing to the limit, we obtain
\[
 \begin{aligned}
 \int_{\R^{dN}}p(1, x, y)f(y)\,dy
 & = \lim_{\eps \downarrow 0}\int_{\R^{dN}}p_\eps(1, x, y)f(y)\,dy\\
 & \ge \frac{1}{h(x)}\int_{\R^{dN}}\Gamma(1, x - y)h(y)f(y)\,dy.
 \end{aligned}
\]
Since $f$ is arbitrary and the collision sets have Lebesgue measure
zero, this proves \eqref{singularcomparison}.
The limit is taken for each fixed $N$; no rate of convergence
uniform in $N$ is needed. In particular, the comparison coefficient
remains exactly one. We have used no upper estimate for $p_\eps$
in this passage.

Combining \eqref{singularcomparison} with the upper bound in
Lemma~\ref{exponential}, we obtain
\begin{equation}\label{constantcomparison}
 C_N \ge c_N^{\frac{dN}{2}}
 \frac{h(y)}{h(x)\widetilde\varphi_{1, 0}(y)}
 \exp \left\{-\frac{1}{4}\left(1 - \frac{1}{c_N}\right)|x - y|^2\right\}.
\end{equation}
For each fixed $x$ without coinciding particles this holds for
a.e.\ $y$. The right-hand side is continuous away from the collision
sets, so \eqref{constantcomparison} holds for every such $y$.
Thus the following evaluations require no continuity assertion
for the singular kernel itself.

\smallskip
{\rm(b)}~We first prove $C_N \ge c_N^{dN/2}$ and $c_N > 1$.
Choose $x = y$ with $|y^i - y^j| \ge R$ for all $i \ne j$.
Then $\widetilde\varphi_{1, 0}(y) = 1$, and
\eqref{constantcomparison} gives
\begin{equation}\label{gaussianconstant}
 \log C_N \ge \frac{dN}{2}\log c_N.
\end{equation}
Next, fix a configuration $y$ without coinciding particles and
put $x = \lambda y$, $\lambda > 1$. Since there are
$\frac{N(N - 1)}{2}$ pairs,
\[
 \frac{h(y)}{h(\lambda y)} = \lambda^{\frac{\nu(N - 1)}{4}}.
\]
Taking logarithms in \eqref{constantcomparison}, we obtain
\begin{equation}\label{dilationconstant}
 \begin{aligned}
 \log C_N \ge {}&\frac{dN}{2}\log c_N
 + \frac{\nu(N - 1)}{4}\log \lambda
 - \log \widetilde\varphi_{1, 0}(y)\\
 &-\frac{1}{4}\left(1 - \frac{1}{c_N}\right)(\lambda - 1)^2|y|^2.
 \end{aligned}
\end{equation}
If $c_N \le 1$, the last term is nonnegative. Letting
$\lambda \to \infty$ contradicts the finiteness of $C_N$.
Thus $c_N > 1$. We put $\delta_N = 1 - \frac{1}{c_N} \in (0, 1)$.

\smallskip
{\rm(c)}~We now prove the exponential lower bound, including when
$c_N$ tends to one. We replace
$\log \widetilde\varphi_{1, 0}(y)$ in \eqref{dilationconstant}
by its upper bound
\[
 \frac{\nu} {N}\sum_{i < j}\log \left(1 \vee \frac {R}{|y^i - y^j|}\right),
\]
and average the resulting inequality in $y^1, \ldots, y^N$ over
$B_R^N$, using normalized Lebesgue measure in each variable.
Here $B_R = B_R(0) \subset \R^d$; configurations with coinciding
particles have measure zero. For every $w \in \R^d$,
\[
 \frac{1}{|B_R|}\int_{B_R}\log \left(1 \vee \frac {R}{|w - z|}\right)\,dz
 \le \frac{1}{|B_R|}\int_{B_R}\log \frac {R}{|z|}\,dz
 = \frac{1}{d}.
\]
Indeed, after translation the nonnegative integrand vanishes outside
$B_R$, so extending the integration to that ball gives the
inequality; the last integral is evaluated in polar coordinates.
There are $\frac{N(N - 1)}{2}$ pairs, so the average of the sum,
including its coefficient $\frac{\nu} {N}$, is at most
$\frac{\nu(N - 1)}{2d}$. Since we use normalized Lebesgue measure,
no factor $|B_R|^N$ occurs. Also $|y|^2 \le NR^2$ on $B_R^N$. We conclude from
\eqref{dilationconstant} that
\[
 \log C_N \ge \frac{dN}{2}\log c_N
 + \frac{\nu(N - 1)}{4}\log \lambda
 - \frac{\nu(N - 1)}{2d}
 - \frac{\delta_NN R^2(\lambda - 1)^2}{4}.
\]
We take $\lambda = e^{1 + 2/d}$. Since $N \le 2(N - 1)$ and
$\log c_N > 0$, this gives the first of the following two estimates:
\begin{equation}\label{combineconstant}
 \frac{\log C_N}{N - 1} \ge
 \frac{\nu}{4} - \frac{R^2(\lambda - 1)^2}{2}\delta_N,
 \qquad
 \frac{\log C_N}{N - 1} \ge \frac {d}{2}\delta_N.
\end{equation}
The second follows from \eqref{gaussianconstant} and
$\log c_N = -\log(1 - \delta_N) \ge \delta_N$.
We multiply the two inequalities in \eqref{combineconstant} by
\[
 \frac{d}{d + R^2(\lambda - 1)^2}
 \quad\text{and}\quad
 \frac{R^2(\lambda - 1)^2}{d + R^2(\lambda - 1)^2},
\]
respectively, and add them. These coefficients sum to one, and
the terms containing $\delta_N$ cancel. We obtain
\[
 \frac{\log C_N}{N - 1} \ge
 \frac{d\nu}{4\bigl(d + R^2(\lambda - 1)^2\bigr)} = \kappa.
\]
Together with \eqref{gaussianconstant} and $c_N > 1$, this proves
\eqref{constantgrowth}. The number $\kappa$ depends only on
$d, \nu, R$ and is independent of $N$. The proof has used an upper
bound only for the singular kernel $p = p_0$.

\medskip

\subsection*{AI usage:} See the declaration after Section \ref{intro}.

\end{document}